\documentclass[11pt]{amsart}
\usepackage{amsmath,amssymb,amsthm}
\usepackage[margin=1in]{geometry}
\usepackage{hyperref}
\hypersetup{pdftitle={Maps with prescribed Jacobian determinant and curl: uniqueness, stability and counterexamples},pdfauthor={Baihan Zhao, Zicong Zhou, Guojun Liao}}
\numberwithin{equation}{section}
\newtheorem{theorem}{Theorem}[section]
\newtheorem{lemma}[theorem]{Lemma}
\newtheorem{corollary}[theorem]{Corollary}
\newtheorem{proposition}[theorem]{Proposition}
\theoremstyle{definition}
\newtheorem{definition}[theorem]{Definition}
\theoremstyle{remark}
\newtheorem{remark}[theorem]{Remark}
\newtheorem{example}[theorem]{Example}

\newcommand{\R}{\mathbb{R}}
\newcommand{\sym}{\operatorname{sym}}
\newcommand{\skw}{\operatorname{skew}}
\newcommand{\cof}{\operatorname{cof}}
\newcommand{\curl}{\operatorname{curl}}
\newcommand{\Id}{\mathrm{Id}}
\newcommand{\Sym}{\mathrm{Sym}}
\newcommand{\diam}{\operatorname{diam}}
\newcommand{\osc}{\operatorname{osc}}
\newcommand{\Lip}{\operatorname{Lip}}
\newcommand{\Hn}{\mathcal H^{n-1}}
\newcommand{\JJ}{\mathbb J}
\newcommand{\Half}{\mathbb H}
\newcommand{\Sq}{\mathcal S}
\newcommand{\dg}{\operatorname{deg}}
\newcommand{\supp}{\operatorname{supp}}

\title[Jacobian determinant and curl]{Maps with prescribed Jacobian determinant and curl: uniqueness, stability and counterexamples}
\author{Baihan Zhao}
\address{Department of Mathematics, University of Texas at Arlington, Arlington, TX 76019, USA}
\email{bxz6705@mavs.uta.edu}
\author{Zicong Zhou}
\address{Department of Pharmacology and Neuroscience, University of North Texas Health Science Center, Fort Worth, TX 76107, USA}
\email{Zicong.Zhou@unthsc.edu}
\author{Guojun Liao}
\address{Department of Mathematics, University of Texas at Arlington, Arlington, TX 76019, USA}
\email{liao@uta.edu}
\date{}

\begin{document}

\begin{abstract}
We study whether a map $\varphi:\Omega\to\R^n$ is determined by its boundary values, Jacobian determinant and curl. In general it is not, even in the overdetermined case $n\ge3$: in every dimension there are two distinct volume-preserving $C^\infty$ diffeomorphisms of the closed ball, equal to the identity near the boundary, with the same curl, and in odd dimensions two distinct real-analytic self-diffeomorphisms of a closed solid torus with the same data. A published uniqueness theorem for planar immersions therefore does not hold as stated. Two maps with the same data differ by a gradient $\nabla\chi$ vanishing on $\partial\Omega$, where $\chi$ solves a linear equation with averaged cofactor matrices as coefficients. If both Jacobian matrices have definite symmetric part, this equation is elliptic: we prove uniqueness for $C^1$ maps on every bounded open set, without smallness assumptions, and stability with respect to the Jacobian determinant in a negative norm. In the plane the hypothesis reads $f>g^2/4$ for the prescribed determinant $f$ and curl $g$; on Lipschitz domains it holds for curl-free maps with positive determinant and identity boundary values. For real-analytic maps, Holmgren's theorem gives uniqueness near every invertible linear map $P$ unless $n$ is even and $P$ is skew-symmetric. It also gives uniqueness on connected domains whose boundary is non-characteristic at one regular point; by the hairy ball theorem, this condition on the boundary values holds for every immersion of the sphere in odd dimensions. If the equation is hyperbolic with a time function, the energy method gives uniqueness for $C^{1,1}$ maps, and $L^2$ stability with respect to all three data on Lipschitz domains. Both cases have versions with conditions on the midpoint alone. In $\R^3$ these results cover maps near every rotation except the quarter turns, near which we prove uniqueness when the midpoint is suitably nondegenerate.
\end{abstract}

\maketitle

\section{Introduction}\label{sec:intro}

Let $n\ge2$ and let $\Omega\subset\R^n$ be a bounded open set. Motivated by grid generation and image registration, Chen \cite{Chen16} and Zhou, Chen, Cai and Liao \cite{ZCCL17} asked whether two sufficiently smooth maps $\varphi,\psi:\Omega\to\R^n$ satisfying
\begin{equation}\label{eq:data}
\varphi=\psi \ \text{on }\partial\Omega,\qquad
\det D\varphi=\det D\psi \ \text{in }\Omega,\qquad
\curl\varphi=\curl\psi \ \text{in }\Omega
\end{equation}
must coincide. Here $\curl\varphi=D\varphi-D\varphi^\top$ is twice the skew part of the Jacobian; in two and three dimensions it carries the same information as the usual curl. Thus \eqref{eq:data} imposes $1+\binom n2$ interior conditions on $n$ unknown functions: formally a determined system for $n=2$, and an overdetermined one for $n\ge3$, where a prescribed curl must also satisfy compatibility conditions. The question arises in the variational principle method for constructing diffeomorphisms with prescribed Jacobian determinant and curl \cite{ZL22construct,VPReg}, where uniqueness ensures that the constructed map is well defined. In general the answer is no, even for the data most often prescribed in grid generation, $\varphi=\psi=\Id$ on $\partial\Omega$ and $\det D\varphi=\det D\psi=1$, and in the overdetermined case $n\ge3$ (Theorem~\ref{thm:nonuniq}(b)); uniqueness needs further hypotheses, such as those of Theorem~\ref{thm:main}. The curl cannot be left out. If $\varphi$ is a diffeomorphism of $\bar\Omega$ onto itself and $\xi$ is a volume-preserving diffeomorphism of $\bar\Omega$ equal to the identity near $\partial\Omega$, then $\xi\circ\varphi$ has the same boundary values and Jacobian determinant as $\varphi$.

The equation $\det D\varphi=f$ alone has been studied in depth since the work of Moser \cite{Mo65} on closed manifolds and of Dacorogna and Moser \cite{DM} on bounded domains. For positive $f$ of mean $1$ on smooth domains, it has solutions with $\varphi=\Id$ on $\partial\Omega$ in $C^{k+1,\alpha}$ if $f\in C^{k,\alpha}(\bar\Omega)$ \cite[Thm.~1]{DM} and in $W^{m+1,p}$ if $f\in W^{m,p}(\Omega)$, $p>\max(1,n/m)$ \cite[Thm.~1]{Ye94}. For other function spaces, $f$ without sign and differential forms, see \cite{RY96}, \cite{CDK09} and \cite{BaDa09,CDK12}. However, for every $c>0$ some continuous $f\colon[0,1]^2\to[1,1+c]$ is not the Jacobian determinant of a bi-Lipschitz map \cite[Thm.~1.2]{BK98} (see also \cite{McM98}), and on smooth uniformly convex domains, for each $p>1$, some $f\in L^p$ of mean $1$ with $\inf f>0$ has no solution in $W^{1,np}$ equal to $\Id$ on $\partial\Omega$ \cite[Main Theorem]{GKL21dir}. Solutions are not unique. On the unit disk, the twists rotating each circle $\{|x|=r\}$ by $2m\pi r^2$, $m\in\mathbb Z$, are solutions for $f\equiv1$ \cite[\S1.4.1]{CDK12} (see also \cite[p.~2]{DM}). On uniformly convex domains, every smooth solution is $s\circ\nabla\Phi$, where $\Phi$ is convex with $\det D^2\Phi=f$ and $\nabla\Phi(\Omega)=\Omega$, and $s$ is volume-preserving with $s=(\nabla\Phi)^{-1}$ on $\partial\Omega$ \cite[p.~372]{CD12}. For radial $f$ on the unit disk $B$ with $\inf f>0$, the radial solution is unique among radial maps \cite[\S1.1]{GKL21min}. Guerra, Koch and Lindberg proved that it is the unique minimizer of the $2p$-Dirichlet energy among the solutions in $W^{1,2p}(B,\R^2)$ equal to $\Id$ on $\partial B$ if $f\in L^p$ ($f\in L\log L$ if $p=1$) and $f(x)$ is at most the mean of $f$ on $\{|y|<|x|\}$ for almost every $x$. They also showed that for every $p_0>1$ some bounded radial $f$ has, for each $p\in[1,p_0]$, uncountably many minimizers among the solutions in $W^{1,2p}(B,B)$ equal to $\Id$ on $\partial B$, none of them symmetric \cite[Thm.~B]{GKL21min}; for $p=1$ this answers a question of H\'elein \cite[Question~9]{Ye94} in the negative. For even $n$ the two maps of Theorem~\ref{thm:nonuniq}(b) below are also twists, $x\mapsto O(|x|)x$ with $O(\rho)$ rotating $n/2$ orthogonal planes by a common angle, and they have the same curl.

The uniqueness results of \cite{Chen16,ZCCL17,ZL22} are perturbative. They concern $\psi=\Id$ and $\varphi=\Id+u$ with $\|u\|_{H^2_0(\Omega)}$ small (in \cite[Thm.~4.1]{ZL22}, below a threshold given by a Poincar\'e constant) and, in \cite[Thm.~4.4]{ZL22}, two maps that are close to each other in $H^2_0(\Omega)$, under an additional assumption on their composition.
Gruber \cite[Thm.~3.4]{Gruber} states that uniqueness holds for all smooth planar immersions; Theorem~\ref{thm:nonuniq} below shows that this is not so (Remark~\ref{rem:gruber}). Section~\ref{sec:prelim} fixes the notation and defines Lipschitz domains, regular boundary points and the spaces $C^1(\bar\Omega)$ and $C^{1,1}(\bar\Omega)$, whose elements are restrictions to $\bar\Omega$ of functions in $C^1(\R^n)$, with derivatives that are Lipschitz on bounded sets in the case of $C^{1,1}(\bar\Omega)$. We write $\|\cdot\|$ for the operator norm.

\subsection{The equation for the difference}\label{subsec:eq}
Let $h=\varphi-\psi$, $M_t=(1-t)D\psi+tD\varphi$ for $t\in[0,1]$, and
\begin{equation}\label{eq:A}
A=\int_0^1\cof M_t\,dt .
\end{equation}
Integrating Jacobi's formula along the segment from $D\psi$ to $D\varphi$ gives the pointwise identity $A:Dh=\det D\varphi-\det D\psi$ (Lemma~\ref{lem:jacobi}). Under \eqref{eq:data}, $h$ is curl free and vanishes on $\partial\Omega$. Its extension by zero is then curl free on $\R^n$, and $h=\nabla\chi$ for a potential $\chi$, with no assumption on the topology or the boundary regularity of $\Omega$ (Lemma~\ref{lem:reduction}). As $Dh=D^2\chi$ is symmetric, the skew part of $A$ drops out, and
\begin{equation}\label{eq:lin}
\sym A:D^2\chi=0\quad\text{in }\Omega,\qquad \nabla\chi=0\quad\text{on }\partial\Omega .
\end{equation}
Thus the Cauchy data of $\chi$ on $\partial\Omega$ are those of a locally constant function, and the extension of $h$ by zero solves an equation of the same form in a neighbourhood of $\bar\Omega$. Uniqueness means that such a solution with compact support must vanish. The type of \eqref{eq:lin} is that of the symmetric matrix $\sym A$, which depends on both maps, and this type organizes what follows. We call \eqref{eq:lin} elliptic at a point $x\in\Omega$ if $\sym A(x)$ is definite, hyperbolic if $\sym A(x)$ is nondegenerate with exactly one positive or exactly one negative eigenvalue, degenerate if $\sym A(x)$ is singular, and ultrahyperbolic if $\sym A(x)$ has at least two positive and at least two negative eigenvalues; on a set on which the type varies from point to point, \eqref{eq:lin} is of mixed type. In terms of $\chi$ alone, \eqref{eq:data} becomes the fully nonlinear problem
\begin{equation}\label{eq:scalar}
\det\big(D\psi+D^2\chi\big)=\det D\psi \ \text{in }\Omega,\qquad \nabla\chi=0\ \text{on }\partial\Omega ,
\end{equation}
which for $\psi=\Id$ is the Monge--Amp\`ere equation $\det(I+D^2\chi)=1$; in two dimensions it is a Monge--Amp\`ere equation with the symmetric shift $\sym D\psi$ (Remark~\ref{rem:2dtype}).

\subsection{The elliptic case}\label{subsec:ell}
The rows of $A$ are divergence free (Piola's identity), and the vector field $\chi\nabla\chi$ vanishes on $\partial\Omega$; integrating $A:D(\chi\nabla\chi)=\nabla\chi\cdot A\nabla\chi+\chi\,A:D^2\chi$ over $\Omega$ therefore gives
\[
\int_\Omega\nabla\chi\cdot(\sym A)\nabla\chi\,dx=0 .
\]
Matrices with positive definite symmetric part form a convex cone, and so do those with negative definite symmetric part; if $D\varphi$ and $D\psi$ lie in the same cone, then $\sym A$ is definite and $\chi$ is locally constant. Since the argument uses $\nabla\chi=0$ on $\partial\Omega$ but not the values of $\chi$ there, no assumption on $\Omega$ beyond boundedness is needed.

\begin{theorem}[Definite symmetric part]\label{thm:main}
Let $\Omega\subset\R^n$ be a bounded open set and let $\varphi,\psi\in C^1(\bar\Omega;\R^n)$.
\begin{enumerate}
\item[(a)] If $\varphi,\psi$ satisfy \eqref{eq:data} and $\sym D\varphi(x)$ and $\sym D\psi(x)$ are definite for every $x\in\Omega$, then $\varphi\equiv\psi$. This holds in particular if $\|D\varphi-I\|<1$ and $\|D\psi-I\|<1$ in $\Omega$.
\item[(b)] Suppose that $\varphi=\psi$ on $\partial\Omega$ and $\curl\varphi=\curl\psi$ in $\Omega$, and that there are $\sigma\in\{1,-1\}$ and $c>0$ with $\sigma\sym D\varphi\ge cI$ and $\sigma\sym D\psi\ge cI$ in $\Omega$. Then
\begin{equation}\label{eq:stabell}
\|\varphi-\psi\|_{L^2(\Omega)}\le c^{\,1-n}\,\|\det D\varphi-\det D\psi\|_* ,
\end{equation}
where $\|r\|_*=\sup\big\{\int_\Omega w\,r\,dx:\ w\in H^1(\Omega),\ \|\nabla w\|_{L^2(\Omega)}\le1\big\}$. If $\Omega$ is a Lipschitz domain, then $\|\det D\varphi-\det D\psi\|_*\le C_P\|\det D\varphi-\det D\psi\|_{L^2(\Omega)}$, where $C_P$ is the Poincar\'e--Wirtinger constant of $\Omega$.
\end{enumerate}
\end{theorem}

No smallness is assumed in (a), and the two maps need not be close to each other; the hypothesis forces $\det D\varphi\ne0$ (Lemma~\ref{lem:matrix}). In (b) the constant depends only on $n$ and $c$, not on $\max_{\bar\Omega}|D\varphi|$ or $\max_{\bar\Omega}|D\psi|$, so the common skew part $\frac12\curl\varphi$ may be arbitrarily large compared with $c$. The factor $c^{1-n}$ comes from the inequality $\sym\cof N\ge\cof\sym N$ for $\sym N>0$ (Lemma~\ref{lem:matrix}) and is the only power compatible with scaling. The norm $\|\cdot\|_*$ is the natural one, since for any two maps with $\varphi=\psi$ on $\partial\Omega$ one has $\|\det D\varphi-\det D\psi\|_*\le\max_{\bar\Omega}\|A\|\,\|\varphi-\psi\|_{L^2(\Omega)}$ (Remark~\ref{rem:twosided}). In particular, the right-hand side of \eqref{eq:stabell} is finite on every bounded open set, and \eqref{eq:stabell} is two-sided. In the plane the hypothesis of (a) is a condition on the data.

\begin{corollary}[Two dimensions]\label{thm:2d}
Let $\Omega\subset\R^2$ be a bounded open set, and let $\varphi,\psi\in C^1(\bar\Omega;\R^2)$ satisfy \eqref{eq:data} with common Jacobian determinant $f$ and common scalar curl $g=\partial_1\varphi_2-\partial_2\varphi_1$. If
\begin{equation}\label{eq:2dcond}
f>\tfrac14 g^2 \quad\text{in }\Omega ,
\end{equation}
then $\varphi\equiv\psi$.
\end{corollary}

For a rotation by the angle $\theta$ one has $f-g^2/4=\cos^2\theta$, and for the shear $x\mapsto(x_1+\gamma x_2,x_2)$ one has $f-g^2/4=1-\gamma^2/4$, whereas the near-identity condition of Theorem~\ref{thm:main}(a) requires $|\gamma|<1$. In the plane the proof gives uniqueness whenever $\sym(D\varphi+D\psi)$ is definite (Proposition~\ref{prop:sum}). For curl-free maps the boundary condition can force the elliptic case, in every dimension.

\begin{theorem}[Curl-free maps]\label{thm:id}
Let $\Omega\subset\R^n$ be a Lipschitz domain and $\psi_0\in C^1(\bar\Omega;\R^n)$, and suppose that $D\psi_0(x_0)$ is symmetric and positive definite at some regular point $x_0$ of $\partial\Omega$. Let $\varphi,\psi\in C^1(\bar\Omega;\R^n)$ satisfy $\varphi=\psi=\psi_0$ on $\partial\Omega$, $\curl\varphi=\curl\psi=0$ and $\det D\varphi=\det D\psi>0$ in $\Omega$. Then $\varphi\equiv\psi$. In particular, a curl-free map $\varphi\in C^1(\bar\Omega;\R^n)$ with $\varphi=\Id$ on $\partial\Omega$ and $\det D\varphi\equiv1$ is the identity.
\end{theorem}

The boundary condition forces $D\varphi$ and $D\psi$ to be positive definite in $\Omega$, and Theorem~\ref{thm:main} then applies. For $\psi_0=\Id$ this answers the question left open in \cite[\S4.3.3]{Chen16}, whether $\det D\varphi=1$, $\curl\varphi=0$ and $\varphi|_{\partial\Omega}=\Id$ force $\varphi=\Id$, and it is the analogue in $C^1(\bar\Omega)$, without smallness, of \cite[Thm.~4.1]{ZL22} and of the ``simple case'' of \cite{ZCCL17}.
For potentials, the theorem says that $\det D^2\Phi=f>0$ in $\Omega$ with $\nabla\Phi=\nabla\Phi_0$ on $\partial\Omega$ has at most one solution $\Phi\in C^2(\bar\Omega)$ up to an additive constant, without any convexity assumption on $\Phi$, as soon as $\Phi_0\in C^2(\bar\Omega)$ has $D^2\Phi_0>0$ at one regular boundary point. In even dimensions the sign condition cannot be dropped (Remark~\ref{rem:MA}); for odd $n$ we do not know. In every dimension, the condition $\curl\varphi=\curl\psi=0$ cannot be weakened to $\curl\varphi=\curl\psi$, even for $\psi_0=\Id$ and $\det D\varphi=\det D\psi=1$, by Theorem~\ref{thm:nonuniq}(b). For real-analytic maps the curls need only be equal, and the sign condition can be dropped (Theorem~\ref{thm:bv}(a)).

\subsection{Non-uniqueness}\label{subsec:non}
Without the definiteness hypothesis, uniqueness fails in every dimension. In even dimensions the counterexamples come from a reflection. For a skew-symmetric $K$ and a potential $u$, the maps $Kx\pm\nabla u$ have Jacobian matrices $K\pm D^2u$, and since $K-D^2u=-(K+D^2u)^\top$, the two determinants agree when $n$ is even. In odd dimensions they come from a lifting. Let $\Sq(x)=\big(\frac12(x_1^2+x_2^2),x_3,\dots,x_n\big)$. A pair with the same data on a bounded open set $D\subset\R^{n-1}$ with $\bar D\subset(0,\infty)\times\R^{n-2}$ gives, after a normalization, a pair with the same data on $\Sq^{-1}(D)\subset\R^n$, whose common Jacobian determinant is that of the given pair composed with $\Sq$; here $\overline{\Sq^{-1}(D)}$ is homeomorphic to $S^1\times\bar D$, and the lifted maps commute with the rotations of the $(x_1,x_2)$-plane (Proposition~\ref{prop:lift}).

\begin{theorem}[Non-uniqueness]\label{thm:nonuniq}
\begin{enumerate}
\item[(a)] Let $n$ be even, let $\Omega\subset\R^n$ be a bounded open set, let $K\in\R^{n\times n}$ be skew-symmetric, and let $u\in C^2(\bar\Omega)$ satisfy $\nabla u=0$ on $\partial\Omega$ and $\nabla u\not\equiv0$. Then
\[
\varphi(x)=Kx-\nabla u(x),\qquad \psi(x)=Kx+\nabla u(x)
\]
are distinct maps in $C^1(\bar\Omega;\R^n)$ satisfying \eqref{eq:data}, with $\curl\varphi=\curl\psi=2K$.
\item[(b)] Let $n\ge2$ and let $B\subset\R^n$ be the open unit ball. There are two distinct $C^\infty$ diffeomorphisms $\varphi,\psi$ of $\bar B$ onto itself, both equal to the identity on $\{3/4\le|x|\le1\}$, with $\det D\varphi=\det D\psi=1$ and $\curl\varphi=\curl\psi$ in $B$.
\item[(c)] Let $n\ge3$ be odd, and let $\Omega=\{x\in\R^n:(\frac12(x_1^2+x_2^2)-2)^2+x_3^2+\dots+x_n^2<1\}$, whose closure is homeomorphic to $S^1\times\bar B^{n-1}$. There are two distinct maps $\varphi,\psi$ that are real-analytic in a neighbourhood of $\bar\Omega$, are diffeomorphisms of $\bar\Omega$ onto itself with positive Jacobian determinant, and satisfy \eqref{eq:data}.
\end{enumerate}
\end{theorem}

On the unit disk, part (a) with $K$ the rotation by $90^\circ$ and $u=(1-|x|^2)^3/20$ gives the maps $x\mapsto Kx\pm\frac3{10}(1-|x|^2)^2x$, which are $C^\infty$ diffeomorphisms of the closed disk onto itself with the same boundary values, the same Jacobian determinant, with values in $[0.98,1.09]$, and the same curl $2$ (Example~\ref{ex:disk}). In the plane the common Jacobian determinant of the pair in (a) is $f=g^2/4+\det D^2u$, where $g$ is the common scalar curl, and $\det D^2u$ has zero mean and is positive somewhere (Remark~\ref{rem:planar}). Corollary~\ref{thm:2d} is therefore sharp, in the sense that its conclusion can fail for data with $f<g^2/4$ on an open set, and on an annulus even for data with $f<g^2/4$ on $\bar\Omega$ (Example~\ref{ex:annulus}). The reflection uses $\det(-M^\top)=\det M$, which holds only for even $n$, and in odd dimensions it never produces a counterexample (Remark~\ref{rem:nonuniq}). For even $n=2\ell$, the maps of part (b) are twists $x\mapsto O(|x|)x$, where $O(\rho)$ rotates each of $\ell$ orthogonal planes by the same angle $\alpha(\rho)$. Every such twist preserves volume, and the twists with the angles $\vartheta\mp\beta$ differ by the gradient $2\sin\beta(|x|)\,x$ if $\vartheta=\pi/2$ on the support of $\beta$. For $n=2$ their common curl equals $2$ near the centre and exceeds $2$ somewhere (Section~\ref{subsec:nonuniq}), which is consistent with Corollary~\ref{thm:2d}. For odd $n$, part (b) lifts the pair of part (b) in dimension $n-1$ and grafts the lift into a volume-preserving map that rotates circles about the subspace $\{x_1=x_2=0\}$, and part (c) lifts reflection pairs from dimension $n-1$. For $n=3$ the maps of part (c) are explicit, with Jacobian determinant in $[\frac{74}{75},\frac{26}{25}]$ (Example~\ref{ex:torus}). In (c) the solid torus cannot be replaced by a ball. By Theorem~\ref{thm:bv}(b) below, if two distinct maps that are real-analytic in a neighbourhood of a closed ball in odd dimensions have the same data, then neither is a diffeomorphism, and their Jacobian determinant vanishes somewhere on the sphere. If the common Jacobian determinant may vanish, pairs with the same data exist on every bounded open set in every dimension, for instance $M\nabla\chi$ and $(M-I)\nabla\chi$ with $\det M=\det(M-I)$ (Remark~\ref{rem:degenerate}).

\subsection{Beyond the elliptic case}\label{subsec:an}
If $\sym A$ is indefinite, the integral identity of Section~\ref{subsec:ell} gives no information. Two classical tools still apply: Holmgren's theorem for real-analytic maps, regardless of the type, and the energy method for maps of finite regularity when $\sym A$ has Lorentzian signature. A map is \emph{real-analytic in a neighbourhood of $\bar\Omega$} if it is the restriction of a real-analytic map on an open set containing $\bar\Omega$.

\begin{theorem}[Real-analytic maps]\label{thm:analytic}
Let $\Omega\subset\R^n$ be a bounded open set, and let $\varphi,\psi$ be real-analytic in a neighbourhood of $\bar\Omega$ and satisfy \eqref{eq:data}. If there is $\tau\in C^1(\bar\Omega)$ with $\nabla\tau\cdot\sym A\,\nabla\tau\ne0$ at every point of $\bar\Omega$, then $\varphi\equiv\psi$.
\end{theorem}

The hypothesis says that the level sets of $\tau$ are non-characteristic for \eqref{eq:lin}; it involves neither the sign nor the rank of $\sym A$, which may be degenerate or change type in $\Omega$. The proof is a standard sweep with Holmgren's theorem; it works because the boundary condition lets the sweep start outside $\bar\Omega$. Near a linear map the theorem gives a dichotomy.

\begin{corollary}[Real-analytic maps near a linear map]\label{cor:analytic}
Let $P\in\R^{n\times n}$.
\begin{enumerate}
\item[(a)] Suppose that $\sym\cof P\ne0$, and put $\rho=\|\sym\cof P\|$ and $\varepsilon'_P=\big(\|P\|^{n-1}+\rho\big)^{1/(n-1)}-\|P\|$. Let $\Omega\subset\R^n$ be a bounded open set and $0<\varepsilon<\varepsilon'_P$. If $\varphi,\psi$ are real-analytic in a neighbourhood of $\bar\Omega$, satisfy \eqref{eq:data}, and $\|D\varphi-P\|\le\varepsilon$, $\|D\psi-P\|\le\varepsilon$ on $\bar\Omega$, then $\varphi\equiv\psi$.
\item[(b)] One has $\sym\cof P=0$ if and only if either $\operatorname{rank}P\le n-2$, or $n$ is even and $P$ is invertible and skew-symmetric. In both cases, for every $\varepsilon>0$ there are two distinct polynomial maps that satisfy \eqref{eq:data} on the unit ball $B$ and whose Jacobian matrices are within $\varepsilon$ of $P$ on $\bar B$; if $P$ is invertible, they can be chosen to be diffeomorphisms of $\bar B$ onto $P(\bar B)$.
\end{enumerate}
\end{corollary}

So real-analytic maps near $P$ are determined by \eqref{eq:data} if and only if $\sym\cof P\ne0$; for invertible $P$ this fails only if $n$ is even and $P$ is skew-symmetric. Theorem~\ref{thm:analytic} needs a function $\tau$ on all of $\bar\Omega$. On a connected domain one non-characteristic boundary point suffices, and whether a boundary point is non-characteristic depends only on the boundary values. We say that the common boundary value $g$ of $\varphi$ and $\psi$ is an \emph{immersion} of $\partial\Omega$ if every point of $\partial\Omega$ is regular and $D\psi(x)$ is injective on the tangent hyperplane of $\partial\Omega$ at every $x\in\partial\Omega$; by Lemma~\ref{lem:bdryA}, this is a condition on $g$.

\begin{theorem}[Real-analytic maps: the boundary values]\label{thm:bv}
Let $\Omega\subset\R^n$ be a bounded open set, and let $\varphi,\psi$ be real-analytic in a neighbourhood of $\bar\Omega$ and satisfy \eqref{eq:data}.
\begin{enumerate}
\item[(a)] If $\Omega$ is connected and $\nu\cdot\cof D\psi(x_0)\,\nu\ne0$ at some regular point $x_0\in\partial\Omega$ with outward unit normal $\nu$, then $\varphi\equiv\psi$. This holds in particular if $\varphi=\psi=\psi_0$ on $\partial\Omega\cap U'$ for a neighbourhood $U'$ of $x_0$ and some $\psi_0\in C^1(\R^n;\R^n)$ with $\sym D\psi_0(x_0)$ definite, for instance $\psi_0=\Id$.
\item[(b)] Let $n$ be odd, let $\partial\Omega$ be of class $C^1$, and suppose that there is $p\in\R^n$ with $(x-p)\cdot\nu(x)>0$ for every $x\in\partial\Omega$, as for a ball. If the common boundary value of $\varphi$ and $\psi$ is an immersion of $\partial\Omega$, then $\varphi\equiv\psi$.
\end{enumerate}
\end{theorem}

By Lemma~\ref{lem:bdryA}, $\nu\cdot\cof D\psi(x_0)\,\nu=\det[\partial_{\tau_1}g(x_0),\dots,\partial_{\tau_{n-1}}g(x_0),\nu]$, where $\tau_1,\dots,\tau_{n-1}$ is a suitably oriented orthonormal basis of the tangent hyperplane at $x_0$. The hypotheses of both parts therefore concern the boundary values alone, and that of (a) says that $\partial\Omega$ is non-characteristic for \eqref{eq:lin} at $x_0$. The hypothesis of (b) holds, for instance, if the prescribed Jacobian determinant has no zero on $\partial\Omega$. In particular, for real-analytic maps the data most often prescribed in grid generation, $\varphi=\Id$ on $\partial\Omega$ together with any Jacobian determinant and curl, determine the map on every connected bounded open set with a regular boundary point, in every dimension. Likewise, for real-analytic maps the conclusion of Theorem~\ref{thm:id} holds in its setting with equal, not necessarily vanishing, curls and without the sign condition. Part (b) comes from the hairy ball theorem. If $\varphi\not\equiv\psi$, part (a) forces $\nu\cdot\cof D\psi\,\nu=0$ on $\partial\Omega$, so that $\cof D\psi\,\nu$ is a tangent vector field without zeros on $\partial\Omega$; a degree argument excludes such a field in odd dimensions. If $\partial\Omega$ is smooth and $\Omega$ connected, the same argument shows more generally that $\varphi\equiv\psi$ as soon as the boundary values are an immersion on one component of $\partial\Omega$ with nonzero Euler characteristic (Remark~\ref{rem:obstruction}(1)). At a vertex $x_0$ of a convex polytope, the argument of (a) gives $\varphi\equiv\psi$ whenever $\sym\cof D\psi(x_0)\ne0$, even if every regular boundary point is characteristic (Remark~\ref{rem:obstruction}(5)). Both parts of Theorem~\ref{thm:bv} fail for $C^\infty$ maps, even with Jacobian determinant $1$, by Theorem~\ref{thm:nonuniq}(b). For maps of finite regularity Holmgren's theorem is not available, and the energy method needs a time function.

\begin{definition}\label{def:time}
Let $G:\bar\Omega\to\Sym(n)$ be continuous. A function $\tau\in C^{1,1}(\bar\Omega)$ is a \emph{time function} for $G$ if, for every $x\in\bar\Omega$, the matrix $G(x)$ is nondegenerate with exactly one positive eigenvalue and $\nabla\tau(x)\cdot G(x)\nabla\tau(x)>0$.
\end{definition}

That is, $G(x)$ is the inverse of a Lorentzian metric, $G:D^2$ is a wave operator, and $d\tau$ is timelike; by Lemma~\ref{lem:lorentz}, $G$ is then negative definite on the $G$-orthogonal complement of $\nabla\tau$.

\begin{theorem}[Hyperbolic case]\label{thm:hyp}
Let $\Omega\subset\R^n$ be a bounded open set, let $\varphi,\psi\in C^{1,1}(\bar\Omega;\R^n)$, and suppose that there are $\sigma\in\{1,-1\}$ and a time function $\tau$ for $G=\sigma\sym A$, with $A$ given by \eqref{eq:A}.
\begin{enumerate}
\item[(a)] If $\varphi,\psi$ satisfy \eqref{eq:data}, then $\varphi\equiv\psi$.
\item[(b)] If $\Omega$ is a Lipschitz domain, then, whether or not \eqref{eq:data} holds,
\begin{equation}\label{eq:stab}
\|\varphi-\psi\|_{L^2(\Omega)}\le C\Big(\|\det D\varphi-\det D\psi\|_{L^2(\Omega)}+\|\curl\varphi-\curl\psi\|_{L^2(\Omega)}+\|\varphi-\psi\|_{L^2(\partial\Omega)}\Big),
\end{equation}
where $L^2(\partial\Omega)$ is taken with respect to $\Hn$, and $C$ depends only on $n$, on $\osc_{\bar\Omega}\tau$, on upper bounds for $|D\varphi|$, $|D\psi|$ and $|\nabla\tau|$ on $\bar\Omega$ and for the Lipschitz constants of $D\varphi$, $D\psi$ and $\nabla\tau$ on $\bar\Omega$, and on a positive lower bound for
\begin{equation}\label{eq:cstar}
c_*=\min_{x\in\bar\Omega}\ \min_{|v|=1}\Big((G\nabla\tau\cdot v)^2-\tfrac12\,(v\cdot Gv)\,(\nabla\tau\cdot G\nabla\tau)\Big),
\end{equation}
which is positive by Lemma~\ref{lem:lorentz} and compactness.
\end{enumerate}
\end{theorem}

No smallness is assumed. In (b) the constant depends on the pair through $c_*$ and the other quantities listed, so \eqref{eq:stab} is uniform only over classes of pairs in which these are controlled, such as the class of Corollary~\ref{cor:linear}(b). The proof is the classical energy method for hyperbolic equations (see \cite[\S2.4.3]{Evans} for the wave equation and \cite[Ch.~4]{Alinhac} for Lorentzian wave operators), and we do not claim novelty for the method.
What is specific to \eqref{eq:data} is again the boundary condition. Since $h=0$ on $\partial\Omega$, the energy identity can be applied to the extension of $h$ by zero on $\R^n$, without boundary terms and whatever the causal character of $\partial\Omega$; for the Dirichlet problem for the potential, uniqueness can fail (Remark~\ref{rem:analytic}(1)). In (b) the derivatives of $h$ enter only through $G:Dh$ and $\curl h$, which gives stability with respect to all three data, whereas Theorem~\ref{thm:main}(b) needs equal curls and boundary values. The boundary term can be restricted to the part of $\partial\Omega$ on which the outward normal is not future-directed and causal (Remark~\ref{rem:energy}(2)). Near a linear map $P$, the type of \eqref{eq:lin} is that of $\sym\cof P$.

\begin{corollary}[Maps near a linear map]\label{cor:linear}
Let $P\in\R^{n\times n}$ and $\sigma\in\{1,-1\}$ be such that $\sigma\sym\cof P$ is nondegenerate with exactly one positive eigenvalue. Let $\mu>0$ be the smallest absolute value of an eigenvalue of $\sym\cof P$, put $\varepsilon_P=\big(\|P\|^{n-1}+\mu\big)^{1/(n-1)}-\|P\|$, and let $0<\varepsilon<\varepsilon_P$.
\begin{enumerate}
\item[(a)] Let $\Omega\subset\R^n$ be a bounded open set. If $\varphi,\psi\in C^{1,1}(\bar\Omega;\R^n)$ satisfy \eqref{eq:data} and $\|D\varphi-P\|\le\varepsilon$, $\|D\psi-P\|\le\varepsilon$ on $\bar\Omega$, then $\varphi\equiv\psi$.
\item[(b)] Let $\Omega\subset\R^n$ be a Lipschitz domain. For every $L\ge0$ there is $C$, depending only on $n$, $P$, $\sigma$, $\varepsilon$, $L$ and $\diam\Omega$, such that \eqref{eq:stab} holds for all $\varphi,\psi\in C^{1,1}(\bar\Omega;\R^n)$ with $\|D\varphi-P\|\le\varepsilon$ and $\|D\psi-P\|\le\varepsilon$ on $\bar\Omega$ and with $D\varphi$, $D\psi$ Lipschitz on $\bar\Omega$ with constant at most $L$.
\end{enumerate}
\end{corollary}

For $n=2$ the hypothesis on $P$ means $\det\sym P<0$. For $n=3$ it means that $\sym P$ is indefinite and $\det\sym P\cdot\det P\ne0$, with $\sigma$ the sign of $\det\sym P\cdot\det P$; moreover, $\sym\cof P$ is positive definite if and only if $\sym P$ is definite (Lemma~\ref{lem:cof}). For the rotation $R_\theta$ of $\R^3$ by the angle $\theta\in[0,\pi]$ about a unit vector $e$, one has $\sym\cof R_\theta=\cos\theta\,(I-e\otimes e)+e\otimes e$ (Remark~\ref{rem:rot}), so $R_\theta$ is of elliptic type for $\theta<\pi/2$ and of hyperbolic type for $\theta>\pi/2$, with time function $x\cdot e$. Hence, for every $\theta\ne\pi/2$, two maps with the same data whose Jacobian matrices are uniformly close to $R_\theta$ coincide: $C^1$ maps if $\theta<\pi/2$, by Theorem~\ref{thm:main}, and $C^{1,1}$ maps if $\theta>\pi/2$, by Corollary~\ref{cor:linear}. The closeness thresholds tend to $0$ as $\theta\to\pi/2$, whereas the threshold $\sqrt2-1$ of Corollary~\ref{cor:analytic}(a) for real-analytic maps does not depend on $\theta$. In three dimensions the hyperbolic case also contains uniqueness classes that are not perturbative (Theorem~\ref{thm:axis}). For $n\ge4$ the matrix $\sym\cof P$ can have $p\ge2$ positive and $q\ge2$ negative eigenvalues, in which case Theorem~\ref{thm:hyp} does not apply.

\subsection{Conditions on the midpoint}\label{subsec:mid}
The hypotheses of Theorems~\ref{thm:analytic} and~\ref{thm:hyp} concern $\sym A$, which depends on both maps, and those of Corollaries~\ref{cor:analytic}(a) and~\ref{cor:linear} the closeness of both Jacobian matrices to a linear map. Conditions on the midpoint $m=\frac12(\varphi+\psi)$ alone also suffice, with no restriction on the size of $D\varphi-D\psi$.

\begin{theorem}[Conditions on the midpoint]\label{thm:mid}
Let $\Omega\subset\R^n$ be a bounded open set, and let $m=\frac12(\varphi+\psi)$.
\begin{enumerate}
\item[(a)] Let $\varphi,\psi\in C^1(\bar\Omega;\R^n)$ satisfy \eqref{eq:data}, and suppose that at every $x\in\Omega$ one of the following holds: (i) $\sym Dm(x)$ is definite; (ii) $n$ is odd and $\sym Dm(x)$ is semidefinite; (iii) $n=3$ and $\sym\cof Dm(x)$ is positive semidefinite. Then $\varphi\equiv\psi$.
\item[(b)] Let $\varphi,\psi\in C^{1,1}(\bar\Omega;\R^n)$ satisfy \eqref{eq:data}. If there are $\sigma\in\{1,-1\}$ and a time function for $\sigma\sym\cof Dm$, then $\varphi\equiv\psi$.
\end{enumerate}
\end{theorem}

Part (a) is pointwise. Unless $\varphi\equiv\psi$, the matrix $D(\varphi-\psi)=2H$, where $H=\frac12(D\varphi-D\psi)$, is definite at some point of $\Omega$ (Lemma~\ref{lem:hess}), and at such a point each of (i)--(iii) gives $\det(Dm+H)\ne\det(Dm-H)$ (Lemma~\ref{lem:pert}). Case (i) contains Theorem~\ref{thm:main}(a) and, for $n=2$, Proposition~\ref{prop:sum}(a), but gives no stability estimate. For $n=3$, case (iii) contains the other two, and it adds to them only points at which $Dm$ is singular, since at points where $Dm$ is invertible it is case (ii) (Lemma~\ref{lem:matrix} and Remark~\ref{rem:midE}(2)). For even $n$, case (ii) cannot be added, since the pairs of Theorem~\ref{thm:nonuniq}(a) have $\sym Dm=0$ (Remark~\ref{rem:midE}(4)). Part (b) rests on the observation that on the first level set of $\tau$ that meets the support of $\varphi-\psi$, the matrix $D\varphi-D\psi$ has rank at most one, so that $A=\cof Dm$ there (Lemma~\ref{lem:slice}). The energy identity is then applied on a thin slab. For $n=2$, part (b) is Proposition~\ref{prop:sum}(b). For a linear midpoint $Px+c$ in $\R^3$, Theorem~\ref{thm:mid} gives uniqueness for $C^1$ maps if $\sym\cof P$ is positive semidefinite and for $C^{1,1}$ maps if it is nondegenerate; the remaining cases reduce to two scalar equations (Corollary~\ref{cor:linmid} and Remark~\ref{rem:linmid}).

\subsection{The degenerate case}\label{subsec:deg}
If $P\in\R^{3\times3}$ is invertible with $\det\sym P=0$, then $\sym\cof P$ is singular, and neither Theorem~\ref{thm:main} nor Corollary~\ref{cor:linear} applies on any neighbourhood of $P$. The basic example is the quarter turn $R$, the rotation by $90^\circ$ about $e_3$, for which $\sym\cof R=e_3\otimes e_3$. In the plane, uniqueness fails in this degenerate case, since the pairs of Theorem~\ref{thm:nonuniq}(a) have midpoint $\frac12(\varphi+\psi)=Kx$, whose Jacobian has vanishing symmetric part. In three dimensions the type of \eqref{eq:lin} near $R$ is governed by the horizontal part of the midpoint $m=\frac12(\varphi+\psi)$. Write $x=(x',x_3)$ and $m=(m',m_3)$, and let
\begin{equation}\label{eq:Sprime}
S'=\sym D'm'\in\Sym(2),\qquad D'm'=(\partial_jm_i)_{i,j\le2},
\end{equation}
be the symmetric part of the horizontal Jacobian of $m'$. If $\varphi,\psi$ satisfy \eqref{eq:data}, $\|D\varphi-R\|\le\varepsilon$ and $\|D\psi-R\|\le\varepsilon$, then $\sym A$ has the signature of $S'$ together with one positive eigenvalue at every point at which both eigenvalues of $S'$ have modulus at least $29\varepsilon^2$ (Lemma~\ref{lem:typeR}). Since these eigenvalues have modulus at most $\varepsilon$, this can happen only for $\varepsilon\le\frac1{29}$. Corollary~\ref{cor:quarter} gives uniqueness for $C^{1,1}$ maps if $S'\ge\delta I$, if $S'\le-\delta I$, or if $S'$ has an eigenvalue $\ge\delta$ everywhere and there is a suitable horizontal time function, where $\delta\ge29\varepsilon^2$ and $\varepsilon\le\frac1{29}$; in the first case $C^1$ suffices. It is the case $P=R$ of a result near every invertible $P\in\R^{3\times3}$ with $\det\sym P=0$ (Theorem~\ref{thm:degP}). With Theorem~\ref{thm:mid}, the closeness of both maps to $R$ can be replaced by the condition $\|Dm-R\|\le\varepsilon$ on the midpoint alone, for any $\varepsilon<1$, and the thresholds improve (Corollary~\ref{cor:midR}): $S'\ge\frac{\varepsilon^2}{1-\varepsilon}I$ suffices for $C^1$ maps, $S'$ negative definite for $C^{1,1}$ maps, and in the third case $\delta>\frac{\varepsilon^2}{1-\varepsilon}$. Since the eigenvalues of $S'$ have modulus at most $\varepsilon$, the first and the third condition can hold only for $\varepsilon\le\frac12$. In the first case $\sym Dm$ is positive semidefinite, so this case, like the first case of Corollary~\ref{cor:quarter}, is an instance of Theorem~\ref{thm:mid}(a). Two maps with the same data whose midpoint is $Rx+c$ coincide (Remark~\ref{rem:midE}(3)). The fully degenerate case $S'\equiv0$ means that $m'(x)=\lambda Jx'+c$ on each connected component of each horizontal section of $\Omega$, where $\lambda\in\R$ and $c\in\R^2$ may depend on the section and on the component (Lemma~\ref{lem:Szero}). If they are the same for all sections and components, Proposition~\ref{prop:quarter} gives uniqueness under a sign or closeness condition, the opposite of the planar conclusion. For real-analytic maps uniqueness holds on a full neighbourhood of $R$ (Corollary~\ref{cor:analytic}(a)); for maps of finite regularity this is open (Section~\ref{sec:open}).

\subsection{Summary and organization}\label{subsec:summary}
Table~\ref{tab:summary} lists the results. Corollary~\ref{thm:2d} and Theorem~\ref{thm:id} give uniqueness among all $C^1$ maps with the given data, and Theorem~\ref{thm:bv} among all real-analytic maps, because their hypotheses concern the data. Theorem~\ref{thm:main}, Corollaries~\ref{cor:analytic}(a) and~\ref{cor:linear}, and Theorem~\ref{thm:axis} give uniqueness classes: their hypotheses concern each map separately, and a map outside the class with the same data is not excluded. Such a class still certifies a constructed map. For instance, a map whose Jacobian matrix has definite symmetric part is the only map with this property and with its data. The remaining results are criteria on the pair, through $\sym A$ or the midpoint; they say which pairs cannot be counterexamples, and so constrain any search for one.

\begin{table}[ht]
\small
\caption{The main results. Under ``hypothesis on'', \emph{data} means a condition on the data \eqref{eq:data} only, \emph{each map} a condition on each map separately, \emph{pair} a condition on $\sym A$ or on the pair, and \emph{midpoint} a condition on $m=\frac12(\varphi+\psi)$ only; for these results the type is that of $\sym\cof Dm$.}\label{tab:summary}
\setlength{\tabcolsep}{4pt}
\begin{tabular}{lllll}
\hline
Result & Type & Hypothesis on & Regularity & Domain\\
\hline
Thm.~\ref{thm:main} & elliptic & each map & $C^1$ & bounded open\\
Cor.~\ref{thm:2d} ($n=2$) & elliptic & data & $C^1$ & bounded open\\
Thm.~\ref{thm:id} & elliptic & data & $C^1$ & Lipschitz\\
Prop.~\ref{prop:sum} ($n=2$) & elliptic; hyperbolic & pair & $C^1$; $C^{1,1}$ & bounded open\\
Thm.~\ref{thm:nonuniq}(a) ($n$ even) & counterexamples & --- & $C^1$ & bounded open\\
Thm.~\ref{thm:nonuniq}(b) & counterexamples & --- & $C^\infty$ & ball\\
Thm.~\ref{thm:nonuniq}(c) ($n$ odd) & counterexamples & --- & real-analytic & solid torus\\
Ex.~\ref{ex:annulus} ($n=2$) & counterexamples\textsuperscript{$\ddagger$} & --- & real-analytic & annulus\\
Thm.~\ref{thm:analytic}, Cor.~\ref{cor:analytic} & any & pair; each map & real-analytic & bounded open\\
Thm.~\ref{thm:bv} & any & data & real-analytic & connected; star-shaped\\
Thm.~\ref{thm:hyp}, Cor.~\ref{cor:linear} & hyperbolic & pair; each map & $C^{1,1}$ & bounded open\textsuperscript{$*$}\\
Thm.~\ref{thm:axis} ($n=3$) & hyperbolic & each map & $C^{1,1}$ & bounded open\\
Thm.~\ref{thm:mid}(a) & elliptic & midpoint & $C^1$ & bounded open\\
\quad ($n$ odd) & semidefinite & midpoint & $C^1$ & bounded open\\
Thm.~\ref{thm:mid}(b) & hyperbolic & midpoint & $C^{1,1}$ & bounded open\\
Thm.~\ref{thm:degP}, Cor.~\ref{cor:quarter} ($n=3$) & elliptic; hyperbolic\textsuperscript{$\dagger$} & pair & $C^{1,1}$ or $C^1$ & bounded open\\
Cor.~\ref{cor:midR}(a) ($n=3$) & semidefinite\textsuperscript{$\dagger$} & midpoint & $C^1$ & bounded open\\
Cor.~\ref{cor:midR}(b) ($n=3$) & hyperbolic\textsuperscript{$\dagger$} & midpoint & $C^{1,1}$ & bounded open\\
Prop.~\ref{prop:quarter} ($n=3$) & degenerate & pair & $C^1$ & bounded open\\
\hline
\multicolumn{5}{l}{\textsuperscript{$*$}\,The stability estimates are proved on Lipschitz domains.}\\
\multicolumn{5}{l}{\textsuperscript{$\dagger$}\,For maps near an invertible $P$ with $\det\sym P=0$, such as the quarter turn.}\\
\multicolumn{5}{l}{\textsuperscript{$\ddagger$}\,Of hyperbolic type on $\bar\Omega$, without a time function.}
\end{tabular}
\end{table}

The tools (Piola's identity, Holmgren's theorem and the energy method) are classical, and we do not claim novelty for them, nor for the identity $A:Dh=\det D\varphi-\det D\psi$ or the observation that $h$ is a gradient. The contributions of the paper are the reduction of \eqref{eq:data}, through the extension of $h$ by zero, to the linear problem \eqref{eq:lin} on every bounded open set, regardless of its topology and boundary, together with the organization of the problem by the type of \eqref{eq:lin}; uniqueness and stability without smallness in the elliptic case, including the case of curl-free maps raised in \cite{Chen16}; counterexamples in every dimension, by a reflection and by twists in even dimensions and by a lifting from dimension $n-1$ to $n$ in odd dimensions, which show that \cite[Thm.~3.4]{Gruber} does not hold as stated; for real-analytic maps, a dichotomy near linear maps and uniqueness from the boundary values at one point, which in odd dimensions separates the ball from the solid torus; uniqueness and stability with respect to all three data in the hyperbolic case; uniqueness under conditions on the midpoint of the pair alone; and an analysis near the quarter turns of $\R^3$, the only rotations not covered otherwise. For the data most often prescribed in grid generation, $\varphi=\Id$ on $\partial\Omega$ and $\det D\varphi\equiv1$, uniqueness holds in the plane when the curl satisfies $|g|<2$ (Corollary~\ref{thm:2d}), on Lipschitz domains in every dimension when the curl vanishes (Theorem~\ref{thm:id}), and for real-analytic maps in every dimension and for every curl, on connected bounded open sets with a regular boundary point (Theorem~\ref{thm:bv}(a)); it fails for $C^\infty$ maps on the ball in every dimension (Theorem~\ref{thm:nonuniq}(b)), and in the plane the borderline case $|g|\le2$ is open (Section~\ref{sec:open}).

Section~\ref{sec:prelim} contains the reduction to \eqref{eq:lin}, the divergence identity for cofactor matrices and two matrix lemmas. Theorems~\ref{thm:main} and~\ref{thm:id} are proved in Section~\ref{sec:main}; the planar results and Theorem~\ref{thm:nonuniq} in Section~\ref{sec:2d}, which also discusses \cite{Gruber} and contains the lifting; Theorem~\ref{thm:analytic}, Corollary~\ref{cor:analytic} and Theorem~\ref{thm:bv} in Section~\ref{sec:analytic}; Theorem~\ref{thm:hyp}, Corollary~\ref{cor:linear} and Theorem~\ref{thm:axis} in Section~\ref{sec:energy}; Theorem~\ref{thm:mid} in Section~\ref{sec:mid}; and the degenerate case in Section~\ref{sec:quarter}. Section~\ref{sec:open} lists open problems.

\section{Preliminaries}\label{sec:prelim}

\emph{Notation.} We write $(DF)_{ij}=\partial_jF_i$, $M:N=\operatorname{tr}(M^\top N)$, $w\otimes v=wv^\top$, $\sym M=\frac12(M+M^\top)$ and $\skw M=\frac12(M-M^\top)$, and $\Sym(n)$ is the space of symmetric $n\times n$ matrices. For $F\in C^1$ we set $\curl F=DF-DF^\top$, twice the skew part of $DF$; thus $\curl$ is linear, and $\curl F=0$ means that $DF$ is symmetric. In two dimensions we identify $\curl F$ with the scalar $\partial_1F_2-\partial_2F_1$, and in three dimensions with the vector $\nabla\times F$, so that \eqref{eq:data} has its usual meaning there. The cofactor matrix $\cof M$ is the matrix of cofactors of $M$; it is a polynomial in the entries of $M$, and $\cof M=(\det M)M^{-\top}$ for invertible $M$. For $M\in\Sym(n)$ we write $M>0$ if $M$ is positive definite, $M\ge cI$ if $M-cI$ is positive semidefinite, and we call $M$ definite if $M>0$ or $-M>0$. For vectors, $|\cdot|$ is the Euclidean norm; for matrices, $|M|=(M:M)^{1/2}$ is the Frobenius norm and $\|M\|$ the operator norm, so $\|M\|\le|M|$. The norm $|\curl F|$ is always that of the matrix $DF-DF^\top$; it equals $\sqrt2$ times the absolute value of the scalar curl for $n=2$, and $\sqrt2|\nabla\times F|$ for $n=3$. We write $J=\big(\begin{smallmatrix}0&-1\\1&0\end{smallmatrix}\big)$ for the rotation of $\R^2$ by $90^\circ$, and $v^\perp=Jv$ for $v\in\R^2$. For a real function $f$ on a set $E$, $\osc_Ef=\sup_Ef-\inf_Ef$; for a function $F$ on $E$ with values in $\R$, $\R^n$ or $\R^{n\times n}$, $\Lip(F)$ is its Lipschitz constant on $E$ with respect to the norms $|\cdot|$. When $E$ is not indicated, it is $\bar\Omega$. If $\Omega_i$ is a connected component of an open set $\Omega$, then $\partial\Omega_i\subset\partial\Omega$, since a point of $\partial\Omega_i$ that lies in $\Omega$ would lie in a component of $\Omega$ that meets $\Omega_i$.

\emph{Domains and function spaces.} Let $\Omega\subset\R^n$ be a bounded open set and $x_0\in\partial\Omega$. A \emph{chart} at $x_0$ is a pair $(U,a)$, where $U$ is a neighbourhood of $x_0$ that, in Cartesian coordinates $(x',x_n)$ centred at $x_0$, has the form $U=B'\times(-r,r)$, with $B'\subset\R^{n-1}$ a ball centred at $0$, and $a:B'\to(-r/2,r/2)$ is a Lipschitz function with
\[
\Omega\cap U=\{x_n>a(x')\}\cap U,\qquad \partial\Omega\cap U=\{x_n=a(x')\}\cap U ;
\]
then $a(0)=0$. Charts can be shrunk: if $0<r'\le r$ and $B''\subset B'$ is a ball centred at $0$ on which $|a|<r'/2$, then $(B''\times(-r',r'),a|_{B''})$ is a chart at $x_0$. In a chart, the sets $\Omega\cap U$ and $U\setminus\bar\Omega=\{x_n<a(x')\}\cap U$ are connected, because each of their vertical segments is connected and meets $B'\times(r/2,r)$, respectively $B'\times(-r,-r/2)$. A \emph{Lipschitz domain} is a bounded connected open set with a chart at every boundary point; no assumption is made on the number of components of $\partial\Omega$. For such a domain, $\partial\Omega$ has Lebesgue measure zero and $\Hn(\partial\Omega)<\infty$, where $\Hn$ is the $(n-1)$-dimensional Hausdorff measure. We call $x_0\in\partial\Omega$ a \emph{regular point} if it has a chart in which $a$ is differentiable at $0$. Then $\partial\Omega$ has a tangent hyperplane $T$ at $x_0$, and the outward unit normal, given in the coordinates of the chart by $\nu=(\nabla a(0),-1)/(1+|\nabla a(0)|^2)^{1/2}$, is the unit normal to $T$ with $x_0-t\nu\in\Omega$ and $x_0+t\nu\notin\bar\Omega$ for small $t>0$. This does not depend on the chart. Indeed, $a$ is differentiable at $0$ if and only if there is a hyperplane $T$ with $\operatorname{dist}(y-x_0,T)=o(|y-x_0|)$ as $y\to x_0$ in $\partial\Omega$, because a hyperplane with this property cannot contain the vertical direction of the chart, $a$ being Lipschitz. By Rademacher's theorem \cite[Thm.~3.2]{EG}, in a chart, $a$ is differentiable at almost every $y'\in B'$, and then $(y',a(y'))$ is a regular point, as one sees by re-centring the chart there and shrinking it. Since $y'\mapsto(y',a(y'))$ is Lipschitz, the other boundary points in $U$ form an $\Hn$-null set. So $\Hn$-almost every boundary point of a Lipschitz domain is regular, and the regular points are dense in $\partial\Omega$. We call $x_0$ a \emph{$C^1$ point} if it has a chart with $a\in C^1(B')$, and we say that $\partial\Omega$ is of class $C^1$ if all its points are $C^1$ points; then every point of $\partial\Omega$ is regular, and $\nu$ is continuous on $\partial\Omega$. The Gauss--Green formula $\int_\Omega\operatorname{div}F\,dx=\int_{\partial\Omega}F\cdot\nu\,d\Hn$ holds on Lipschitz domains for $F\in C^1(\bar\Omega;\R^n)$; it is the case of the constant function $1$ in \cite[Thm.~4.6(ii)]{EG}. For any bounded open set $\Omega$ and $k\ge1$, $C^k(\bar\Omega)$ denotes the restrictions to $\bar\Omega$ of functions in $C^k(\R^n)$, and for $k\ge0$, $C^{k,1}(\bar\Omega)$ the restrictions of functions in $C^k(\R^n)$ whose derivatives of order $k$ are Lipschitz on bounded sets. This convention is used whenever maps are extended to $\R^n$, as in Lemmas~\ref{lem:ext}, \ref{lem:piola} and~\ref{lem:bdry} and in Section~\ref{sec:energy}. For $u\in C^1(\bar\Omega)$ the matrix $Du$ is continuous on $\bar\Omega$ and is determined there by its values in $\Omega$. A function in $C^{0,1}(\bar\Omega)$ is Lipschitz on $\bar\Omega$, and sums and products of such functions are again in $C^{0,1}(\bar\Omega)$. For $\varphi,\psi\in C^{1,1}(\bar\Omega;\R^n)$, the matrix $A$ in \eqref{eq:A} is a polynomial in the entries of $D\varphi$ and $D\psi$, so $A\in C^{0,1}(\bar\Omega;\R^{n\times n})$. By Rademacher's theorem, a function in $C^{0,1}(\bar\Omega)$ is differentiable at almost every point of $\Omega$. More generally, a locally Lipschitz function $f$ on an open set $U\subset\R^n$ is differentiable almost everywhere, and its almost-everywhere gradient is its weak gradient, so that $f\in W^{1,\infty}_{\mathrm{loc}}(U)$ \cite[Thm.~4.5]{EG}. Indeed, for $\zeta\in C^\infty_c(U)$ and $1\le i\le n$, dominated convergence gives
\[
\int_Uf\,\partial_i\zeta\,dx=\lim_{t\to0}\int_U\frac{f(x-te_i)-f(x)}{t}\,\zeta(x)\,dx=-\int_U\partial_if\,\zeta\,dx,
\]
where $e_i$ is the $i$th standard basis vector.

\begin{lemma}[Zero extension]\label{lem:ext}
Let $\Omega\subset\R^n$ be a bounded open set and let $h\in C^1(\bar\Omega;\R^n)$ satisfy $h=0$ on $\partial\Omega$. Let $\tilde h$ be the extension of $h$ by zero to $\R^n$. Then $\tilde h$ is Lipschitz with compact support, its almost-everywhere gradient is $D\tilde h=Dh\,\mathbf 1_\Omega$, and $\int_\Omega\operatorname{div}h\,dx=0$.
\end{lemma}

\begin{proof}
Let $H\in C^1(\R^n;\R^n)$ extend $h$, and let $L$ be a Lipschitz constant of $H$ on a ball containing $\bar\Omega$. For $x,y\in\bar\Omega$, $|\tilde h(x)-\tilde h(y)|\le L|x-y|$. For $x\in\bar\Omega$ and $y\notin\bar\Omega$ the segment $[x,y]$ meets $\partial\Omega$ at some $z$, and $|\tilde h(x)-\tilde h(y)|=|H(x)-H(z)|\le L|x-z|\le L|x-y|$. Hence $\tilde h$ is Lipschitz, and by Rademacher's theorem it is differentiable almost everywhere, with gradient $Dh$ in $\Omega$ and $0$ in the open set $\R^n\setminus\bar\Omega$. By the Lebesgue density theorem, almost every $x\in\partial\Omega$ is a point of density one of $\partial\Omega$ at which $\tilde h$ is differentiable, and there $D\tilde h(x)=0$. Otherwise, $\tilde h(x+y)=D\tilde h(x)y+o(|y|)$ would be nonzero for all small $y\ne0$ in an open cone, so that these points $x+y$ would not lie in $\partial\Omega$, where $\tilde h=0$. Since an open cone has positive density at its vertex, $x$ would not be a point of density one of $\partial\Omega$. Hence $D\tilde h=Dh\,\mathbf 1_\Omega$ almost everywhere. Finally, for a mollifier $\rho_\varepsilon$, the field $\rho_\varepsilon*\tilde h$ is smooth with compact support, so $\int\operatorname{div}(\rho_\varepsilon*\tilde h)\,dx=0$. Since the weak gradient of the Lipschitz field $\tilde h$ is its almost-everywhere gradient, $D(\rho_\varepsilon*\tilde h)=\rho_\varepsilon*D\tilde h\to D\tilde h$ in $L^1(\R^n)$, and we get $\int_{\R^n}\operatorname{div}\tilde h\,dx=\int_\Omega\operatorname{div}h\,dx=0$.
\end{proof}

\begin{lemma}[Reduction]\label{lem:reduction}
Let $\Omega\subset\R^n$ be a bounded open set, and let $h\in C^1(\bar\Omega;\R^n)$ satisfy $\curl h=0$ in $\Omega$ and $h=0$ on $\partial\Omega$. Let $\tilde h$ be the zero extension of $h$. Then there is $\tilde\chi\in C^1(\R^n)$ with $\nabla\tilde\chi=\tilde h$ on $\R^n$. In particular, $\chi=\tilde\chi|_{\bar\Omega}$ belongs to $C^2(\Omega)\cap C^1(\bar\Omega)$ and satisfies $\nabla\chi=h$ on $\bar\Omega$, and $\tilde\chi$ is constant on each connected component of $\R^n\setminus\bar\Omega$.
\end{lemma}

\begin{proof}
By Lemma~\ref{lem:ext}, $\tilde h$ is Lipschitz with compact support and $D\tilde h=Dh\,\mathbf 1_\Omega$ almost everywhere, which is symmetric because $\curl h=0$ in $\Omega$. Since the weak gradient of the Lipschitz map $\tilde h$ is its almost-everywhere gradient, $\curl\tilde h=0$ in the sense of distributions on $\R^n$. For a mollifier $\rho_\varepsilon$, the field $h_\varepsilon=\rho_\varepsilon*\tilde h$ is smooth with compact support and $\curl h_\varepsilon=\rho_\varepsilon*\curl\tilde h=0$. By the Poincar\'e lemma on $\R^n$, $h_\varepsilon=\nabla\chi_\varepsilon$ with $\chi_\varepsilon(x)=\int_0^1h_\varepsilon(tx)\cdot x\,dt$. As $\varepsilon\to0$, $h_\varepsilon\to\tilde h$ uniformly on $\R^n$, and hence $\chi_\varepsilon\to\tilde\chi$ locally uniformly, where $\tilde\chi(x)=\int_0^1\tilde h(tx)\cdot x\,dt$. Locally uniform convergence of $\chi_\varepsilon$ and uniform convergence of $\nabla\chi_\varepsilon=h_\varepsilon$ give $\tilde\chi\in C^1(\R^n)$ with $\nabla\tilde\chi=\tilde h$. Since $\nabla\tilde\chi=0$ on the open set $\R^n\setminus\bar\Omega$, $\tilde\chi$ is constant on each of its components, and $\chi\in C^2(\Omega)$ because $\nabla\chi=h\in C^1(\Omega)$.
\end{proof}

\begin{remark}\label{rem:connected}
The potential $\chi$ need not be constant on $\partial\Omega$. On the spherical shell $\{1<|x|<2\}$, a radial $C^2$ function equal to $1$ near $|x|=1$ and to $0$ near $|x|=2$ has a curl-free gradient vanishing on $\partial\Omega$, but takes different values on the two boundary spheres. The proofs below therefore use only the condition $\nabla\chi=0$ on $\partial\Omega$ and never the values of $\chi$ there.
\end{remark}

\begin{lemma}[Divergence identity]\label{lem:piola}
Let $\Omega\subset\R^n$ be a bounded open set, let $F\in C^1(\bar\Omega;\R^n)$, let $v\in C^1(\bar\Omega;\R^n)$ satisfy $v=0$ on $\partial\Omega$, and let $w\in H^1(\Omega)$. Then, with $D(wv)=v\otimes\nabla w+w\,Dv$,
\[
\int_\Omega\cof DF:D(wv)\,dx=0 .
\]
In particular, $\int_\Omega\cof DF:Dv\,dx=0$.
\end{lemma}

\begin{proof}
For smooth $F$ the rows of $\cof DF$ are divergence free, $\sum_j\partial_j(\cof DF)_{ij}=0$ for each $i$; this is Piola's identity \cite[\S8.1.4(b)]{Evans}. Let $\tilde F\in C^1(\R^n;\R^n)$ extend $F$ and put $F_\varepsilon=\rho_\varepsilon*\tilde F$. If $Y\in W^{1,1}(\R^n;\R^n)$ has compact support in $\Omega$, integration by parts gives $\int\cof DF_\varepsilon:DY\,dx=0$; as $DF_\varepsilon\to D\tilde F$ uniformly on compact sets and $\cof$ is a polynomial, $\int_\Omega\cof DF:DY\,dx=0$. Now let $v$ and $w$ be as in the statement, let $\tilde v\in C^1(\R^n;\R^n)$ extend $v$, let $L$ be a Lipschitz constant of $\tilde v$ on a ball containing $\bar\Omega$, and let $d(x)=\operatorname{dist}(x,\partial\Omega)$. For $x\in\Omega$ and a nearest point $z\in\partial\Omega$ we have $|v(x)|=|\tilde v(x)-\tilde v(z)|\le L\,d(x)$. For $\delta>0$ let $\zeta_\delta=\min\{1,\max\{0,d/\delta-1\}\}$, which vanishes where $d\le\delta$, equals $1$ where $d\ge2\delta$, and has $|\nabla\zeta_\delta|\le1/\delta$. Then $Y$, equal to $\zeta_\delta wv$ in $\Omega$ and to $0$ in $\R^n\setminus\Omega$, belongs to $W^{1,1}(\R^n;\R^n)$, has compact support in $\Omega$, and satisfies $DY=\zeta_\delta D(wv)+w\,v\otimes\nabla\zeta_\delta$ almost everywhere. Here $|w\,v\otimes\nabla\zeta_\delta|\le2L|w|$ on $\Omega_\delta=\{x\in\Omega:d(x)<2\delta\}$, and $w\,v\otimes\nabla\zeta_\delta=0$ elsewhere. Hence
\[
\Big|\int_\Omega\zeta_\delta\cof DF:D(wv)\,dx\Big|=\Big|\int_\Omega\cof DF:(w\,v\otimes\nabla\zeta_\delta)\,dx\Big|\le2L\,\max_{\bar\Omega}|\cof DF|\int_{\Omega_\delta}|w|\,dx\to0
\]
as $\delta\to0$, because $|\Omega_\delta|\to0$ and $w\in L^1(\Omega)$, while the left-hand integral tends to $\int_\Omega\cof DF:D(wv)\,dx$ by dominated convergence.
\end{proof}

\begin{lemma}[Jacobi's formula along a segment]\label{lem:jacobi}
For $P,Q\in\R^{n\times n}$, $M_t=(1-t)Q+tP$ and $A=\int_0^1\cof M_t\,dt$, one has $A:(P-Q)=\det P-\det Q$. For $n=2$, $A=\cof\frac12(P+Q)$.
\end{lemma}

\begin{proof}
By Jacobi's formula \cite[0.8.10]{HJ}, $\frac{d}{dt}\det M_t=\cof M_t:(P-Q)$; integrate in $t$. For $n=2$ one has $\cof M=JMJ^\top$, so $\cof$ is linear, and $\int_0^1M_t\,dt=\frac12(P+Q)$.
\end{proof}

\begin{lemma}[Matrix algebra]\label{lem:matrix}
Let $N\in\R^{n\times n}$. If $N$ is invertible, then
\begin{equation}\label{eq:congruence}
\sym(\cof N)=\det N\;N^{-1}\,(\sym N)\,N^{-\top} .
\end{equation}
If $\sym N>0$, then $N$ is invertible, $\det N>0$ and $\sym(\cof N)\ge\cof(\sym N)>0$. In particular, if $\sym N\ge cI$ with $c>0$, then $\sym(\cof N)\ge c^{\,n-1}I$. Consequently, if $\sym M$ is definite with $\sigma\sym M>0$, $\sigma\in\{1,-1\}$, then $\sigma^{n-1}\sym(\cof M)>0$, and $\sigma^{n-1}\sym(\cof M)\ge c^{\,n-1}I$ if $\sigma\sym M\ge cI$ with $c>0$. Finally, if $N$ is invertible and $\sym N\ge0$, then $\det N>0$; and if $n$ is odd and $N$ is invertible, then $\sym(\cof N)\ge0$ if and only if $\sym N$ is semidefinite.
\end{lemma}

The inequality $\sym(\cof N)\ge\cof(\sym N)$ is due to Johnson \cite[Thm.~(4.1)]{Johnson72}; we include a short proof.

\begin{proof}
Identity \eqref{eq:congruence} follows, for every invertible $N$, from $\cof N=\det N\,N^{-\top}$ and
\[
N^{-1}(\sym N)N^{-\top}=\tfrac12\big(N^{-1}NN^{-\top}+N^{-1}N^\top N^{-\top}\big)=\tfrac12\big(N^{-\top}+N^{-1}\big)=\sym(N^{-\top}) .
\]
Now let $\sym N>0$. If $Nx=0$ then $0=x\cdot Nx=x\cdot(\sym N)x$, so $x=0$ and $N$ is invertible. The matrices $N_s=(1-s)I+sN$, $s\in[0,1]$, all have positive definite symmetric part and are therefore invertible, so the continuous function $s\mapsto\det N_s$ does not vanish. Since $\det N_0=1$, we get $\det N=\det N_1>0$. The right-hand side of \eqref{eq:congruence} is the positive number $\det N$ times a matrix congruent to $\sym N$, hence positive definite.

For the lower bound, write $S=\sym N$ and $W=N-S$, let $S^{1/2}$ be the positive definite square root of $S$, and put $K=S^{-1/2}WS^{-1/2}$, which is skew; then $N=S^{1/2}(I+K)S^{1/2}$. The matrices $I+K$ and $I-K=(I+K)^\top$ have symmetric part $I$, so they are invertible by the first part of the proof. They also commute, so
\[
\sym\big((I+K)^{-1}\big)=\tfrac12\big((I+K)^{-1}+(I-K)^{-1}\big)=(I-K^2)^{-1}=(I+K^\top K)^{-1}.
\]
Since $K$ is real and skew, there is an orthonormal basis in which $K$ is block diagonal with $2\times2$ blocks $\big(\begin{smallmatrix}0&-\kappa_j\\ \kappa_j&0\end{smallmatrix}\big)$, $j=1,\dots,k$, where $\kappa_j>0$ and $2k\le n$, followed by zeros. In this basis $K^\top K$ is diagonal with entries $\kappa_1^2,\kappa_1^2,\dots,\kappa_k^2,\kappa_k^2,0,\dots,0$, and $\det(I+K)=\prod_{j=1}^k(1+\kappa_j^2)$. Hence $\det N=\det(I+K)\det S$ and $N^{-1}=S^{-1/2}(I+K)^{-1}S^{-1/2}$, and $\cof N=\det N\,N^{-\top}$ gives
\[
\sym(\cof N)=\det N\,\sym(N^{-1})=\det S\;S^{-1/2}\big[\det(I+K)\,(I+K^\top K)^{-1}\big]S^{-1/2}.
\]
The matrix in brackets is diagonal in the same basis, with the entries $\prod_{j\ne i}(1+\kappa_j^2)$ for $i=1,\dots,k$, each appearing twice, and $\det(I+K)$ on the kernel of $K$, which has dimension $n-2k$; all of them are at least $1$. Therefore $\sym(\cof N)\ge\det S\,S^{-1}=\cof S$. If $S\ge cI$, the eigenvalues of $\cof S$ are products of $n-1$ eigenvalues of $S$, hence at least $c^{\,n-1}$. The statement on $M$ follows by applying all this to $N=\sigma M$ and using $\cof(\sigma M)=\sigma^{n-1}\cof M$.

Finally, let $N$ be invertible with $\sym N\ge0$. For $t>0$ we have $\sym(N+tI)>0$, so $\det(N+tI)>0$; letting $t\to0$ gives $\det N\ge0$, hence $\det N>0$. For invertible $N$, \eqref{eq:congruence} shows that $\sym(\cof N)$ is congruent to $\det N\,\sym N$. So $\sym(\cof N)\ge0$ implies that $\sym N$ is semidefinite; conversely, if $n$ is odd and $\sigma\sym N\ge0$ with $\sigma\in\{1,-1\}$, then $\sigma\det N=\det(\sigma N)>0$, so $\det N\,\sym N\ge0$ and $\sym(\cof N)\ge0$.
\end{proof}

\begin{remark}\label{rem:quant}
The proof also gives $\det N=\det(I+K)\det\sym N\ge\det\sym N$, the Ostrowski--Taussky inequality \cite{OT}; see also \cite[Thm.~7.8.19]{HJ}. For $n=2$ the matrix in brackets is the identity, so $\sym\cof N=\cof\sym N$. For $n\ge3$ the inequality $\sym\cof N\ge\cof\sym N$ is strict in some direction unless $N$ is symmetric, because if $k\ge1$, then either $K$ has a kernel, on which the matrix in brackets equals $\det(I+K)>1$, or $k\ge2$ and $\prod_{j\ne i}(1+\kappa_j^2)>1$. The difference $\sym\cof N-\cof\sym N$ is positive definite if and only if $k\ge2$, that is, if $\skw N$ has rank at least $4$; this is also in \cite[Thm.~(4.1)]{Johnson72}.
\end{remark}

\begin{lemma}[Cofactors of nearby matrices]\label{lem:cofbound}
For every $n\ge2$ and $P,E\in\R^{n\times n}$, $\|\cof(P+E)-\cof P\|\le(\|P\|+\|E\|)^{n-1}-\|P\|^{n-1}$. In particular, $\|\cof E\|\le\|E\|^{n-1}$.
\end{lemma}

\begin{proof}
For $a_1,\dots,a_{n-1}\in\R^n$, the generalized cross product $\times(a_1,\dots,a_{n-1})\in\R^n$ is the vector such that $z\cdot\times(a_1,\dots,a_{n-1})=\det[a_1,\dots,a_{n-1},z]$ for all $z\in\R^n$. By Hadamard's inequality, $|\det[a_1,\dots,a_n]|\le\prod_i|a_i|$; to see it, write $[a_1,\dots,a_n]=QT$ with $Q$ orthogonal and $T$ upper triangular, and note that $|T_{ii}|\le|a_i|$. Hence $|\times(a_1,\dots,a_{n-1})|\le\prod_i|a_i|$. For invertible $M$,
\begin{align*}
z\cdot\cof M\,\times(u_1,\dots,u_{n-1})&=\det[u_1,\dots,u_{n-1},(\cof M)^\top z]=\det M\,\det[u_1,\dots,u_{n-1},M^{-1}z]\\
&=\det[Mu_1,\dots,Mu_{n-1},z],
\end{align*}
so $\cof M\,\times(u_1,\dots,u_{n-1})=\times(Mu_1,\dots,Mu_{n-1})$, and by continuity this holds for every $M$. Every unit vector is $\times(u_1,\dots,u_{n-1})$ for an orthonormal basis $u_1,\dots,u_{n-1}$ of its orthogonal complement, suitably ordered (for $n=2$, with $u_1$ of suitable sign). In the expansion of $\times\big((P+E)u_1,\dots,(P+E)u_{n-1}\big)$ by multilinearity, the terms with $E$ in exactly $k\ge1$ of the slots have norm at most $\|E\|^k\|P\|^{n-1-k}$, and there are $\binom{n-1}{k}$ of them. Summing over $k\ge1$ gives the bound; the last statement is the case $P=0$.
\end{proof}

\section{The elliptic case}\label{sec:main}

Let $\Omega\subset\R^n$ be a bounded open set, let $\varphi,\psi\in C^1(\bar\Omega;\R^n)$ satisfy $\varphi=\psi$ on $\partial\Omega$, and let $h=\varphi-\psi$ and $r=\det D\varphi-\det D\psi$. For $x\in\bar\Omega$ and $t\in[0,1]$ let $M_t(x)=(1-t)\,D\psi(x)+t\,D\varphi(x)$, and let $A$ be given by \eqref{eq:A}. By Lemma~\ref{lem:jacobi},
\begin{equation}\label{eq:jacobi}
r=A:Dh\qquad\text{on }\bar\Omega .
\end{equation}
If moreover $\curl\varphi=\curl\psi$ in $\Omega$, then $\curl h=0$ in $\Omega$ and $h=0$ on $\partial\Omega$, and Lemma~\ref{lem:reduction} gives $\chi\in C^2(\Omega)\cap C^1(\bar\Omega)$ with $h=\nabla\chi$ on $\bar\Omega$.

\begin{lemma}[Integral identities]\label{lem:identity}
Let $\varphi$, $\psi$, $h$, $r$ and $A$ be as above. Then, for every $w\in H^1(\Omega)$,
\begin{equation}\label{eq:weak}
\int_\Omega w\,r\,dx=-\int_\Omega\nabla w\cdot A^\top h\,dx .
\end{equation}
If moreover $\curl\varphi=\curl\psi$ in $\Omega$, then for every constant $k\in\R$,
\begin{equation}\label{eq:identity}
\int_\Omega h\cdot(\sym A)\,h\,dx=-\int_\Omega(\chi-k)\,r\,dx .
\end{equation}
\end{lemma}

\begin{proof}
For $t\in[0,1]$ the map $F_t=\psi+th$ belongs to $C^1(\bar\Omega;\R^n)$, and $\cof DF_t=\cof M_t$. Lemma~\ref{lem:piola} with $F=F_t$ and $v=h$ gives $\int_\Omega\cof M_t:D(wh)\,dx=0$ for each $t$. The integrand is measurable in $(t,x)$ and bounded by a constant times $|w|+|\nabla w|$, so Fubini's theorem gives $\int_\Omega A:D(wh)\,dx=0$. Since $A:D(wh)=A:(h\otimes\nabla w)+w\,A:Dh=\nabla w\cdot A^\top h+w\,r$ by \eqref{eq:jacobi}, this is \eqref{eq:weak}. If $\curl\varphi=\curl\psi$, then $w=\chi-k$ belongs to $C^1(\bar\Omega)\subset H^1(\Omega)$ and $\nabla w=h$. As $h\cdot A^\top h=h\cdot(\sym A)h$, inserting this function into \eqref{eq:weak} gives \eqref{eq:identity}.
\end{proof}

Taking for $w$ in \eqref{eq:weak} the indicator function of a connected component of $\Omega$, which belongs to $H^1(\Omega)$ and has $\nabla w=0$, shows that $r$ has mean zero over each component; this uses only $\varphi=\psi$ on $\partial\Omega$.

\begin{proof}[Proof of Theorem~\ref{thm:main}]
(a) Let $\Omega_0$ be a connected component of $\Omega$. Since $\partial\Omega_0\subset\partial\Omega$ (Section~\ref{sec:prelim}), the restrictions of $\varphi$ and $\psi$ to $\bar\Omega_0$ belong to $C^1(\bar\Omega_0;\R^n)$ and satisfy \eqref{eq:data} on $\Omega_0$. As $\Omega$ is the union of its components and $\varphi=\psi$ on $\partial\Omega$, it suffices to prove $\varphi=\psi$ in $\Omega_0$; that is, we may assume that $\Omega$ is connected.

\smallskip
\emph{Step 1: the signs are constant.} The sets $\{x\in\Omega:\sym D\varphi(x)>0\}$ and $\{x\in\Omega:-\sym D\varphi(x)>0\}$ are open, because the eigenvalues of a symmetric matrix depend continuously on its entries; they are disjoint, and by hypothesis they cover $\Omega$. As $\Omega$ is connected, one of them is all of $\Omega$; the same holds for $\psi$. Thus there are $\sigma_\varphi,\sigma_\psi\in\{1,-1\}$ with $\sigma_\varphi\sym D\varphi>0$ and $\sigma_\psi\sym D\psi>0$ in $\Omega$.

\smallskip
\emph{Step 2: the signs agree.} Suppose $\sigma_\varphi\ne\sigma_\psi$, say $\sym D\varphi>0$ and $-\sym D\psi>0$ in $\Omega$. Then $\operatorname{div}h=\operatorname{tr}\sym D\varphi-\operatorname{tr}\sym D\psi>0$ in $\Omega$, so $\int_\Omega\operatorname{div}h\,dx>0$, contradicting Lemma~\ref{lem:ext}. Hence $\sigma_\varphi=\sigma_\psi=:\sigma$.

\smallskip
\emph{Step 3: the coefficient matrix is definite.} Fix $x\in\Omega$. Since matrices $S$ with $\sigma S>0$ form a convex cone, $\sigma\sym M_t(x)=(1-t)\,\sigma\sym D\psi(x)+t\,\sigma\sym D\varphi(x)>0$ for every $t\in[0,1]$. By Lemma~\ref{lem:matrix}, $\sigma^{n-1}\sym\cof M_t(x)>0$ for every $t$, and integrating in $t$ gives $G(x)=\sigma^{n-1}\sym A(x)>0$.

\smallskip
\emph{Step 4: conclusion.} Since $r=0$, \eqref{eq:identity} gives $\int_\Omega h\cdot Gh\,dx=0$. The integrand is continuous and nonnegative in $\Omega$, so it vanishes identically, and $G>0$ gives $h=0$ in $\Omega$.

\smallskip
If $\|D\varphi-I\|<1$ in $\Omega$, then $\xi\cdot D\varphi\,\xi\ge(1-\|D\varphi-I\|)|\xi|^2>0$ for $\xi\ne0$, so $\sym D\varphi>0$; likewise for $\psi$.

\smallskip
(b) Let $G=\sigma^{n-1}\sym A$. For $x\in\Omega$ and $t\in[0,1]$, the matrix $\sigma M_t(x)$ is a convex combination of $\sigma D\psi(x)$ and $\sigma D\varphi(x)$, so $\sigma\sym M_t(x)\ge cI$, and Lemma~\ref{lem:matrix} gives $\sigma^{n-1}\sym\cof M_t(x)\ge c^{\,n-1}I$. Integrating in $t$, we obtain $G\ge c^{\,n-1}I$ in $\Omega$. If $h\ne0$, the function $w=-\sigma^{n-1}\chi/\|h\|_{L^2}$ belongs to $H^1(\Omega)$ and has $\|\nabla w\|_{L^2}=1$, so \eqref{eq:identity} with $k=0$ gives
\[
c^{\,n-1}\|h\|_{L^2}^2\le\int_\Omega h\cdot Gh\,dx=-\sigma^{n-1}\int_\Omega\chi\,r\,dx=\|h\|_{L^2}\int_\Omega w\,r\,dx\le\|h\|_{L^2}\,\|r\|_* ,
\]
and dividing by $c^{\,n-1}\|h\|_{L^2}$ gives \eqref{eq:stabell}. If $h=0$, there is nothing to prove. Now let $\Omega$ be a Lipschitz domain, and let $C_P$ be the smallest constant such that $\|w-\bar w\|_{L^2(\Omega)}\le C_P\|\nabla w\|_{L^2(\Omega)}$ for all $w\in H^1(\Omega)$, where $\bar w$ is the mean of $w$. This constant is finite for Lipschitz domains, and $C_P\le\diam\Omega/\pi$ if $\Omega$ is convex \cite{PW,Bebendorf}. Since $r$ has mean zero, $\int_\Omega w\,r\,dx=\int_\Omega(w-\bar w)\,r\,dx\le C_P\|\nabla w\|_{L^2}\|r\|_{L^2}$, so $\|r\|_*\le C_P\|r\|_{L^2}$.
\end{proof}

\begin{remark}[Optimality of the norm]\label{rem:twosided}
For any $\varphi,\psi\in C^1(\bar\Omega;\R^n)$ with $\varphi=\psi$ on $\partial\Omega$ and no condition on the curls, \eqref{eq:weak} and the Cauchy--Schwarz inequality give
\[
\|\det D\varphi-\det D\psi\|_*\le\max_{\bar\Omega}\|A\|\;\|\varphi-\psi\|_{L^2(\Omega)}\le\bar c^{\,n-1}\|\varphi-\psi\|_{L^2(\Omega)},
\]
where $\bar c=\max_{\bar\Omega}\max\{\|D\varphi\|,\|D\psi\|\}$ and the second inequality follows from $\|\cof M_t\|\le\|M_t\|^{n-1}$ (Lemma~\ref{lem:cofbound}). Under the hypotheses of Theorem~\ref{thm:main}(b), therefore, $c^{\,n-1}\|\varphi-\psi\|_{L^2}\le\|\det D\varphi-\det D\psi\|_*\le\bar c^{\,n-1}\|\varphi-\psi\|_{L^2}$. Both sides of \eqref{eq:stabell} are multiplied by $\lambda>0$ when $\varphi,\psi,c$ are replaced by $\lambda\varphi,\lambda\psi,\lambda c$, and $c^{1-n}$ is the only power of $c$ with this property. Under the dilation $\varphi_s(x)=s\varphi(x/s)$, $\psi_s(x)=s\psi(x/s)$ on $s\Omega$, the constant $c$ is unchanged and both sides are multiplied by $s^{1+n/2}$; accordingly, no constant depending on $\Omega$ appears in \eqref{eq:stabell}.
\end{remark}

\begin{remark}[The role of the boundary condition]\label{rem:neumann}
The proof of Theorem~\ref{thm:main}(a) uses $h=0$ on $\partial\Omega$ three times: in Lemma~\ref{lem:reduction}, to write $h=\nabla\chi$ without any assumption on the topology of $\Omega$; in Step~2, through Lemma~\ref{lem:ext}; and in Lemma~\ref{lem:identity}, through Lemma~\ref{lem:piola}. It never uses the values of $\chi$ on $\partial\Omega$, which need not be constant (Remark~\ref{rem:connected}), and it uses the definiteness of $G$ only pointwise in $\Omega$, through the sign of a continuous integrand. No maximum principle, no ellipticity up to the boundary and no regularity of $\partial\Omega$ are needed. If $\Omega$ is a Lipschitz domain with connected boundary, then $\chi$ is constant on $\partial\Omega$, since near each boundary point $\partial\Omega$ lies in the closure of a connected subset of $\R^n\setminus\bar\Omega$, on which $\tilde\chi$ is constant (Lemma~\ref{lem:reduction}). Theorem~\ref{thm:main}(a) then also follows from the weak maximum principle \cite[Thm.~3.1]{GT}, since, by \eqref{eq:jacobi}, $\chi\in C^2(\Omega)\cap C^1(\bar\Omega)$ solves $G:D^2\chi=0$, which is elliptic in $\Omega$ by Step~3. If $\partial\Omega$ has several components, $\chi$ may take different constant values on them. Excluding an extremum on one of them would then require the Hopf lemma, and with it ellipticity of $G$ up to the boundary.

The pointwise hypothesis cannot be replaced by a hypothesis on the determinant, since, by Theorem~\ref{thm:nonuniq}, uniqueness can fail even when $\det D\varphi=\det D\psi>0$. Within the proof, the reason is that $\{M\in\R^{n\times n}:\det M\ne0\}$ is not convex ($I$ and $-I$ have determinant $1$ in $\R^{2\times2}$, but their midpoint is $0$), whereas the argument rests on the convexity of the cone $\{M:\sigma\sym M>0\}$. By Lemma~\ref{lem:matrix} applied to $\sigma D\varphi$, the common determinant in Theorem~\ref{thm:main} has the sign $\sigma^n$. It is positive in even dimensions. In odd dimensions, $-\sym D\varphi>0$ forces $\det D\varphi<0$, so for orientation-preserving maps in $\R^3$ the hypothesis is that $\sym D\varphi$ and $\sym D\psi$ are positive definite.
\end{remark}

\begin{remark}[Nonsymmetric Monge--Amp\`ere equations]\label{rem:NC}
Problem \eqref{eq:scalar} has the form $\det(D^2\chi-\mathcal A-\mathcal B)=\det D\psi$ with $\mathcal A=-\sym D\psi$ symmetric and $\mathcal B=-\frac12\curl\psi$ skew-symmetric. Monge--Amp\`ere equations with such a nonsymmetric shift, possibly depending on $x$, $u$ and $\nabla u$, were studied by Ngoan and Chung \cite{NC1,NC2}, and the Dirichlet problem for $k$-Hessian operators with such a shift was studied in \cite{BNTT2}. In \cite{NC1,NC2} the solutions are $\delta$-elliptic, which in our notation means $\delta\,\lambda_{\min}(D^2u-\mathcal A)>\sup\|\mathcal B\|$ for some $\delta\in[0,1)$ \cite[Def.~2]{NC1}. Thus the skew part is small compared with the smallest eigenvalue of the symmetric part. The comparison principle \cite[Thm.~4]{NC1} and the existence theory of \cite{NC2} concern the Dirichlet problem, in which $u$ is prescribed on $\partial\Omega$, whereas \eqref{eq:scalar} prescribes $\nabla\chi$. Since $D^2\chi-\mathcal A=\sym D\varphi$ at a solution, $\delta$-ellipticity would require $\curl\psi$ to be small compared with the smallest eigenvalues of $\sym D\psi$ and of $\sym D\varphi$; Theorem~\ref{thm:main} needs no such condition. In two dimensions the skew part drops out of \eqref{eq:scalar} altogether (Remark~\ref{rem:2dtype}).
\end{remark}

\subsection{Curl-free maps}\label{subsec:curlfree}

\begin{lemma}[Boundary structure]\label{lem:bdry}
Let $\Omega\subset\R^n$ be a bounded open set, let $x_0\in\partial\Omega$, and let $u\in C^1(\bar\Omega;\R^n)$ satisfy $u=0$ on $\partial\Omega\cap U$ for a neighbourhood $U$ of $x_0$.
\begin{enumerate}
\item[(a)] If $x_0$ has a chart, then $\operatorname{rank}Du(x_0)\le1$; if moreover $Du(x_0)$ is symmetric, then $Du(x_0)=c\,e\otimes e$ for a unit vector $e$ and some $c\in\R$.
\item[(b)] If $x_0$ is a regular point, with outward unit normal $\nu$, then $Du(x_0)=w\otimes\nu$ for some $w\in\R^n$; if moreover $Du(x_0)$ is symmetric, then $Du(x_0)=c\,\nu\otimes\nu$ for some $c\in\R$.
\end{enumerate}
\end{lemma}

\begin{proof}
Let $\tilde u\in C^1(\R^n;\R^n)$ extend $u$, take a chart at $x_0$, shrunk so that it lies in $U$, with coordinates centred at $x_0$, and let $\gamma(y')=(y',a(y'))$ for $y'\in B'$. Then $\gamma$ parametrizes $\partial\Omega$ near $x_0$, and $\tilde u\circ\gamma=0$ on $B'$.

(a) Let $L$ be a Lipschitz constant of $a$, and fix $z'\in\R^{n-1}$ with $|z'|=1$. For small $s>0$, $\tilde u(\gamma(sz'))=0$ and $|\gamma(sz')|\le(1+L)s$. Since $\tilde u(0)=0$ and $\tilde u$ is differentiable at $0$, $D\tilde u(0)\gamma(sz')=o(s)$, that is, $D\tilde u(0)\big(z',a(sz')/s\big)\to0$ as $s\downarrow0$. As $|a(sz')/s|\le L$, there are $s_k\downarrow0$ with $a(s_kz')/s_k\to\alpha$, and then $D\tilde u(0)(z',\alpha)=0$. So the projection $(y',y_n)\mapsto y'$ maps the kernel of $Du(x_0)=D\tilde u(0)$ onto a subspace of $\R^{n-1}$ that contains every unit vector; hence $\dim\ker Du(x_0)\ge n-1$ and $\operatorname{rank}Du(x_0)\le1$. If $Du(x_0)=w\otimes e$ with $|e|=1$ is symmetric, then $w\otimes e=e\otimes w$, and applying both sides to $e$ gives $w=(w\cdot e)e$.

(b) Now $\gamma$ is differentiable at $0$, and $D\gamma(0)$ has rank $n-1$ with range equal to the tangent hyperplane $T=\nu^\perp$. The chain rule at $0$ gives $D\tilde u(x_0)D\gamma(0)=0$, that is, $Du(x_0)z=0$ for all $z\in T$. Hence $Du(x_0)=\big(Du(x_0)\nu\big)\otimes\nu$. If $Du(x_0)=w\otimes\nu$ is symmetric, then for $z\in T$ we have $0=(w\otimes\nu)z=(\nu\otimes w)z=(w\cdot z)\,\nu$, so $w\perp T$ and $w=c\,\nu$.
\end{proof}

\begin{proof}[Proof of Theorem~\ref{thm:id}]
It suffices to show that $D\varphi>0$ in $\Omega$, because the same argument applies to $\psi$ and Theorem~\ref{thm:main}(a) then gives $\varphi\equiv\psi$. Since $\curl\varphi=0$, $D\varphi$ is symmetric in $\Omega$ and, by continuity, on $\bar\Omega$. Lemma~\ref{lem:bdry}(b) applied to $u=\varphi-\psi_0$, which vanishes on $\partial\Omega$ and has a symmetric Jacobian matrix at $x_0$, gives $D\varphi(x_0)=D\psi_0(x_0)+c\,\nu\otimes\nu$ for some $c\in\R$. Let $\mu>0$ be the smallest eigenvalue of $D\psi_0(x_0)$. Then $\xi\cdot D\varphi(x_0)\xi=\xi\cdot D\psi_0(x_0)\xi\ge\mu|\xi|^2$ for $\xi\in\nu^\perp$, so by the min-max principle the $n-1$ largest eigenvalues of $D\varphi(x_0)$ are at least $\mu$.

Let $x_k\in\Omega$ with $x_k\to x_0$. Since the ordered eigenvalues of a symmetric matrix depend continuously on it, for large $k$ the $n-1$ largest eigenvalues of $D\varphi(x_k)$ exceed $\mu/2$. As $\det D\varphi(x_k)>0$, the remaining eigenvalue is positive too, so $D\varphi(x_k)>0$. Finally, the smallest eigenvalue of $D\varphi$ is continuous on the connected set $\Omega$ and never vanishes because $\det D\varphi>0$; being positive at $x_k$, it is positive everywhere. Hence $D\varphi>0$ in $\Omega$. For the last assertion, take $\psi=\psi_0=\Id$; regular points exist because $\Hn$-almost every point of $\partial\Omega$ is regular. The Lipschitz hypothesis enters only here, since the proof of the first assertion uses only that $\Omega$ is a connected bounded open set and that $x_0$ is a regular point.
\end{proof}

\begin{remark}[Boundary values of the Jacobian matrix]\label{rem:bdrydata}
Let $\Omega$ be a Lipschitz domain, let $\varphi,\psi\in C^1(\bar\Omega;\R^n)$ satisfy \eqref{eq:data}, and let $x_0\in\partial\Omega$ be a regular point with $\nu\cdot\cof D\psi(x_0)\,\nu\ne0$. Then $D\varphi(x_0)=D\psi(x_0)$. Indeed, Lemma~\ref{lem:bdry}(b) applied to $h$, whose Jacobian matrix is symmetric, gives $D\varphi(x_0)=D\psi(x_0)+c\,\nu\otimes\nu$, and $\det(M+c\,\nu\otimes\nu)=\det M+c\,\nu\cdot(\cof M)\nu$ for every $M\in\R^{n\times n}$, so $c=0$. The condition holds if $\sym D\psi(x_0)$ is definite, by Lemma~\ref{lem:matrix}. Consequently, if $\sym D\psi$ is definite on $\bar\Omega$, then every $\varphi$ with the same data satisfies $D\varphi=D\psi$ on $\partial\Omega$, since regular points are dense in $\partial\Omega$. Hence $\sym D\varphi$ is definite near $\partial\Omega$. In the plane, definiteness of $\sym D\psi$ means $f>g^2/4$ (Lemma~\ref{lem:2d}), a condition on the data, and Corollary~\ref{thm:2d} gives $\varphi\equiv\psi$. For $n\ge3$ we do not know whether $\sym D\varphi$ can lose definiteness in $\Omega$, that is, whether a map with definite symmetric part is unique among all $C^1$ maps with its data. Among real-analytic maps it is, by Theorem~\ref{thm:bv}(a), which applies because the number $\nu\cdot\cof D\psi(x_0)\,\nu$ is determined by the boundary values (Lemma~\ref{lem:bdryA}) and is nonzero at every regular point when $\sym D\psi$ is definite on $\bar\Omega$.
\end{remark}

\begin{remark}[Monge--Amp\`ere equations]\label{rem:MA}
For $\psi_0=\Id$ and a Lipschitz domain $\Omega$, the proof shows that every curl-free $\varphi$ with $\varphi=\Id$ on $\partial\Omega$ and $\det D\varphi>0$ satisfies $D\varphi>0$. For potentials, this says that a solution $\Phi\in C^2(\bar\Omega)$ of $\det D^2\Phi=f>0$ with $\nabla\Phi=x$ on $\partial\Omega$ has positive definite Hessian in $\Omega$, that is, it is locally convex. Once this is known and $\partial\Omega$ is connected, two such solutions differ by a constant on $\partial\Omega$ (Remark~\ref{rem:neumann}). Uniqueness then also follows from the comparison principle \cite[Thm.~17.1, Cor.~17.2]{GT}, since the Monge--Amp\`ere operator is elliptic at every matrix on the segment between the two Hessians, positive definite matrices forming a convex cone. For convex $\Omega$ and $f\equiv1$ it also follows from the uniqueness part of Brenier's theorem \cite[Thm.~1.1]{Brenier}. Indeed, $\Phi$ is then convex, and the degree argument of the next paragraph, applied to $\nabla\Phi$, shows that every point of $\Omega$ has exactly one preimage under $\nabla\Phi$ in $\Omega$ and that no point outside $\bar\Omega$ has one. Since $\det D^2\Phi=1$ and $\partial\Omega$ is a null set, $\nabla\Phi$ pushes Lebesgue measure on $\Omega$ forward to itself, as the identity $\nabla(\frac12|x|^2)$ does. In Theorem~\ref{thm:id}, by contrast, neither convexity of $\Phi$ or of $\Omega$ nor a connected boundary is assumed. In three dimensions, in particular, two distinct maps equal to $\Id$ on $\partial\Omega$ with the same positive Jacobian determinant cannot both be curl free, although $D^2\Phi$ of signature $(+,-,-)$ also has positive determinant.

For $\psi_0=\Id$ the hypothesis $\det D\varphi>0$ may be replaced by $\det D\varphi\ne0$ in $\Omega$. Indeed, since $\varphi=\Id$ on $\partial\Omega$, the Brouwer degree of $\varphi$ on $\Omega$ with respect to any $y\notin\partial\Omega$ equals that of the identity, which is $1$ for $y\in\Omega$ and $0$ for $y\notin\bar\Omega$. This follows from the homotopy invariance (d3) of the degree in \cite[\S1]{Deimling}, applied to $(1-s)\varphi+s\,\Id$, the normalization (d1) there, and \cite[\S1.4]{Deimling}. If $\det D\varphi$ were negative on the connected set $\Omega$, every $y\in\Omega$ would be a regular value with degree $-\#\varphi^{-1}(y)\le0$ \cite[\S1.4, Thm.~1.1]{Deimling}. The sign condition cannot be dropped altogether in even dimensions. On the unit ball of $\R^n$, with $t=|x|^2-\frac14$, the maps $\varphi_1(x)=\frac{16}9t^2x$ and $\varphi_2(x)=\frac{16}9t|t|x$ are distinct and curl free (they are gradients of radial functions). Both are of class $C^1$, because $\varphi_1$ and $D\varphi_1$ vanish on $\{|x|=\frac12\}$, and both equal $\Id$ on $\{|x|=1\}$. Since $\det D\big(a(|x|^2)x\big)=a^{n-1}(a+2|x|^2a')$, which is unchanged when $a$ is multiplied by a locally constant sign if $n$ is even, they have the same Jacobian determinant $9^{-n}(4|x|^2-1)^{2n-1}(20|x|^2-1)$ for even $n$; it vanishes where $|x|^2=\frac1{20}$ or $|x|^2=\frac14$, and is negative in between. For odd $n$ this radial construction cannot work. With $\rho=|x|$ and $\eta(\rho)=\rho\,a(\rho^2)$, one has $\det D\big(a(|x|^2)x\big)=\frac1n\rho^{1-n}\frac{d}{d\rho}(\eta^n)$ for $0<\rho\le1$, so $\eta(\rho)^n=1-n\int_\rho^1s^{n-1}\det D\varphi\,ds$ once $\eta(1)=1$, and $\eta$ is determined by $\eta^n$ because $n$ is odd.
\end{remark}

\section{The plane, and non-uniqueness}\label{sec:2d}

\begin{lemma}[Planar matrices]\label{lem:2d}
Let $M\in\R^{2\times2}$ and write $\omega=M_{21}-M_{12}$. Then
\begin{enumerate}
\item $\cof M=JMJ^\top$; hence $\cof$ is linear on $\R^{2\times2}$, $\sym\cof M=\cof\sym M$, and $\cof\sym M$ has the same eigenvalues as $\sym M$;
\item $\det M=\det\sym M+\tfrac14\omega^2$; in particular $\sym M$ is definite if and only if $\det M>\tfrac14\omega^2$;
\item for every $S\in\Sym(2)$, $\det(M+S)-\det M=\det(\sym M+S)-\det\sym M$.
\end{enumerate}
\end{lemma}

\begin{proof}
(1) is a direct computation, and $JSJ^\top$ is orthogonally similar to $S$. Write $M=\sym M+K$ with $K=\frac{\omega}{2}J$. In two dimensions, $\det(X+Y)=\det X+\cof X:Y+\det Y$, and $\cof K=K$ by (1). Since $K$ is skew and $\cof(\sym M)$ is symmetric, $\cof(\sym M):K=0$ and $\cof K:S=0$ for symmetric $S$. Taking $X=\sym M$, $Y=K$ gives (2), as $\det K=\omega^2/4$ and a symmetric $2\times2$ matrix is definite if and only if its determinant is positive. For (3), $\det(M+S)-\det M=\cof M:S+\det S=\cof(\sym M):S+\det S=\det(\sym M+S)-\det\sym M$.
\end{proof}

The next lemma says that a nonconstant potential whose gradient vanishes on $\partial\Omega$ has a definite Hessian somewhere. (A vanishing normal derivative alone would not suffice: $u=\cos(\pi x_1)$ on the unit square has $\partial_\nu u=0$ on the boundary and $\det D^2u\equiv0$.)

\begin{lemma}[Definite Hessian]\label{lem:hess}
Let $\Omega\subset\R^n$ be a bounded connected open set, and let $u\in C^1(\bar\Omega)$ be nonconstant with $\nabla u\in C^1(\bar\Omega;\R^n)$ and $\nabla u=0$ on $\partial\Omega$. Write $D^2u=D(\nabla u)$; this matrix is continuous on $\bar\Omega$ and coincides in $\Omega$ with the Hessian of $u\in C^2(\Omega)$. Then there is $x_*\in\Omega$ at which $D^2u(x_*)$ is definite. In particular, $\det D^2u(x_*)\ne0$, and $\det\big(K+D^2u(x_*)\big)\ne0$ for every skew-symmetric $K\in\R^{n\times n}$.
\end{lemma}

\begin{proof}
Apply Lemma~\ref{lem:reduction} to $h=\nabla u$, which is curl free in $\Omega$ and vanishes on $\partial\Omega$: there is $\tilde\chi\in C^1(\R^n)$ whose gradient is the zero extension of $\nabla u$. In particular $\nabla\tilde\chi=0$ on $\R^n\setminus\Omega$, and $\tilde\chi-u$ is constant on $\bar\Omega$ because $\Omega$ is connected. Choose $r_0>0$ with $\bar\Omega\subset B(0,r_0/2)$. The connected set $\{|x|>r_0/2\}$ does not meet $\bar\Omega$, so $\tilde\chi$ is constant there. We normalize this constant to $0$; thus $\tilde\chi=0$ on $\partial B(0,r_0)$. Since $u$ is nonconstant, $\tilde\chi$ is not constant on $\bar B(0,r_0)$; replacing $u$ by $-u$ if necessary, we may assume that $\mu=\max_{\bar B(0,r_0)}\tilde\chi>0$. Fix $a\in\R^n$ with $|a|=2r_0$ and $\varepsilon>0$ with $9\varepsilon r_0^2<\mu$. The function $w(x)=\tilde\chi(x)+\varepsilon|x-a|^2$ satisfies $w\le9\varepsilon r_0^2<\mu$ on $\partial B(0,r_0)$, while $w\ge\mu$ at a maximum point of $\tilde\chi$; so $w$ attains its maximum over $\bar B(0,r_0)$ at some $x_*\in B(0,r_0)$. There $\nabla\tilde\chi(x_*)=-2\varepsilon(x_*-a)\ne0$, and since $\nabla\tilde\chi$ vanishes outside $\Omega$, $x_*\in\Omega$. Near $x_*$, $\tilde\chi$ differs from $u$ by a constant, and $D^2w(x_*)\le0$ gives $D^2u(x_*)\le-2\varepsilon I$. Finally, $K+D^2u(x_*)$ has the definite symmetric part $D^2u(x_*)$, so it is invertible: if $(K+D^2u(x_*))\xi=0$, then $\xi\cdot D^2u(x_*)\xi=0$ and $\xi=0$.
\end{proof}

\begin{proof}[Proof of Corollary~\ref{thm:2d}]
By Lemma~\ref{lem:2d}(2) applied to $M=D\varphi(x)$ and to $M=D\psi(x)$, condition \eqref{eq:2dcond} says exactly that $\sym D\varphi(x)$ and $\sym D\psi(x)$ are definite for every $x\in\Omega$. Theorem~\ref{thm:main}(a) applies.
\end{proof}

\begin{remark}[Two types]\label{rem:2dtype}
By Lemma~\ref{lem:2d}(3), in two dimensions \eqref{eq:scalar} reads $\det(\sym D\psi+D^2\chi)=\det\sym D\psi$: a Monge--Amp\`ere equation with the \emph{symmetric} shift $\sym D\psi$, whose determinant $f-g^2/4$ is prescribed by the data. Its type at a solution $\chi$ is that of the linearization $\cof(\sym D\varphi):D^2$, whose determinant is again $f-g^2/4$ by Lemma~\ref{lem:2d}(2); so the equation is elliptic at every solution where $f>g^2/4$ and hyperbolic where $f<g^2/4$. The type of \eqref{eq:lin} is that of $\sym(D\varphi+D\psi)$, by Lemmas~\ref{lem:jacobi} and~\ref{lem:2d}(1), and neither type determines the other. For $\sym D\varphi=I$ and $\sym D\psi=\operatorname{diag}(-3,-\frac13)$, which have the same determinant, the Monge--Amp\`ere equation is elliptic and \eqref{eq:lin} is hyperbolic; for $\operatorname{diag}(2,-1)$ and $\operatorname{diag}(-1,2)$ it is the other way round. Outside the regime of Corollary~\ref{thm:2d}, the planar problem is a uniqueness question for degenerate, hyperbolic or mixed-type Monge--Amp\`ere equations with $\nabla\chi=0$ on $\partial\Omega$. Uniqueness can fail in the mixed-type case, by Theorem~\ref{thm:nonuniq}(a) and Remark~\ref{rem:planar}, and in the hyperbolic case, by Example~\ref{ex:annulus}.
\end{remark}

In the plane, the coefficient matrix of \eqref{eq:lin} is given by the midpoint of the pair, and the proofs of Theorems~\ref{thm:main} and~\ref{thm:hyp} give the following.

\begin{proposition}[Two dimensions: conditions on the sum]\label{prop:sum}
Let $\Omega\subset\R^2$ be a bounded open set, let $\varphi,\psi\in C^1(\bar\Omega;\R^2)$ satisfy \eqref{eq:data}, and let $\Pi=\sym(D\varphi+D\psi)$.
\begin{enumerate}
\item[(a)] If $\Pi(x)$ is definite for every $x\in\Omega$, then $\varphi\equiv\psi$.
\item[(b)] Suppose that $\varphi,\psi\in C^{1,1}(\bar\Omega;\R^2)$, that $\det\Pi<0$ on $\bar\Omega$, and that there is $\tau\in C^{1,1}(\bar\Omega)$ with $\nabla\tau^\perp\cdot\Pi\,\nabla\tau^\perp\ne0$ on $\bar\Omega$. Then $\varphi\equiv\psi$. This holds in particular if $\partial_1(\varphi_1+\psi_1)<0<\partial_2(\varphi_2+\psi_2)$ on $\bar\Omega$, with $\tau=x_1$.
\end{enumerate}
\end{proposition}

\begin{proof}
By Lemmas~\ref{lem:jacobi} and~\ref{lem:2d}(1), $A=\cof\frac12(D\varphi+D\psi)$ and $\sym A=\cof\frac12\Pi=\frac12J\Pi J^\top$. As in the proof of Theorem~\ref{thm:main}(a), it suffices to prove $\varphi=\psi$ on a connected component $\Omega_0$ of $\Omega$.

(a) $\sym A(x)$ is definite for every $x\in\Omega_0$, with the sign of $\Pi(x)$. As in Step~1 of the proof of Theorem~\ref{thm:main}, this sign is constant on $\Omega_0$: there is $\sigma\in\{1,-1\}$ with $\sigma\sym A>0$ in $\Omega_0$. Since $r=0$, \eqref{eq:identity} gives $\int_{\Omega_0}h\cdot(\sigma\sym A)h\,dx=0$, and $h=0$ in $\Omega_0$.

(b) $\sym A$ has determinant $\frac14\det\Pi<0$, so $\pm\sym A$ is nondegenerate with exactly one positive eigenvalue. Since $J^\top\nabla\tau=-\nabla\tau^\perp$, we have $\nabla\tau\cdot\sym A\,\nabla\tau=\frac12\nabla\tau^\perp\cdot\Pi\,\nabla\tau^\perp$. This continuous function does not vanish on the connected set $\bar\Omega_0$, so it has a constant sign $\sigma$ there. Hence $\tau$ is a time function for $\sigma\sym A$ on $\bar\Omega_0$, and Theorem~\ref{thm:hyp}(a) applies on $\Omega_0$. For $\tau=x_1$, $\nabla\tau^\perp=e_2$, and $\Pi_{11}<0<\Pi_{22}$ gives $\det\Pi<0$ and $e_2\cdot\Pi e_2>0$.
\end{proof}

Part (a) contains Corollary~\ref{thm:2d}. Under \eqref{eq:2dcond}, $\sym D\varphi$ and $\sym D\psi$ are definite, with the same sign on each component by Step~2 of the proof of Theorem~\ref{thm:main}, so their sum is definite. The hypothesis of (a) is weaker. By Lemma~\ref{lem:2d}(2), $\sym D\varphi(x)$ and $\sym D\psi(x)$ have the same determinant $f-g^2/4$, so they are definite at the same points; part (a) adds the pairs for which both are indefinite while their sum is definite, as for $\operatorname{diag}(2,-1)$ and $\operatorname{diag}(-1,2)$. Since the midpoint $\frac12(\varphi+\psi)$ also has curl $g$, the hypothesis of (a) means $\det D\big(\tfrac12(\varphi+\psi)\big)>g^2/4$; unlike \eqref{eq:2dcond}, this is not a condition on the data alone. For the pairs of Theorem~\ref{thm:nonuniq}(a), $\Pi\equiv0$. The hypothesis on $\tau$ in (b) cannot be dropped.

\begin{example}[An annulus]\label{ex:annulus}
Let $\Omega=\{x\in\R^2:1<|x|<2\}$, $r=|x|$, $a(r)=\frac14(r-1)(2-r)$, and
\[
\varphi(x)=a(r)\,\frac xr+r\,Jx,\qquad \psi(x)=-a(r)\,\frac xr+r\,Jx .
\]
A map $F=p(r)e_r+q(r)e_\theta$, with $e_r=x/r$ and $e_\theta=Jx/r$, has Jacobian determinant $(pp'+qq')/r$ and scalar curl $q'+q/r$, and neither changes when $p$ is replaced by $-p$. Here $p=\pm a$ and $q=r^2$; so $\varphi\ne\psi$ are real-analytic in a neighbourhood of $\bar\Omega$, they agree on $\partial\Omega$, where $a=0$, and
\[
\det D\varphi=\det D\psi=\frac{aa'}r+2r^2,\qquad \curl\varphi=\curl\psi=3r .
\]
Since $|a|\le\frac1{16}$ and $|a'|\le\frac14$ on $[1,2]$, and $aa'\ge0$ on $[1,\frac32]$, the common Jacobian determinant is at least $2$, and $f-g^2/4=aa'/r-r^2/4<0$ on $\bar\Omega$. Both maps send the circle $\{|x|=r\}$ by a rotation followed by a dilation onto the circle of radius $(a^2+r^4)^{1/2}$, which increases strictly from $1$ to $4$ on $[1,2]$; so they are diffeomorphisms of $\bar\Omega$ onto $\{1\le|y|\le4\}$. In the frame $(e_r,e_\theta)$, $\Pi=\sym(D\varphi+D\psi)=r\,(e_r\otimes e_\theta+e_\theta\otimes e_r)$, so $\det\Pi=-r^2<0$ on $\bar\Omega$, and the null directions of $\Pi$ are $e_r$ and $e_\theta$. No $\tau$ as in Proposition~\ref{prop:sum}(b) exists. On every circle $\{|x|=r\}$, at a maximum point of the restriction of $\tau$, $\nabla\tau$ is radial, so $\nabla\tau^\perp$ is a multiple of $e_\theta$ and $\nabla\tau^\perp\cdot\Pi\,\nabla\tau^\perp=0$. For the same reason, $\pm\sym A=\pm\frac12J\Pi J^\top$ has no time function, so the time function in Theorem~\ref{thm:hyp} cannot be dropped either. Uniqueness thus fails for data with $f<g^2/4$ on all of $\bar\Omega$, whereas for the planar pairs of Theorem~\ref{thm:nonuniq}(a) the function $f-g^2/4$ takes both signs (Remark~\ref{rem:planar}). As Theorem~\ref{thm:bv}(a) requires of distinct real-analytic pairs, $\nu\cdot\cof D\psi\,\nu=0$ on $\partial\Omega$.
\end{example}

\begin{remark}[Linear maps in the plane]\label{rem:linear}
Let $n=2$ and $P\in\R^{2\times2}$. Then $\sym\cof P=\cof\sym P$ is definite if $\det\sym P>0$, the case of Theorem~\ref{thm:main}; it is nondegenerate with exactly one positive eigenvalue if $\det\sym P<0$, the case of Corollary~\ref{cor:linear}; and it is singular if $\det\sym P=0$, when the data of $Px$ satisfy $f=g^2/4$, the borderline case of Corollary~\ref{thm:2d}. In this case:

(1) \emph{The data of $Px$ determine the map.} Let $\Omega\subset\R^2$ be a bounded open set, let $\varphi\in C^1(\bar\Omega;\R^2)$ have the data of $\psi(x)=Px$, and let $h=\varphi-\psi=\nabla\chi$ (Lemma~\ref{lem:reduction}). By Lemma~\ref{lem:2d}(3), $\Phi=\frac12x\cdot(\sym P)x+\chi$ satisfies $\det D^2\Phi=\det D\varphi-\det P+\det\sym P=0$ in $\Omega$. If $\sym P=0$, then $\det D^2\chi\equiv0$, and Lemma~\ref{lem:hess}, applied on each connected component of the bounded open set $\Omega$, shows that $\chi$ is locally constant; so $\varphi=\psi$. Now let $\Omega$ be a Lipschitz domain and $\sym P=s\,a\otimes a$ with $s\ne0$ and $|a|=1$. The map $\nabla\Phi=(\sym P)x+h$ belongs to $C^1(\bar\Omega;\R^2)$, hence to $W^{1,2}(\Omega;\R^2)$, and equals $(\sym P)x$ on $\partial\Omega$, and its Jacobian matrix $D^2\Phi$ is symmetric and singular in $\Omega$. We use a result of Kirchheim and Pakzad in the form \cite[Prop.~1.3]{LP}: if $\Sigma\subset\R^2$ is a bounded Lipschitz domain and $f\in W^{1,2}(\Sigma;\R^2)$ has an almost everywhere symmetric and singular gradient, then $f$ is continuous, and every point of $\Sigma$ has either a neighbourhood or a segment through it, joining $\partial\Sigma$ at both ends, on which $f$ is constant. The proposition is stated there for maps into $\R^3$, whose gradient is a $3\times2$ matrix and cannot be symmetric, so maps into $\R^2$ are meant. Since $\nabla\Phi$ is not constant near any point of the open set $U=\{x\in\Omega:D^2\Phi(x)\ne0\}$, the proposition, applied to $f=\nabla\Phi$ on $\Sigma=\Omega$, shows that every $x\in U$ lies on a segment that joins $\partial\Omega$ at both ends and on which $\nabla\Phi$ is constant. Let $p,q\in\partial\Omega$ be the endpoints of this segment. Then $(\sym P)p=(\sym P)q$, so $a\cdot p=a\cdot q=a\cdot x$, and $\nabla\Phi(x)=(\sym P)p=(\sym P)x$, that is, $h(x)=0$. Hence $D^2\Phi=\sym P\ne0$ on $U$, so $U$ is also closed in $\Omega$. Moreover $U\ne\emptyset$. Otherwise $\nabla\Phi$ would be constant on $\bar\Omega$, and $\partial\Omega$ would lie on a line $\{a\cdot x=c\}$. This is impossible, since some $y\in\Omega$ has, say, $a\cdot y>c$, and the ray $\{y+ta:t\ge0\}$ leaves the bounded set $\Omega$ at a point $z\in\partial\Omega$ with $a\cdot z>c$. Since $\Omega$ is connected, $U=\Omega$, and $\varphi=\psi$. The Lipschitz regularity of $\partial\Omega$ is used only through \cite[Prop.~1.3]{LP}, and the connectedness of $\Omega$ in the last two steps.

(2) \emph{Maps near $P$.} If $\sym P=0$, that is, $P=\frac g2J$, uniqueness fails near $P$, even among polynomial maps (Corollary~\ref{cor:analytic}(b)), and for the pairs given there $\Pi=\sym(D\varphi+D\psi)\equiv0$. Let $\sym P=s\,a\otimes a$ as in (1), and let $\varphi,\psi$ satisfy \eqref{eq:data} on a bounded open set $\Omega$ and $\|D\varphi-P\|\le\varepsilon$, $\|D\psi-P\|\le\varepsilon$ on $\bar\Omega$, with $\varepsilon<|s|$. Then $|a\cdot\Pi a-2s|\le2\varepsilon$, so $a\cdot\Pi a$ has the sign of $s$ and does not vanish. Consequently, if $\det\Pi<0$ on $\bar\Omega$, Proposition~\ref{prop:sum}(b) applies to $C^{1,1}$ maps with $\tau(x)=-Ja\cdot x$, for which $\nabla\tau^\perp=a$; and if $\varphi,\psi$ are real-analytic in a neighbourhood of $\bar\Omega$, Theorem~\ref{thm:analytic} applies with the same $\tau$, whatever the sign of $\det\Pi$, because $\nabla\tau\cdot\sym A\,\nabla\tau=\frac12\,a\cdot\Pi a$. If $\det\Pi>0$ in $\Omega$, then $\Pi$ is definite in $\Omega$, and Proposition~\ref{prop:sum}(a) gives $\varphi\equiv\psi$ for $C^1$ maps; this does not use the closeness to $P$. Both statements about the sign of $\det\Pi$ may be applied on each component of $\Omega$ separately, so for $C^{1,1}$ maps near such $P$ only the pairs remain for which, on some component $\Omega_0$ of $\Omega$, $\det\Pi$ vanishes somewhere in $\Omega_0$, or is negative in $\Omega_0$ and vanishes somewhere on $\partial\Omega_0$. %
\end{remark}

\subsection{Non-uniqueness in even dimensions}\label{subsec:nonuniq}

\begin{lemma}[Images of balls]\label{lem:ball}
Let $n\ge2$, let $B_0\subset\R^n$ be an open ball, let $L\in\R^{n\times n}$ be invertible, and let $F\in C^1(\bar B_0;\R^n)$ be injective on $\bar B_0$, with $\det DF\ne0$ in $B_0$ and $F(x)=Lx$ for $x\in\partial B_0$. Then $F(\bar B_0)=L(\bar B_0)$.
\end{lemma}

\begin{proof}
The set $L(\partial B_0)=F(\partial B_0)$ is the boundary of the ellipsoid $L(B_0)$, and the components of its complement are $L(B_0)$ and the unbounded set $\R^n\setminus L(\bar B_0)$. The set $F(B_0)$ is open by the inverse function theorem, connected and bounded, and it does not meet $F(\partial B_0)$, because $F$ is injective. It is closed in $\R^n\setminus F(\partial B_0)$: if $x_k\in B_0$ and $F(x_k)\to y\notin F(\partial B_0)$, then a subsequence of $(x_k)$ converges to some $x\in\bar B_0$, and $F(x)=y$ forces $x\in B_0$. Hence $F(B_0)$ is a bounded component of $\R^n\setminus L(\partial B_0)$, that is, $F(B_0)=L(B_0)$, and $F(\bar B_0)=L(B_0)\cup L(\partial B_0)=L(\bar B_0)$.
\end{proof}

\begin{proof}[Proof of Theorem~\ref{thm:nonuniq}(a)]
Since $u\in C^2(\bar\Omega)$, the maps $\varphi=Kx-\nabla u$ and $\psi=Kx+\nabla u$ belong to $C^1(\bar\Omega;\R^n)$, and $\varphi-\psi=-2\nabla u\not\equiv0$. On $\partial\Omega$, $\nabla u=0$ gives $\varphi=\psi=Kx$. Since $D^2u$ is symmetric and $K^\top=-K$,
\[
D\psi=K+D^2u,\qquad D\varphi=K-D^2u=-(K+D^2u)^\top=-D\psi^\top ,
\]
so $\curl\varphi=\curl\psi=K-K^\top=2K$ and $\det D\varphi=(-1)^n\det D\psi=\det D\psi$, as $n$ is even. Thus \eqref{eq:data} holds.
\end{proof}

\begin{remark}[The planar pairs]\label{rem:planar}
Let $n=2$ and $K=\frac g2J$, so that $g$ is the common scalar curl. By Lemma~\ref{lem:2d}(2) applied to $D\psi$, whose symmetric part is $D^2u$, the common Jacobian determinant is $f=g^2/4+\det D^2u$. Since $\cof M:M=2\det M$ for $M\in\R^{2\times2}$, Lemma~\ref{lem:piola} with $F=v=\nabla u$ gives $\int_{\Omega_0}\det D^2u\,dx=\frac12\int_{\Omega_0}\cof D^2u:D^2u\,dx=0$ for every connected component $\Omega_0$ of $\Omega$. On a component on which $u$ is not constant, $\det D^2u$ is positive somewhere by Lemma~\ref{lem:hess}. A continuous function with zero mean that is positive somewhere is negative on a nonempty open set, so $f<g^2/4$ on a nonempty open subset of $\Omega$. There $\sym D\varphi=-D^2u$ and $\sym D\psi=D^2u$ are indefinite, and $\sym(D\varphi+D\psi)=0$ everywhere. Finally, let $\Omega$ be convex and $\|D^2u\|<|g|/2$ on $\bar\Omega$. For $x\ne y$ in $\bar\Omega$, $|\nabla u(x)-\nabla u(y)|\le\max_{\bar\Omega}\|D^2u\|\,|x-y|<\frac{|g|}2|x-y|=|K(x-y)|$, so $\psi(x)\ne\psi(y)$, and likewise for $\varphi$. Both maps are therefore injective on $\bar\Omega$, and $f>0$ on $\bar\Omega$ because $|\det D^2u|\le\|D^2u\|^2<g^2/4$.
\end{remark}

\begin{example}[Two diffeomorphisms of the disk with the same data]\label{ex:disk}
Let $\Omega=\{|x|<1\}\subset\R^2$, $g=2$ (so $K=J$), and $u(x)=\frac1{20}(1-|x|^2)^3$. Writing $s=1-|x|^2$, one has $\nabla u=-\frac3{10}s^2x$, so that
\[
\varphi(x)=Jx+\tfrac3{10}(1-|x|^2)^2x,\qquad \psi(x)=Jx-\tfrac3{10}(1-|x|^2)^2x ,
\]
and $\varphi=\psi=Jx$ on $\{|x|=1\}$. The Hessian $D^2u=-\frac3{10}s^2I+\frac65s\,x\otimes x$ has eigenvalues $-\frac3{10}s^2$ and $\frac65s-\frac32s^2$, and
\[
\det D^2u=\tfrac9{100}s^3(5s-4),\qquad f=1+\det D^2u\in\big[\tfrac{12257}{12500},\tfrac{109}{100}\big]\subset[0.98,1.09]\quad\text{on }\bar\Omega .
\]
By Theorem~\ref{thm:nonuniq}(a), $\varphi\ne\psi$ have the same boundary values, Jacobian determinant and curl, and $f<g^2/4=1$ exactly where $\frac15<|x|^2<1$. They are orientation-preserving $C^\infty$ diffeomorphisms of the closed disk onto itself. Indeed, on the closed ball $\bar B(0,\frac65)$ one has $s\ge-\frac{11}{25}$, so both eigenvalues of $D^2u$ have modulus at most $\frac{1023}{1250}<1=|g|/2$. The last part of Remark~\ref{rem:planar} uses only the convexity of the set and the bound on $D^2u$; applied on $B(0,\frac65)$, it shows that $\varphi$ and $\psi$ are injective, with positive Jacobian determinant, on a neighbourhood of $\bar\Omega$. Lemma~\ref{lem:ball} with $L=J$ gives $\varphi(\bar\Omega)=\psi(\bar\Omega)=\bar\Omega$.
\end{example}

\begin{proof}[Proof of Theorem~\ref{thm:nonuniq}(b) for even $n$]
Let $n=2\ell$, let $\JJ\in\R^{n\times n}$ be block diagonal with $\ell$ diagonal blocks $J$, let $\vartheta\in C^\infty([0,\infty))$ satisfy $\vartheta=\pi/2$ on $[0,\frac12]$ and $\vartheta=0$ on $[\frac34,\infty)$, and let $\beta\in C^\infty([0,\infty))$ be nonzero with support in $(0,\frac12)$. For $\alpha\in C^\infty([0,\infty))$ constant near $0$, put
\[
O_\alpha(x)=\cos\alpha(|x|)\,I+\sin\alpha(|x|)\,\JJ,\qquad F_\alpha(x)=O_\alpha(x)\,x .
\]
Since $\alpha(|x|)$ is constant near $x=0$, $F_\alpha\in C^\infty(\R^n;\R^n)$. As $\JJ^\top=-\JJ$ and $\JJ^2=-I$, each $O_\alpha(x)$ is orthogonal, commutes with $\JJ$, and has $\det O_\alpha(x)=1$, its diagonal $2\times2$ blocks being rotations. The matrix $O_\alpha(x)$ depends only on $|x|$, so $F_\alpha$ maps every sphere $\{|x|=\rho\}$ bijectively onto itself. Since $\partial_jO_\alpha=\alpha'(|x|)\,x_j|x|^{-1}\,\JJ O_\alpha$ for $x\ne0$, we get $DF_\alpha=O_\alpha\,\big(I+\JJ x\otimes\nabla[\alpha(|x|)]\big)$ and
\[
\det DF_\alpha=1+\nabla[\alpha(|x|)]\cdot\JJ x=1+\alpha'(|x|)\,|x|^{-1}\,x\cdot\JJ x=1 .
\]
So $F_\alpha$ is a bijection of $\R^n$ with Jacobian determinant $1$, and by the inverse function theorem a volume-preserving $C^\infty$ diffeomorphism. Let $\varphi=F_{\vartheta-\beta}$ and $\psi=F_{\vartheta+\beta}$. They equal the identity on $\{|x|\ge\frac34\}$, where $\vartheta=\beta=0$, they map $\bar B$ onto itself, and $\det D\varphi=\det D\psi=1$. Moreover
\[
\varphi(x)-\psi(x)=2\sin\beta(|x|)\,\big(\sin\vartheta(|x|)\,x-\cos\vartheta(|x|)\,\JJ x\big)=2\sin\beta(|x|)\,x ,
\]
because $\vartheta=\pi/2$ on the support of $\beta$. This is the gradient of the radial function $u(x)=\int_0^{|x|}2\rho\sin\beta(\rho)\,d\rho$, which is $C^\infty$ because $\beta$ vanishes near $0$; so $\curl\varphi=\curl\psi$. Finally, $\sin\beta\not\equiv0$, because $\beta$ is continuous, not identically zero and vanishes near $0$; so $\varphi\ne\psi$.
\end{proof}

For $n=2$, in polar coordinates with $r=|x|$, one has $F_\alpha=r\cos\alpha\,e_r+r\sin\alpha\,e_\theta$, so the common scalar curl of $\varphi$ and $\psi$ is $g=r^{-1}\frac{d}{dr}\big(r^2\sin(\vartheta\mp\beta)\big)$, which on $\{r\le\frac12\}$ equals $r^{-1}\frac{d}{dr}(r^2\cos\beta)$. Thus $g=2$ near $0$ and $\int_0^{1/2}(g-2)\,r\,dr=\big[r^2(\cos\beta-1)\big]_0^{1/2}=0$, whereas $g\not\equiv2$ on $(0,\frac12)$, since otherwise $\cos\beta\equiv1$ and $\beta$, being continuous and $0$ near $0$, would vanish identically. So $g>2$ somewhere, and there $\det D\varphi=1<g^2/4$, in accordance with Corollary~\ref{thm:2d}.

\begin{remark}[Odd dimensions]\label{rem:nonuniq}
For odd $n$ one has $\det(-D\psi^\top)=-\det D\psi$, so the pair of Theorem~\ref{thm:nonuniq}(a) satisfies \eqref{eq:data} only if $\det(K+D^2u)\equiv0$ in $\Omega$. Lemma~\ref{lem:hess}, applied on a component on which $u$ is not constant, excludes this, since $\det(K+D^2u)\ne0$ at a point where $D^2u$ is definite. Hence the reflection never produces a counterexample in odd dimensions. Instead, the reflection pairs are used in the even dimension $n-1$ and lifted to dimension $n$ (Section~\ref{subsec:lift}).
\end{remark}

\begin{remark}[Degenerate pairs]\label{rem:degenerate}
If the common Jacobian determinant may vanish, pairs with the same data are easy to find on every bounded open set $\Omega\subset\R^n$, $n\ge2$. Let $\chi\in C^2(\bar\Omega)$ satisfy $\nabla\chi=0$ on $\partial\Omega$ and $\nabla\chi\not\equiv0$, and let $M\in\R^{n\times n}$ satisfy $\det M=\det(M-I)$. Then $\varphi=M\nabla\chi$ and $\psi=(M-I)\nabla\chi$ are distinct and satisfy \eqref{eq:data}, because $\varphi-\psi=\nabla\chi$ vanishes on $\partial\Omega$ and has a symmetric Jacobian matrix, and $\det D\varphi=\det M\det D^2\chi=\det D\psi$. One may take $M=\frac12I$ for even $n$ and $M=\operatorname{diag}(\frac12,2,\frac13,\frac12,\dots,\frac12)$ for odd $n$, and, on the unit ball, $\chi=(1-|x|^2)^2$, which gives polynomial maps. Simpler still, $(\partial_1\chi,0,\dots,0)$ and $(0,-\partial_2\chi,\dots,-\partial_n\chi)$ satisfy \eqref{eq:data} with Jacobian determinant $0$. Pairs of this kind exist near every $P\in\R^{n\times n}$ of rank at most $n-2$ (proof of Corollary~\ref{cor:analytic}(b)). For the pairs $M\nabla\chi$, $(M-I)\nabla\chi$, the common Jacobian determinant vanishes at every regular point of $\partial\Omega$, where $D^2\chi=c\,\nu\otimes\nu$ by Lemma~\ref{lem:bdry}(b), and it also vanishes somewhere in $\Omega$. Indeed, suppose that $\det D^2\chi\ne0$ in $\Omega$, and let $\Omega_1$ be a component of $\Omega$ on which $\nabla\chi\not\equiv0$. Then $\nabla\chi=0$ on $\partial\Omega_1\subset\partial\Omega$. Since $\R^n\setminus\{0\}$ is path connected, the Brouwer degree $\dg(\nabla\chi,\Omega_1,y)$ is the same for all $y\ne0$, by the property (d3) in \cite[\S1]{Deimling} applied to the constant homotopy $\nabla\chi$ and a path in $\R^n\setminus\{0\}$; it is $0$ for large $|y|$ \cite[\S1.4]{Deimling}. But $\det D^2\chi$ has constant sign on $\Omega_1$, so for $y\ne0$ in the image $\nabla\chi(\Omega_1)$ the degree is $\pm$ the number of preimages of $y$ in $\Omega_1$ \cite[\S1.4, Thm.~1.1]{Deimling}, which is not $0$. So these pairs do not bear on questions (a) and (b) of open problem~\ref{op:odd} in Section~\ref{sec:open}, which concern maps whose Jacobian determinant has no zeros in the open ball or, in (b), on the closed ball.
\end{remark}

\begin{remark}[A uniqueness theorem for planar immersions]\label{rem:gruber}
Theorem~3.4 of \cite{Gruber}, on p.~130, reads:
\begin{quote}
Let $M\subset\R^2$ be a smooth two-dimensional manifold with boundary $\partial M$ and let $\varphi,\psi:M\to\R^2$ be smooth immersions satisfying
\[
\operatorname{Jac}\varphi=\operatorname{Jac}\psi,\qquad \nabla\times\varphi=\nabla\times\psi,\qquad \varphi|_{\partial M}=\psi|_{\partial M}.
\]
Then $\varphi\equiv\psi$ on $M$.
\end{quote}
Here $\operatorname{Jac}\varphi=\det D\varphi$, and the curl is written as $\nabla\times\varphi=\nabla\cdot(J\varphi)$, where, unlike elsewhere in this paper, $J$ is the unit pseudoscalar of the geometric algebra of $\R^2$, which acts on vectors as the clockwise rotation by $90^\circ$ \cite[pp.~127--128]{Gruber}. Thus $\nabla\times\varphi=\partial_1\varphi_2-\partial_2\varphi_1$. Example~\ref{ex:disk} is a counterexample, with $M$ the closed unit disk and $\det D\varphi=\det D\psi>0$; by Theorem~\ref{thm:nonuniq}(b), the common boundary values may even be those of the identity, and the common Jacobian determinant identically $1$. In \cite[p.~128]{Gruber} the adjective ``smooth'' is used ``to denote as much regularity as necessary for the arguments to hold''; the maps of Example~\ref{ex:disk} are polynomial, so the counterexample does not depend on this convention.
The proof in \cite{Gruber} combines two lemmas: two immersions with the same induced metric and the same boundary values coincide \cite[Lemma~3.3, p.~129]{Gruber}, and ``the Riemannian metric $d\varphi\cdot d\varphi$ induced on $M$ by $\varphi$ is computable from the Jacobian determinant $\operatorname{Jac}\varphi$ and the curl function $\nabla\times\varphi$'' \cite[Lemma~3.1, p.~128]{Gruber}. Here $d\varphi\cdot d\varphi$ is the metric with matrix $D\varphi^\top D\varphi$. The second lemma does not hold: $\varphi(x)=x$ and $\psi(x)=(2x_1,x_2/2)$ both have Jacobian determinant $1$ and curl $0$, but $D\varphi^\top D\varphi=I$ and $D\psi^\top D\psi=\operatorname{diag}(4,\frac14)$. In the proof of that lemma, the trace and the determinant of the product of $D\varphi$ with the rotation by $90^\circ$ are prescribed by the data; they determine its eigenvalues, but not its eigenvectors, which the construction of the metric also uses. In Example~\ref{ex:disk} the two maps also induce different metrics, since $D\varphi^\top D\varphi-D\psi^\top D\psi=2\big(KD^2u-D^2u\,K\big)$ vanishes only at the origin and on the unit circle.
\end{remark}

\subsection{Odd dimensions: lifting}\label{subsec:lift}

In this subsection $n\ge3$. Write $x=(x_1,x_2,z)$ with $z=(z_1,\dots,z_{n-2})=(x_3,\dots,x_n)$, and for $w\in\R^{n-2}$ let $\hat w=(0,0,w)\in\R^n$. Let $r=(x_1^2+x_2^2)^{1/2}$; on $\{r>0\}$ we use the angle $\theta$, with $x_1=r\cos\theta$ and $x_2=r\sin\theta$, and the orthonormal frame
\[
e_r=(\cos\theta,\sin\theta,0,\dots,0),\qquad e_\theta=(-\sin\theta,\cos\theta,0,\dots,0),\qquad e_3,\dots,e_n .
\]
Let $\Half=(0,\infty)\times\R^{n-2}\subset\R^{n-1}$, whose points we write $\varsigma=(s,z)$, and for $x\in\{r>0\}$ let
\[
s=\tfrac12r^2,\qquad \Sq(x)=(s,z)\in\Half .
\]
The map $\Sq:\{r>0\}\to\Half$ is real-analytic, open and surjective, and its fibres $\Sq^{-1}(\varsigma)$, $\varsigma\in\Half$, are circles. For a function $\eta$ on a subset of $\Half$ we also write $\eta$ for $\eta\circ\Sq$. Since $\nabla s=r\,e_r$, the chain rule gives $\nabla(\eta\circ\Sq)=r\eta_s\,e_r+\widehat{\nabla_z\eta}$, and we write $\eta_r=r\eta_s$ for the radial derivative. Subscripts $s$, $z_k$ and $r$ on scalar functions, and on the map $v$ below, denote partial derivatives, and integer subscripts denote components. For maps with values in $\R^{n-1}=\R\times\R^{n-2}$, such as $\Lambda$ below, the subscripts $s$ and $z$ denote the two components, as in $\Lambda=(\Lambda_s,\Lambda_z)$. For a vector $\xi\in\R^n$ at a point with $r>0$ we write $\xi_r=\xi\cdot e_r$, $\xi_\theta=\xi\cdot e_\theta$ and $\xi_z=(\xi_3,\dots,\xi_n)$, so that $\xi=\xi_re_r+\xi_\theta e_\theta+\widehat{\xi_z}$. When $(x_1,x_2)$ is identified with $x_1+ix_2\in\mathbb C$, the vectors $e_r$ and $e_\theta$ correspond to $e^{i\theta}$ and $ie^{i\theta}$.

\begin{lemma}[Equivariant maps]\label{lem:eq}
Let $E\subset\Half$ be open, let $f,g\in C^1(E)$ and $v\in C^1(E;\R^{n-2})$, and let
\[
F=f\,e_r+g\,e_\theta+\hat v\quad\text{on }\Sq^{-1}(E),\qquad \Lambda=\Big(\tfrac12\big(f^2+g^2\big),\,v\Big):E\to\R^{n-1}.
\]
\begin{enumerate}
\item[(a)] $F\in C^1(\Sq^{-1}(E);\R^n)$, and $\det DF(x)=\det D\Lambda(\Sq(x))$ for $x\in\Sq^{-1}(E)$; we write this as $\det DF=\det D\Lambda$. If $f,g,v$ are $C^k$, $C^\infty$ or real-analytic, so is $F$.
\item[(b)] If $f^2+g^2>0$ on $E$, then $\Sq\circ F=\Lambda\circ\Sq$ on $\Sq^{-1}(E)$, and $F$ maps every circle $\Sq^{-1}(\varsigma)$, $\varsigma\in E$, onto the circle $\Sq^{-1}(\Lambda(\varsigma))$. Hence $F(\Sq^{-1}(E'))=\Sq^{-1}(\Lambda(E'))$ for every $E'\subset E$, and $F$ is injective on $\Sq^{-1}(E')$ if and only if $\Lambda$ is injective on $E'$.
\end{enumerate}
\end{lemma}

\begin{proof}
(a) The functions $r$, $s$, $e_r$, $e_\theta$ are real-analytic on $\{r>0\}$, which gives the regularity. For functions of $\Sq$ we have $\partial_r=r\partial_s$, and $\partial_re_r=\partial_re_\theta=0$, $\partial_\theta e_r=e_\theta$, $\partial_\theta e_\theta=-e_r$. So the derivatives of $F$ in the directions $e_r$, $e_\theta$ and $e_{k+2}$, $1\le k\le n-2$, are
\[
\partial_rF=r\big(f_s\,e_r+g_s\,e_\theta+\widehat{v_s}\big),\qquad \tfrac1r\partial_\theta F=\tfrac1r\big(f\,e_\theta-g\,e_r\big),\qquad \partial_{z_k}F=f_{z_k}e_r+g_{z_k}e_\theta+\widehat{v_{z_k}} .
\]
Let $N$ be the matrix of $DF(x)$ in the frame $(e_r,e_\theta,e_3,\dots,e_n)$, used for the directions and for the components. Its second column is $(-g/r,\,f/r,\,0,\dots,0)^\top$. Deleting the second column and the first row leaves $D(g,v)\operatorname{diag}(r,I_{n-2})$, and deleting the second column and the second row leaves $D(f,v)\operatorname{diag}(r,I_{n-2})$, where $D$ is the Jacobian matrix with respect to $\varsigma=(s,z)$. Expansion along the second column gives
\[
\det N=(-1)^{1+2}\Big(-\frac gr\Big)\,r\det D(g,v)+(-1)^{2+2}\,\frac fr\,r\det D(f,v)=g\det D(g,v)+f\det D(f,v).
\]
The determinant is linear in its first row, and $\nabla\frac12(f^2+g^2)=f\nabla f+g\nabla g$, so $\det N=\det D\Lambda$. If $Q$ is the orthogonal matrix with columns $e_r,e_\theta,e_3,\dots,e_n$, then $DF(x)=QNQ^\top$, so $\det DF(x)=\det N$.

(b) In complex notation, the $(x_1,x_2)$-component of $F(x)$ is $(f+ig)(\Sq(x))\,e^{i\theta}$, whose modulus $\rho'$ satisfies $\frac12\rho'^2=\frac12(f^2+g^2)=\Lambda_s$, and the $z$-component of $F(x)$ is $v(\Sq(x))$. So $\Sq(F(x))=\Lambda(\Sq(x))$. As $\theta$ runs through $\R$, $(f+ig)(\varsigma)e^{i\theta}$ runs through the whole circle of radius $\rho'>0$, so $F(\Sq^{-1}(\varsigma))=\Sq^{-1}(\Lambda(\varsigma))$, and the statement about images follows. If $\varsigma\ne\varsigma'$ and $\Lambda(\varsigma)=\Lambda(\varsigma')$, the disjoint circles $\Sq^{-1}(\varsigma)$ and $\Sq^{-1}(\varsigma')$ have the same image. Conversely, let $\Lambda$ be injective on $E'$, and let $F(x)=F(x')$ with $\Sq(x),\Sq(x')\in E'$. Then $\Lambda(\Sq(x))=\Lambda(\Sq(x'))$, so $\Sq(x)=\Sq(x')=\varsigma$, and $(f+ig)(\varsigma)e^{i\theta}=(f+ig)(\varsigma)e^{i\theta'}$ gives $e^{i\theta}=e^{i\theta'}$, so $x=x'$.
\end{proof}

\begin{proposition}[Lifting]\label{prop:lift}
Let $D$ be a bounded open set with $\bar D\subset\Half$, let $U\subset\Half$ be open with $\bar D\subset U$, and let $\Lambda_\pm\in C^1(U;\R^{n-1})$ and $\chi\in C^2(U)$ satisfy
\begin{equation}\label{eq:lowdata}
\Lambda_+-\Lambda_-=\nabla\chi\ \text{in }U,\qquad \nabla\chi=0\ \text{on }\partial D,\qquad \det D\Lambda_+=\det D\Lambda_-\ \text{in }D .
\end{equation}
Let $\bar\Lambda=\frac12(\Lambda_++\Lambda_-)=(\bar\Lambda_s,\bar\Lambda_z)$, and suppose that
\begin{equation}\label{eq:beta}
\beta:=2\bar\Lambda_s-\frac1{2s}-\frac s2\,\chi_s^2>0\qquad\text{on }\bar D .
\end{equation}
Let $E=\{\varsigma\in U:\beta(\varsigma)>0\}$, $b=\beta^{1/2}$ on $E$, $\Omega=\Sq^{-1}(D)$, and on $\Sq^{-1}(E)$
\begin{equation}\label{eq:lift}
\varphi=\Big(\frac1r+\frac12\chi_r\Big)e_r+b\,e_\theta+\widehat{\Lambda_{+,z}},\qquad
\psi=\Big(\frac1r-\frac12\chi_r\Big)e_r+b\,e_\theta+\widehat{\Lambda_{-,z}} .
\end{equation}
\begin{enumerate}
\item[(a)] On $\Sq^{-1}(E)$: $\Sq\circ\varphi=\Lambda_+\circ\Sq$, $\Sq\circ\psi=\Lambda_-\circ\Sq$, $\det D\varphi=\det D\Lambda_+$, $\det D\psi=\det D\Lambda_-$, and $\varphi-\psi=\nabla(\chi\circ\Sq)$. Consequently $\varphi,\psi\in C^1(\bar\Omega;\R^n)$ satisfy \eqref{eq:data} on $\Omega$, with $\det D\varphi=\det D\psi=\det D\Lambda_+$ in $\Omega$, and $\varphi\ne\psi$ somewhere in $\Omega$ if and only if $\nabla\chi\ne0$ somewhere in $D$. If $\Lambda_\pm$ are $C^k$ and $\chi$ is $C^{k+1}$ on $U$, $1\le k\le\infty$, or if all three are real-analytic, then $\varphi,\psi$ are $C^k$, or real-analytic, on $\Sq^{-1}(E)$.
\item[(b)] If $\Lambda_+$ is injective on a set $E'\subset E$, then $\varphi$ is injective on $\Sq^{-1}(E')$ and $\varphi(\Sq^{-1}(E'))=\Sq^{-1}(\Lambda_+(E'))$; likewise for $\psi$ and $\Lambda_-$.
\item[(c)] Parts (a) and (b) remain true if, instead of $\chi$, a field $h_0\in C^1(U;\R^{n-1})$ with $Dh_0$ symmetric in $D$ is given, $h_0=(h_{0,s},h_{0,z})$, and $\nabla\chi$ is replaced by $h_0$ in \eqref{eq:lowdata} and in (a), $\chi_s$ and $\chi_r$ by $h_{0,s}$ and $rh_{0,s}$ in \eqref{eq:beta} and \eqref{eq:lift}, and $\nabla(\chi\circ\Sq)$ by $D\Sq^\top(h_0\circ\Sq)$; the regularity statement then needs only that $\Lambda_\pm$ are $C^k$, or real-analytic.
\end{enumerate}
\end{proposition}

\begin{proof}
The map $\Sq$ is continuous and open on $\{r>0\}$, and $\bar D$ is a compact subset of $\Half$; hence $\Sq^{-1}(\bar D)$ is compact, $\bar\Omega=\Sq^{-1}(\bar D)$ and $\partial\Omega=\Sq^{-1}(\partial D)$. The open set $E$ contains $\bar D$, and $b\in C^1(E)$. Let $f_\pm=r^{-1}\pm\frac12\chi_r$, $g=b$ and $v_\pm=\Lambda_{\pm,z}$; these are functions of $\varsigma$ because $r=(2s)^{1/2}$ and $\chi_r=(2s)^{1/2}\chi_s$. Since $\frac1{2s}=r^{-2}$ and $\frac s2\chi_s^2=\frac14\chi_r^2$,
\[
\tfrac12\big(f_\pm^2+b^2\big)=\tfrac12\Big(r^{-2}\pm r^{-1}\chi_r+\tfrac14\chi_r^2+2\bar\Lambda_s-r^{-2}-\tfrac14\chi_r^2\Big)=\bar\Lambda_s\pm\tfrac12\chi_s=\Lambda_{\pm,s},
\]
because $\Lambda_\pm=\bar\Lambda\pm\frac12\nabla\chi$. So the map $\Lambda$ of Lemma~\ref{lem:eq} for $\varphi$ is $\Lambda_+$, and for $\psi$ it is $\Lambda_-$. As $f_\pm^2+b^2\ge b^2>0$ on $E$, Lemma~\ref{lem:eq} gives the first four identities in (a), the regularity statements, and (b). Next, $\varphi-\psi=\chi_re_r+\widehat{\nabla_z\chi}=\nabla(\chi\circ\Sq)$, and $\chi\circ\Sq\in C^2(\Sq^{-1}(U))$, so $D(\varphi-\psi)$ is symmetric and $\curl\varphi=\curl\psi$. On $\partial\Omega=\Sq^{-1}(\partial D)$, $\nabla\chi=0$, so $\chi_r=0$, $\Lambda_+=\Lambda_-$ and $\varphi=\psi$. In $\Omega$, $\det D\varphi=\det D\Lambda_+=\det D\Lambda_-=\det D\psi$. The maps are $C^1$ on the open set $\Sq^{-1}(E)$, which contains the compact set $\bar\Omega$. Multiplying them by a function in $C_c^\infty(\Sq^{-1}(E))$ equal to $1$ near $\bar\Omega$ gives maps in $C^1(\R^n;\R^n)$ that agree with $\varphi$, $\psi$ on $\bar\Omega$, so $\varphi,\psi\in C^1(\bar\Omega;\R^n)$. Finally, $|\nabla(\chi\circ\Sq)|^2=r^2\chi_s^2+|\nabla_z\chi|^2$ vanishes at $x$ if and only if $\nabla\chi(\Sq(x))=0$.

For (c), the same proof applies: $b\in C^1(E)$ because $h_{0,s}\in C^1(U)$; the identity $\frac12(f_\pm^2+b^2)=\Lambda_{\pm,s}$ uses only $\Lambda_\pm=\bar\Lambda\pm\frac12h_0$; and $\varphi-\psi=rh_{0,s}e_r+\widehat{h_{0,z}}=D\Sq^\top(h_0\circ\Sq)$ vanishes on $\partial\Omega=\Sq^{-1}(\partial D)$ and has the Jacobian matrix $h_{0,s}(\Sq)\,(e_1\otimes e_1+e_2\otimes e_2)+D\Sq^\top(Dh_0\circ\Sq)D\Sq$, which is symmetric in $\Omega$ because $Dh_0$ is symmetric in $D$. Finally, $|D\Sq^\top(h_0\circ\Sq)|^2=r^2h_{0,s}^2+|h_{0,z}|^2$ vanishes at $x$ if and only if $h_0(\Sq(x))=0$.
\end{proof}

Condition \eqref{eq:beta} is harmless. Adding a constant vector $(L,0,\dots,0)$ to $\Lambda_+$ and $\Lambda_-$ leaves \eqref{eq:lowdata} unchanged and adds $2L$ to $\beta$; and replacing $\Lambda_\pm$ and $D$ by $\Lambda_\pm(\cdot-w)$ and $D+w$ (and $\chi$, or $h_0$, accordingly) moves a bounded set $D$ into $\Half$. So every pair $\Lambda_\pm\in C^1(\bar D;\R^{n-1})$ that satisfies \eqref{eq:data} on a bounded open set $D\subset\R^{n-1}$ gives, by part (c) with $h_0=\Lambda_+-\Lambda_-$ and after these normalizations, a pair of maps on $\Sq^{-1}(D)\subset\R^n$ that satisfies \eqref{eq:data}, whose common Jacobian determinant is that of the normalized $\Lambda_+$ composed with $\Sq$. Non-uniqueness thus lifts from dimension $n-1$ to dimension $n$.

We lift the reflection pairs of Theorem~\ref{thm:nonuniq}(a), which exist in the even dimension $n-1$ when $n$ is odd.

\begin{proposition}[Lifted reflection pairs]\label{prop:liftrefl}
Let $n\ge3$ be odd.
\begin{enumerate}
\item[(a)] Let $K\in\R^{(n-1)\times(n-1)}$ be skew-symmetric, $c_0\in\R^{n-1}$, and $\Lambda_0(\varsigma)=K\varsigma+c_0=(\Lambda_{0,s},\Lambda_{0,z})$. Let $D$ be a bounded connected open set with $\bar D\subset\Half$, and let $\chi\in C^2(\Half)$ be nonconstant on $D$, with $\nabla\chi=0$ on $\partial D$ and $2\Lambda_{0,s}-\frac1{2s}-\frac s2\chi_s^2>0$ on $\bar D$. Then on $\Omega=\Sq^{-1}(D)$ the maps
\begin{equation}\label{eq:pair}
\varphi,\psi=\Big(\frac1r\pm\frac12\chi_r\Big)e_r+b\,e_\theta+\big(\Lambda_{0,z}\pm\tfrac12\nabla_z\chi\big)^{\wedge},\qquad b=\Big(2\Lambda_{0,s}-\frac1{r^2}-\frac14\chi_r^2\Big)^{1/2},
\end{equation}
with the upper sign for $\varphi$, are distinct maps in $C^1(\bar\Omega;\R^n)$ that satisfy \eqref{eq:data}, and
\[
\det D\varphi=\det D\psi=\det\big(K+\tfrac12D^2\chi\big)\qquad\text{in }\Omega .
\]
If $\chi$ is real-analytic in a neighbourhood of $\bar D$, then $\varphi$ and $\psi$ are real-analytic in a neighbourhood of $\bar\Omega$.
\item[(b)] In (a), let moreover $K$ be invertible, $D$ a ball, and $\|D^2\chi\|<2\mu_K$ on $\bar D$, where $\mu_K=\|K^{-1}\|^{-1}$. Then $\det D\varphi=\det D\psi>0$ on $\bar\Omega$, $\varphi$ and $\psi$ are $C^1$ diffeomorphisms of a neighbourhood of $\bar\Omega$ onto open sets, and $\varphi(\bar\Omega)=\psi(\bar\Omega)=\Sq^{-1}(\Lambda_0(\bar D))$. If $K$ is orthogonal and $\Lambda_0(\varsigma)=\varsigma_c+K(\varsigma-\varsigma_c)$, where $\varsigma_c$ is the centre of $D$, then $\varphi(\bar\Omega)=\psi(\bar\Omega)=\bar\Omega$.
\end{enumerate}
\end{proposition}

The set $\Omega$ is homeomorphic to $S^1\times D$; for $n=3$ and a disk $D$ it is a solid torus.

\begin{proof}
(a) Let $\Lambda_\pm=\Lambda_0\pm\frac12\nabla\chi$ on $U=\Half$. Then $\Lambda_+-\Lambda_-=\nabla\chi$ and $\bar\Lambda=\Lambda_0$, so \eqref{eq:beta} is the hypothesis on $\Lambda_{0,s}$, and \eqref{eq:lift} is \eqref{eq:pair}. We have $D\Lambda_\pm=K\pm\frac12D^2\chi$, and since $K^\top=-K$, $D^2\chi$ is symmetric and $n-1$ is even,
\[
\det\big(K-\tfrac12D^2\chi\big)=\det\big(K-\tfrac12D^2\chi\big)^\top=\det\big(-K-\tfrac12D^2\chi\big)=(-1)^{n-1}\det\big(K+\tfrac12D^2\chi\big),
\]
which is $\det(K+\frac12D^2\chi)$. So \eqref{eq:lowdata} holds, and Proposition~\ref{prop:lift}(a) gives the claims; $\varphi\ne\psi$ because $\chi$ is nonconstant on the connected set $D$, so $\nabla\chi\ne0$ somewhere in $D$. If $\chi$ is real-analytic in a neighbourhood $U'$ of $\bar D$, apply Proposition~\ref{prop:lift} with $U=U'\cap\Half$.

(b) Let $D=B(\varsigma_c,\rho)$. The conditions $\|D^2\chi\|<2\mu_K$ and $\beta>0$ are open and hold on the compact set $\bar D\subset\Half$, so they hold on $\bar D'$, where $D'=B(\varsigma_c,\rho')$ for some $\rho'>\rho$ with $\bar D'\subset\Half$; in particular $\bar D'\subset E$. Let $M=\max_{\bar D'}\|D^2\chi\|<2\mu_K$. Since $\bar D'$ is convex, $|\nabla\chi(\varsigma)-\nabla\chi(\varsigma')|\le M|\varsigma-\varsigma'|$ on $\bar D'$, so
\[
|\Lambda_\pm(\varsigma)-\Lambda_\pm(\varsigma')|\ge|K(\varsigma-\varsigma')|-\tfrac12M|\varsigma-\varsigma'|\ge\big(\mu_K-\tfrac12M\big)|\varsigma-\varsigma'| ,
\]
and $\Lambda_\pm$ is injective on $\bar D'$. For $t\in[0,1]$ and $\xi\ne0$, likewise $|(K\pm\frac t2D^2\chi)\xi|\ge(\mu_K-\frac12M)|\xi|>0$ on $\bar D'$, so $\det(K\pm\frac t2D^2\chi)\ne0$. The eigenvalues of the real, skew-symmetric, invertible matrix $K$ are nonzero, purely imaginary and occur in conjugate pairs, so $\det K>0$. It follows by continuity in $t$ that $\det(K\pm\frac12D^2\chi)>0$ on $\bar D'$. By Proposition~\ref{prop:lift}, $\det D\varphi=\det D\psi>0$ on $\Sq^{-1}(\bar D')\supset\bar\Omega$, and $\varphi$, $\psi$ are injective on $\Sq^{-1}(D')$; by the inverse function theorem they are $C^1$ diffeomorphisms of the open set $\Sq^{-1}(D')\supset\bar\Omega$ onto open sets.

The maps $\Lambda_\pm-c_0=K\varsigma\pm\frac12\nabla\chi$ are $C^1$ on $\Half\supset\bar D$, so, after multiplication by a cut-off function as in the proof of Proposition~\ref{prop:lift}, they belong to $C^1(\bar D;\R^{n-1})$. They are injective on $\bar D$, have nonvanishing Jacobian determinant, and equal $K\varsigma$ on $\partial D$. Lemma~\ref{lem:ball} in dimension $n-1\ge2$, with $L=K$ and with the ball $D$ in place of $B_0$, gives $\Lambda_\pm(\bar D)-c_0=K(\bar D)$, that is, $\Lambda_\pm(\bar D)=\Lambda_0(\bar D)$. By Proposition~\ref{prop:lift}(b), $\varphi(\bar\Omega)=\Sq^{-1}(\Lambda_0(\bar D))=\psi(\bar\Omega)$. If $K$ is orthogonal and $\Lambda_0$ is the rotation $K$ about $\varsigma_c$, then $\Lambda_0(\bar D)=\bar D$.
\end{proof}

The bound $\|D^2\chi\|<2\mu_K$ serves only to make $\Lambda_\pm$ injective, with positive Jacobian determinant, on a neighbourhood of $\bar D$, and it may be replaced by $\det(K+\frac12D^2\chi)>0$ on $\bar D$. Indeed, $\Lambda_\pm=\Lambda_0$ on $\partial D$, so, by the properties of the Brouwer degree used in Remark~\ref{rem:MA}, $\dg(\Lambda_\pm,D,y)=\dg(\Lambda_0,D,y)$ for $y\notin\Lambda_0(\partial D)$, which is $1$ for $y\in\Lambda_0(D)$ and $0$ for $y\notin\Lambda_0(\bar D)$. As all points of $D$ are regular, every $y\notin\Lambda_0(\partial D)$ has exactly $\dg(\Lambda_\pm,D,y)$ preimages in $D$. No $y\in\Lambda_0(\partial D)$ has a preimage in $D$, since $\Lambda_\pm(D)$ is open and every neighbourhood of a point of the boundary $\Lambda_0(\partial D)$ of the ellipsoid $\Lambda_0(D)$ meets $\R^{n-1}\setminus\Lambda_0(\bar D)$. Hence $\Lambda_\pm$ maps $\bar D$ bijectively onto $\Lambda_0(\bar D)$, and injectivity on a neighbourhood of $\bar D$ follows by compactness, since $\Lambda_\pm$ is a local diffeomorphism there.

\begin{example}[A solid torus]\label{ex:torus}
Let $n=3$, so that $z=x_3$ and $s=\frac12r^2$. Let $K=J$, $\varsigma_c=(2,0)$, $\Lambda_0(\varsigma)=\varsigma_c+J(\varsigma-\varsigma_c)=(2-z,\,s-2)$, and
\[
D=\{(s-2)^2+z^2<1\},\qquad q=1-(s-2)^2-z^2,\qquad \chi=\tfrac1{10}\,q^2 .
\]
Then $\Omega=\{x\in\R^3:(\frac12(x_1^2+x_2^2)-2)^2+x_3^2<1\}$ is a solid torus, on which $2<r^2<6$. Here $\chi_s=-\frac25q\,(s-2)$, $\chi_z=-\frac25q\,x_3$, $\chi_r=r\chi_s$, and \eqref{eq:pair} reads
\[
\varphi,\psi=\Big(\frac1r\mp\frac15\,r\,q\,(s-2)\Big)e_r+b\,e_\theta+\Big(s-2\mp\frac15\,q\,x_3\Big)e_3,\qquad b=\Big(4-2x_3-\frac1{r^2}-\frac1{25}\,r^2q^2(s-2)^2\Big)^{1/2},
\]
with the upper sign for $\varphi$; in Cartesian coordinates $e_r=(x_1,x_2,0)/r$ and $e_\theta=(-x_2,x_1,0)/r$. With $t=|\varsigma-\varsigma_c|$, the Hessian $D^2\chi=\frac1{10}\big(8(\varsigma-\varsigma_c)\otimes(\varsigma-\varsigma_c)-4qI\big)$ has eigenvalues $\frac1{10}(12t^2-4)$ and $-\frac25(1-t^2)$, so $\|D^2\chi\|\le\frac45<2=2\mu_J$ on $\bar D$, and $\det D^2\chi=\frac4{25}(1-3t^2)(1-t^2)$. On $\bar D$ we have $|\chi_s|\le\frac25\max_{0\le t\le1}t(1-t^2)=\frac4{15\sqrt3}<0.16$, $1\le s\le3$ and $z\le1$, so $2\Lambda_{0,s}-\frac1{2s}-\frac s2\chi_s^2\ge2-\frac12-\frac32(0.16)^2>0$. As $\det(J+\frac12S)=1+\frac14\det S$ for symmetric $S\in\R^{2\times2}$ (Lemma~\ref{lem:2d}(2)), Proposition~\ref{prop:liftrefl} shows that $\varphi\ne\psi$ are real-analytic in a neighbourhood of $\bar\Omega$, satisfy \eqref{eq:data}, are diffeomorphisms of a neighbourhood of $\bar\Omega$ onto open sets, map $\bar\Omega$ onto itself, and
\[
\det D\varphi=\det D\psi=1+\tfrac1{25}(1-3t^2)(1-t^2)\in\big[\tfrac{74}{75},\tfrac{26}{25}\big],\qquad t^2=\big(\tfrac12r^2-2\big)^2+x_3^2 .
\]
On $\partial\Omega$, where $q=0$, $\varphi=\psi=r^{-1}e_r+(4-2x_3-r^{-2})^{1/2}e_\theta+(\frac12r^2-2)e_3$.
\end{example}

\begin{proof}[Proof of Theorem~\ref{thm:nonuniq}(c)]
Let $K=\operatorname{diag}(J,\dots,J)\in\R^{(n-1)\times(n-1)}$, which is orthogonal and skew-symmetric, $\varsigma_c=(2,0,\dots,0)\in\Half$, $\Lambda_0(\varsigma)=\varsigma_c+K(\varsigma-\varsigma_c)$, $D=B(\varsigma_c,1)$, $q=1-|\varsigma-\varsigma_c|^2$ and $\chi=\frac1{10}q^2$, so that $\Sq^{-1}(D)$ is the set $\Omega$ of Theorem~\ref{thm:nonuniq}(c). For $n=3$ this is Example~\ref{ex:torus}. In general, the Hessian $D^2\chi$ is given by the same formula, with the eigenvalues $\frac1{10}(12t^2-4)$ and $-\frac25(1-t^2)$, $t=|\varsigma-\varsigma_c|$, so $\|D^2\chi\|\le\frac45<2=2\mu_K$. On $\bar D$ we have $\Lambda_{0,s}=2-z_1\ge1$, $1\le s\le3$ and $|\chi_s|\le\frac25\,t(1-t^2)<0.16$, so the bound on $2\Lambda_{0,s}-\frac1{2s}-\frac s2\chi_s^2$ in Example~\ref{ex:torus} holds. By Proposition~\ref{prop:liftrefl}, the maps \eqref{eq:pair} are distinct, real-analytic in a neighbourhood of $\bar\Omega$, satisfy \eqref{eq:data}, and are diffeomorphisms of $\bar\Omega$ onto itself with positive Jacobian determinant. Finally, $\bar\Omega=\Sq^{-1}(\bar D)$ is homeomorphic to $S^1\times\bar D$, that is, to $S^1\times\bar B^{n-1}$.
\end{proof}

\begin{proof}[Proof of Theorem~\ref{thm:nonuniq}(b) for odd $n$]
Let $n\ge3$ be odd, so that $n-1$ is even. By Theorem~\ref{thm:nonuniq}(b) in dimension $n-1$, there are distinct $C^\infty$ diffeomorphisms $\varphi_0,\psi_0$ of the closed unit ball $\bar B^{n-1}\subset\R^{n-1}$ onto itself, equal to the identity on $\{\frac34\le|w|\le1\}$, with $\det D\varphi_0=\det D\psi_0=1$ and $\curl\varphi_0=\curl\psi_0$. Extended by the identity, they are $C^\infty$ diffeomorphisms of $\R^{n-1}$ that equal the identity outside $B(0,\frac34)$. The difference $\varphi_0-\psi_0$ is a curl-free $C^\infty$ field on $\R^{n-1}$, so $\varphi_0-\psi_0=\nabla\chi_0$ with $\chi_0\in C^\infty(\R^{n-1})$; as $\nabla\chi_0=0$ on the connected set $\R^{n-1}\setminus B(0,\frac34)$, we may take $\chi_0=0$ there. Since $\varphi_0$ and $\psi_0$ map $\bar B^{n-1}$ into itself, $|\nabla\chi_0|\le2$.

Let $\rho=\frac14$, $\varsigma_c=(2,0)\in\Half$ (that is, $s=2$, $z=0$), $D=B(\varsigma_c,\rho)$, and
\[
\Lambda_+(\varsigma)=\varsigma_c+\rho\,\varphi_0\Big(\frac{\varsigma-\varsigma_c}\rho\Big),\qquad \Lambda_-(\varsigma)=\varsigma_c+\rho\,\psi_0\Big(\frac{\varsigma-\varsigma_c}\rho\Big),\qquad \chi(\varsigma)=\rho^2\chi_0\Big(\frac{\varsigma-\varsigma_c}\rho\Big).
\]
These are $C^\infty$ on $\R^{n-1}$; $\Lambda_\pm$ are diffeomorphisms of $\R^{n-1}$ with Jacobian determinant $1$ that map $\bar D$ onto itself and equal the identity outside $B(\varsigma_c,\frac34\rho)$; $\Lambda_+-\Lambda_-=\nabla\chi$, $\chi=0$ outside $B(\varsigma_c,\frac34\rho)$, $\nabla\chi\not\equiv0$, and $|\nabla\chi|\le2\rho=\frac12$. On $\bar D$ we have $s\in[\frac74,\frac94]$ and, since $\Lambda_\pm(\bar D)=\bar D$, also $\bar\Lambda_s\in[\frac74,\frac94]$; hence $\beta\ge\frac72-\frac27-\frac12\cdot\frac94\cdot\frac14>0$ on $\bar D$. On $\{s>\frac12\}\setminus\bar D$ we have $\Lambda_\pm=\Id$ and $\chi=0$, so $\beta=2s-\frac1{2s}>0$. Thus \eqref{eq:lowdata} and \eqref{eq:beta} hold with $U=\{s>\frac12\}$, and $E\supset\{s>\frac12\}$. Proposition~\ref{prop:lift} gives $C^\infty$ maps $\varphi_1,\psi_1$ on $\Sq^{-1}(\{s>\frac12\})=\{r>1\}$ with $\Sq\circ\varphi_1=\Lambda_+\circ\Sq$, $\Sq\circ\psi_1=\Lambda_-\circ\Sq$, $\det D\varphi_1=\det D\Lambda_+=1$, $\det D\psi_1=\det D\Lambda_-=1$ and $\varphi_1-\psi_1=\nabla(\chi\circ\Sq)$.

Outside $\Sq^{-1}(\bar B(\varsigma_c,\frac34\rho))$ we have $\Lambda_\pm=\Id$ and $\chi=0$, so $\varphi_1=\psi_1=F_1$ with
\[
F_1=\frac1r\,e_r+\Big(r^2-\frac1{r^2}\Big)^{1/2}e_\theta+\hat z ,
\]
which maps the point with cylindrical coordinates $(r,\theta,z)$, $r>1$, to the point with cylindrical coordinates $(r,\theta+\gamma(r),z)$, where $\gamma(r)=\arccos(r^{-2})$, because $r^{-1}+i(r^2-r^{-2})^{1/2}=r\,e^{i\gamma(r)}$. Let $\zeta\in C_c^\infty(B(\varsigma_c,1))$ equal $1$ on $B(\varsigma_c,\frac12)$, extended by $0$ to $\Half$; note that $B(\varsigma_c,1)\subset\{s>1\}$. Let $\Phi$ map the point with cylindrical coordinates $(r,\theta,z)$, $r>1$, to the point with cylindrical coordinates $(r,\theta+\zeta(\Sq)\gamma(r),z)$, and let $\Phi(x)=x$ if $r\le1$. Then $\Phi$ is the identity outside the compact set $\Sq^{-1}(\supp\zeta)\subset\{r>\sqrt2\}$, so $\Phi\in C^\infty(\R^n;\R^n)$. It is a bijection with $\Sq\circ\Phi=\Sq$ on $\{r>0\}$, its inverse being the rotation by $-\zeta(\Sq)\gamma(r)$, and $\det D\Phi=1$ by Lemma~\ref{lem:eq}(a), with $f+ig=re^{i\zeta\gamma}$, $v=z$ and $\Lambda=\Id$. So $\Phi$ is a volume-preserving $C^\infty$ diffeomorphism of $\R^n$, and $\Phi=F_1$ on $\Sq^{-1}(B(\varsigma_c,\frac12))$.

Let $\mathcal V=\Sq^{-1}(B(\varsigma_c,\frac12))$ and $\mathcal W=\R^n\setminus\Sq^{-1}(\bar B(\varsigma_c,\frac34\rho))$. On $\mathcal V\cap\mathcal W$, $\varphi_1=\psi_1=F_1=\Phi$, so
\[
\tilde\varphi=\begin{cases}\varphi_1&\text{on }\mathcal V,\\ \Phi&\text{on }\mathcal W,\end{cases}\qquad
\tilde\psi=\begin{cases}\psi_1&\text{on }\mathcal V,\\ \Phi&\text{on }\mathcal W\end{cases}
\]
are $C^\infty$ on $\mathcal V\cup\mathcal W=\R^n$. Let $\mathcal G=\Sq^{-1}(\bar D)\subset\mathcal V$. By Proposition~\ref{prop:lift}(b), $\tilde\varphi=\varphi_1$ maps $\mathcal G$ injectively onto $\Sq^{-1}(\Lambda_+(\bar D))=\mathcal G$, and $\tilde\varphi=\Phi$ maps $\R^n\setminus\mathcal G\subset\mathcal W$ bijectively onto $\R^n\setminus\mathcal G$, because $\Phi$ is a bijection with $\Sq\circ\Phi=\Sq$. So $\tilde\varphi$ is a bijection of $\R^n$; its Jacobian determinant equals $1$ on $\mathcal V$ and on $\mathcal W$. Hence $\tilde\varphi$, and likewise $\tilde\psi$, is a volume-preserving $C^\infty$ diffeomorphism of $\R^n$. Both are the identity outside $\Sq^{-1}(\bar B(\varsigma_c,1))$, on which $|x|^2=2s+|z|^2\le6+1$; so they are the identity on $\{|x|\ge3\}$. Moreover $\tilde\varphi-\tilde\psi=\nabla(\chi\circ\Sq)$ on $\R^n$, with $\chi\circ\Sq$ extended by $0$ to a function in $C_c^\infty(\R^n)$; so $\curl\tilde\varphi=\curl\tilde\psi$, and $\tilde\varphi\ne\tilde\psi$.

The maps $\varphi(x)=\frac14\tilde\varphi(4x)$ and $\psi(x)=\frac14\tilde\psi(4x)$ are $C^\infty$ diffeomorphisms of $\R^n$ equal to the identity on $\{|x|\ge\frac34\}$, hence of $\bar B$ onto itself, and $D\varphi(x)=D\tilde\varphi(4x)$, $D\psi(x)=D\tilde\psi(4x)$. They have all the properties stated in Theorem~\ref{thm:nonuniq}(b).
\end{proof}

\begin{remark}[On the lifted pairs]\label{rem:lifted}
(1) \emph{Curl.} The pairs of Proposition~\ref{prop:liftrefl} are never curl free, so they do not bear on the question whether the sign condition in Theorem~\ref{thm:id} can be dropped for odd $n$ (Section~\ref{sec:open}). Indeed, for $F$ as in Lemma~\ref{lem:eq} and $N$ as in its proof, the matrix $N-N^\top$ of $\curl F$ in the frame $(e_r,e_\theta,e_3,\dots,e_n)$ has the entries $-r^{-1}\partial_r(rg)$ at $(e_r,e_\theta)$, $g_{z_k}$ at $(e_\theta,e_{k+2})$, $f_{z_k}-r\,\partial_sv_k$ at $(e_r,e_{k+2})$ and $\partial_{z_k}v_j-\partial_{z_j}v_k$ at $(e_{j+2},e_{k+2})$. For $\varphi$ in \eqref{eq:pair}, with $f=r^{-1}+\frac12r\chi_s$ and $v=\Lambda_{0,z}+\frac12\nabla_z\chi$, the last two entries are $-rK_{z_ks}$ and $2K_{z_jz_k}$, where the rows and columns of $K$ are indexed by $s,z_1,\dots,z_{n-2}$. So $\curl\varphi$ has no zero in $\Omega$ unless $K=0$. If $K=0$ and $\curl\varphi=0$, then $rb$ is constant on the connected set $\Omega$, and on $\partial\Omega$, where $\chi_r=0$, the function $r^2=(1+(rb)^2)/(2\Lambda_{0,s})$ would be constant, because $\Lambda_{0,s}$ is. This is impossible, as $s=\frac12r^2$ is not constant on the boundary of the bounded set $D$.

(2) \emph{Closeness to a linear map.} For the pair of Example~\ref{ex:torus}, neither the Jacobian matrices of the maps nor that of their midpoint $m=\frac12(\varphi+\psi)$ is uniformly close to a fixed matrix, so Theorem~\ref{thm:degP} and Corollaries~\ref{cor:quarter} and~\ref{cor:midR} do not apply to it. Indeed, let $R_\alpha$ be the rotation by the angle $\alpha$ about the $x_3$-axis. The maps \eqref{eq:pair} are equivariant, $\varphi(R_\alpha x)=R_\alpha\varphi(x)$, so $D\varphi(R_\alpha x)=R_\alpha D\varphi(x)R_\alpha^\top$, and likewise for $\psi$ and $m$. At $x_0=(\sqrt6,0,0)\in\partial\Omega$, where $e_r=e_1$, $e_\theta=e_2$ and $\nu=e_1$, the $(3,1)$ entry of $Dm(x_0)$ is $\partial_r(\frac12r^2-2)=\sqrt6$, and so is that of $D\varphi(x_0)$, because $D(\varphi-\psi)(x_0)$ is a multiple of $\nu\otimes\nu$ (Lemma~\ref{lem:bdry}(b)). With $\alpha=\pi$, so that $R_\pi x_0=-x_0$, the matrices $D\varphi(x_0)-D\varphi(-x_0)$ and $Dm(x_0)-Dm(-x_0)$ have the $(3,1)$ entry $2\sqrt6$. So if $\|D\varphi-P\|\le\varepsilon$ or $\|Dm-P\|\le\varepsilon$ on $\bar\Omega$ for some $P$, then $\varepsilon\ge\sqrt6$, whereas these results need $\varepsilon\le1$. More generally, let $\varphi,\psi$ be a pair with the same data on a set invariant under all $R_\alpha$, with both maps equivariant under them and with Jacobian matrices within $\varepsilon$ of an invertible $P\in\R^{3\times3}$ with $\det\sym P=0$ (the setting of open problem~\ref{op:deg} in Section~\ref{sec:open}). Then $P$ is within $2\varepsilon$ of every $R_\alpha^\top PR_\alpha$, hence of their average over $\alpha$, which commutes with all $R_\alpha$ and so has the form $\operatorname{diag}(aI+bJ,d)$. If this holds for arbitrarily small $\varepsilon$, then $P=\operatorname{diag}(aI+bJ,d)$, and $\det\sym P=a^2d=0$ with $\det P=(a^2+b^2)d\ne0$ forces $a=0$, so $P=\operatorname{diag}(bJ,d)$ with $b,d\ne0$. The substitutions $\varphi\mapsto L\varphi(L^\top x)$ with $L=\operatorname{diag}(\lambda,\pm\lambda,\mu)$, $\lambda,\mu>0$, and $\varphi\mapsto-\varphi$ map pairs with the same data on $\Omega$ to pairs with the same data on $L^{-\top}\Omega$ and on $\Omega$, and they change the Jacobian matrices $D\varphi$ to $L\,D\varphi\,L^\top$ and $-D\varphi$. Combining them takes every such $P$ to the quarter turn $R=\operatorname{diag}(J,1)$ of Section~\ref{sec:quarter}. So lifted pairs can bear on open problem~\ref{op:deg} only near the matrices $\operatorname{diag}(bJ,d)$, which these substitutions reduce to the quarter turn. We have not examined whether lifted pairs can be uniformly close to one of these matrices.

(3) \emph{The midpoint.} By \eqref{eq:lift}, the pairs of Proposition~\ref{prop:lift}, among them those of Proposition~\ref{prop:liftrefl}, have the midpoint $m=\frac12(\varphi+\psi)=r^{-1}e_r+b\,e_\theta+\widehat{\bar\Lambda_z}$. The $e_r$-component of its horizontal part is $r^{-1}$, whereas that of $\lambda Jx'+c$ is $c\cdot e_r$, which does not depend on $r$; so on no open set is the horizontal part of $m$ of the form $\lambda Jx'+c$. The same holds for the odd-dimensional pairs of Theorem~\ref{thm:nonuniq}(b). Near the set where the two maps differ, their midpoint is $x\mapsto\frac14m(4x)$ for such an $m$, with the $e_r$-component $(16r)^{-1}$. So none of these pairs is of the form treated in Proposition~\ref{prop:quarter} and excluded in Remark~\ref{rem:quarter}(2).
\end{remark}
\section{Real-analytic maps}\label{sec:analytic}

We use Holmgren's uniqueness theorem in the following form, stated in \cite[Thm.~1.6]{LL23} as the Holmgren--John theorem; for its proof \cite{LL23} refers to \cite[Thm.~5.3.1]{Hor63}. Let $\mathcal O\subset\R^n$ be open, and let $\mathcal L=\sum_{|\alpha|\le m}a_\alpha\partial^\alpha$ be a linear differential operator of order $m$ whose coefficients are real-analytic in $\mathcal O$. Let $x_0\in\mathcal O$, and let $\Psi\in C^1(\mathcal O)$ be real-valued with $\Psi(x_0)=0$ and $\sum_{|\alpha|=m}a_\alpha(x_0)\,\nabla\Psi(x_0)^\alpha\ne0$. Up to a constant factor, this sum is the principal symbol of $\mathcal L$ at $(x_0,\nabla\Psi(x_0))$, so the condition says that the hypersurface $\{\Psi=0\}$ is non-characteristic at $x_0$. Then every $u\in\mathcal D'(\mathcal O)$ with $\mathcal Lu=0$ in $\mathcal O$ and $u=0$ in $\{x\in\mathcal O:\Psi(x)>0\}$ vanishes in a neighbourhood of $x_0$.

\begin{proof}[Proof of Theorem~\ref{thm:analytic}]
Let $U$ be an open set containing $\bar\Omega$ on which $\varphi$ and $\psi$ are real-analytic, define $A$ on $U$ by \eqref{eq:A}, and let $G=\sym A$. Since $A$ is a polynomial in the entries of $D\varphi$ and $D\psi$, the matrix $G$ is real-analytic in $U$. Let $h$ be the extension of $\varphi-\psi$ by zero to $\R^n$, and regard $\tau$ as a $C^1$ function on $\R^n$.

\emph{Step 1: the extended equation.} By Lemmas~\ref{lem:ext} and~\ref{lem:reduction}, $h$ is Lipschitz, $Dh=(D\varphi-D\psi)\mathbf 1_\Omega$ almost everywhere, and $h=\nabla\chi$ for some $\chi\in C^1(\R^n)$. In $\Omega$, $Dh$ is symmetric and $G:Dh=A:Dh=\det D\varphi-\det D\psi=0$ by Lemma~\ref{lem:jacobi}. Since the distributional derivatives of the Lipschitz field $h$ are its almost-everywhere derivatives (Section~\ref{sec:prelim}), the second distributional derivatives of $\chi$ are the bounded functions $\partial_jh_i$. The operator $\mathcal L=\sum_{i,j}G_{ij}\partial_i\partial_j$, whose coefficients are real-analytic in $U$, therefore satisfies $\mathcal L\chi=G:Dh=0$ in $\mathcal D'(U)$. The hypersurface $\{\tau=\tau(x_0)\}$ is non-characteristic for $\mathcal L$ at a point $x_0$ if and only if $\nabla\tau(x_0)\cdot G(x_0)\nabla\tau(x_0)\ne0$.

\emph{Step 2: the sweep.} Let $I$ be the set of $s\in\R$ such that $h=0$ on $\bar\Omega\cap\{\tau>s\}$, and let $s_*=\inf I\in[-\infty,\max_{\bar\Omega}\tau]$. If $s\in I$ and $s'>s$, then $s'\in I$; and if $s_*>-\infty$, then $s_*\in I$, because $\bar\Omega\cap\{\tau>s_*\}$ is the union of the sets $\bar\Omega\cap\{\tau>s\}$ with $s>s_*$. If $s_*<\min_{\bar\Omega}\tau$, then $h=0$ on $\bar\Omega$ and we are done. Suppose that $s_*\ge\min_{\bar\Omega}\tau$, and let $Z=\bar\Omega\cap\{\tau=s_*\}$, a compact set.

Let $x_0\in Z$. Since $\nabla\tau(x_0)\cdot G(x_0)\nabla\tau(x_0)\ne0$, in particular $\nabla\tau(x_0)\ne0$, and by the inverse function theorem $\tau-s_*$ is the last coordinate of a $C^1$ coordinate system near $x_0$. Hence $x_0$ has an open neighbourhood $N_0\subset U$ such that $N_0\cap\{\tau>s_*\}$ is connected. On $N_0\cap\{\tau>s_*\}$ we have $h=0$: in $\bar\Omega$ because $s_*\in I$, and outside $\bar\Omega$ by definition. So $\chi$ is constant on this connected open set, equal to $k$, say, and $u=\chi-k$ satisfies $\mathcal Lu=0$ in $\mathcal D'(N_0)$ and $u=0$ in $\{x\in N_0:\tau(x)-s_*>0\}$. By Holmgren's theorem, applied with $\mathcal O=N_0$ and $\Psi=\tau-s_*$, the function $u$ vanishes in a neighbourhood $N_{x_0}$ of $x_0$, and so does $h=\nabla u$.

Finitely many of the sets $N_{x_0}$, $x_0\in Z$, cover $Z$; their union $N$ is open, and $h=0$ on $N$. There is $\eta>0$ with $\bar\Omega\cap\{s_*-\eta<\tau\le s_*\}\subset N$, since otherwise there would be points $x_j\in\bar\Omega\setminus N$ with $s_*-1/j<\tau(x_j)\le s_*$, and a limit point of these would lie both in the closed set $\bar\Omega\setminus N$ and in $Z\subset N$. (If $Z$ is empty, the same argument applies with $N=\emptyset$.) Hence $s_*-\eta\in I$, contradicting the definition of $s_*$. So $s_*<\min_{\bar\Omega}\tau$, and $\varphi\equiv\psi$.
\end{proof}

\begin{remark}[On Theorem~\ref{thm:analytic}]\label{rem:analytic}
(1) Neither the connectedness of $\Omega$ nor any regularity of $\partial\Omega$ is used. The boundary condition $\varphi=\psi$ on $\partial\Omega$ enters only through Step~1, which shows that the extension of $h$ by zero solves the equation in a neighbourhood of $\bar\Omega$. For the Dirichlet problem, where only the values of the potential on $\partial\Omega$ are prescribed, uniqueness can fail even for the wave equation in the plane: $y(x,t)=\sin x\sin t$ solves $y_{xx}=y_{tt}$ in $(0,\pi)^2$ and vanishes on the boundary. More precisely, on a rectangle with sides parallel to the axes, the homogeneous Dirichlet problem has only the zero solution among functions of class $C^1$ on the closed rectangle with $y_{xx}$ and $y_{tt}$ Lebesgue summable if and only if the ratio of the side lengths is irrational \cite[Thm.~1]{BD}. %

(2) For the pairs $\varphi,\psi=Kx\mp\nabla u$ of Theorem~\ref{thm:nonuniq}(a), where $n$ is even, $K$ is skew-symmetric and $u\in C^2(\bar\Omega)$, the matrix $\sym A$ vanishes identically. Indeed $M_t=K+(1-2t)D^2u$, and for symmetric $S$ one has $\cof(K+S)^\top=\cof(S-K)=-\cof(K-S)$, because $\cof$ is homogeneous of the odd degree $n-1$. Hence $s\mapsto\sym\cof(K+sD^2u)$ is odd, and $\sym A=\frac12\int_{-1}^1\sym\cof(K+sD^2u)\,ds=0$. For these pairs every hypersurface is characteristic, in accordance with Theorem~\ref{thm:analytic}. %

(3) \emph{Partial sweeps, and the plane.} The proof shows more: if $\nabla\tau\cdot G\nabla\tau\ne0$ on $\bar\Omega\cap\{\tau>c\}$ for some $c\in\R$, then $\varphi=\psi$ on $\bar\Omega\cap\{\tau>c\}$, because the sweep can stop only at a level $s_*\le c$. It uses the real-analyticity of $\varphi$ and $\psi$ only through that of $G$ in $U$, and Step~1 needs only $\varphi,\psi\in C^1(\bar\Omega;\R^n)$. For $n=2$ the matrix $\sym A=\cof\sym Dm$ depends only on the midpoint $m=\frac12(\varphi+\psi)$ (Lemmas~\ref{lem:jacobi} and~\ref{lem:2d}(1)). Hence Theorem~\ref{thm:analytic} and its version with $\{\tau>c\}$ hold for $\varphi,\psi\in C^1(\bar\Omega;\R^2)$ whose midpoint is real-analytic in a neighbourhood of $\bar\Omega$. For example, let $q=x_1^3-3x_1x_2^2$ and $m=Jx+\nabla q$. Then $\sym A=\cof D^2q=-D^2q$ and $e_1\cdot\sym A\,e_1=-6x_1$. Sweeps with $\tau=x_1$ and with $\tau=-x_1$, both with $c=0$, show that two maps in $C^1(\bar\Omega;\R^2)$ with the same data and the midpoint $m$ coincide on $\bar\Omega\setminus\{x_1=0\}$, hence on $\bar\Omega$, for every bounded open set $\Omega$. On an annulus centred at $0$ there is no $\tau$ as in Proposition~\ref{prop:sum}(b) for this midpoint. Indeed, the null directions of $\Pi=2D^2q$ turn by $-\pi$ along every circle centred at $0$, so a continuous vector field $\nabla\tau^\perp$ that avoids them would turn by $-\pi$ as well, which is impossible on a closed curve. So uniqueness can hold where no such $\tau$ exists, and, by Example~\ref{ex:annulus}, it can fail there.
\end{remark}

\begin{lemma}[Vanishing symmetric cofactor]\label{lem:symcof0}
Let $P\in\R^{n\times n}$. Then $\sym\cof P=0$ if and only if either $\operatorname{rank}P\le n-2$, or $P$ is invertible and skew-symmetric; the latter is possible only for even $n$.
\end{lemma}

\begin{proof}
If $\operatorname{rank}P\le n-2$, all minors of order $n-1$ vanish, and $\cof P=0$. If $P$ is invertible and skew-symmetric, then $\cof P=(\det P)P^{-\top}=-(\det P)P^{-1}$ is skew-symmetric, and $\det P=\det P^\top=(-1)^n\det P$ forces $n$ to be even. Conversely, suppose that $\cof P$ is skew-symmetric. If $\operatorname{rank}P=n-1$, then $P(\cof P)^\top=(\det P)I=0$, so the columns of $(\cof P)^\top$ lie in the one-dimensional kernel of $P$. Thus $\cof P$, which is nonzero, has rank one; but skew-symmetric matrices have even rank. If $P$ is invertible, then $P^{-\top}=(\det P)^{-1}\cof P$ is skew-symmetric, hence so are $P^{-1}$ and $P$.
\end{proof}

\begin{proof}[Proof of Corollary~\ref{cor:analytic}]
(a) Let $G_0=\sym\cof P$, and let $\nu$ be a unit eigenvector of $G_0$ whose eigenvalue $\sigma\rho$, with $\sigma\in\{1,-1\}$, has modulus $\rho=\|G_0\|$. Let $\varepsilon_1=(\|P\|+\varepsilon)^{n-1}-\|P\|^{n-1}$; then $\varepsilon_1<\rho$ because $\varepsilon<\varepsilon'_P$. For $x\in\bar\Omega$, each $M_t(x)$ is within $\varepsilon$ of $P$, so $\|\cof M_t(x)-\cof P\|\le\varepsilon_1$ by Lemma~\ref{lem:cofbound}, and integration in $t$ gives $\|\sym A(x)-G_0\|\le\varepsilon_1$. Hence $\sigma\,\nu\cdot\sym A(x)\nu\ge\rho-\varepsilon_1>0$, and Theorem~\ref{thm:analytic} applies with $\tau(x)=\nu\cdot x$.

(b) The first statement is Lemma~\ref{lem:symcof0}. Let $n$ be even and $P$ skew-symmetric, let $u(x)=(1-|x|^2)^2$, and for $c\ne0$ let $\varphi_c(x)=Px-c\nabla u(x)$ and $\psi_c(x)=Px+c\nabla u(x)$. Since $u$ is nonconstant and $\nabla u(x)=-4(1-|x|^2)x$ vanishes on $\partial B$, Theorem~\ref{thm:nonuniq}(a) shows that $\varphi_c$ and $\psi_c$ are distinct and satisfy \eqref{eq:data} on $B$. They are polynomial maps, and $\|D\varphi_c-P\|=\|D\psi_c-P\|=|c|\,\|D^2u\|\le8|c|$ on $\bar B$, because $D^2u=-4(1-|x|^2)I+8x\otimes x$ has the eigenvalues $-4(1-|x|^2)$ and $12|x|^2-4$; take $|c|\le\varepsilon/8$. If moreover $P$ is invertible and $8|c|<\|P^{-1}\|^{-1}$, then $|\varphi_c(x)-\varphi_c(y)|\ge(\|P^{-1}\|^{-1}-8|c|)|x-y|$ for $x,y\in\bar B$, so $\varphi_c$ is injective on $\bar B$ and $D\varphi_c$ is invertible there. Since $\varphi_c(x)=Px$ on $\partial B$, Lemma~\ref{lem:ball} with $L=P$ gives $\varphi_c(\bar B)=P(\bar B)$, and $\varphi_c$ is a diffeomorphism of $\bar B$ onto $P(\bar B)$. The same argument applies to $\psi_c$.

Now let $\operatorname{rank}P\le n-2$, let $\eta_1,\eta_2\in\ker P^\top$ be orthonormal, $M=\eta_2\otimes\eta_2$, $\chi(x)=(1-|x|^2)^2$, and for $c>0$ let $\varphi_c(x)=Px+cM\nabla\chi(x)$ and $\psi_c(x)=Px+c(M-I)\nabla\chi(x)$. Then $\varphi_c-\psi_c=c\nabla\chi$ vanishes on $\partial B$, is not identically zero and has a symmetric Jacobian matrix. Since $\eta_1^\top P=\eta_2^\top P=0$, we have $\eta_1^\top D\varphi_c=c\,(\eta_1\cdot\eta_2)\,\eta_2^\top D^2\chi=0$ and $\eta_2^\top D\psi_c=c\,(\eta_2^\top-\eta_2^\top)D^2\chi=0$, so $\det D\varphi_c=\det D\psi_c=0$. Thus $\varphi_c$ and $\psi_c$ are distinct polynomial maps satisfying \eqref{eq:data} on $B$. Since $\|M\|=\|M-I\|=1$ and $\|D^2\chi\|\le8$ on $\bar B$, their Jacobian matrices are within $8c$ of $P$; take $c\le\varepsilon/8$. The same construction works on every bounded open set $\Omega$, with any $\chi\in C^2(\bar\Omega)$ such that $\nabla\chi=0$ on $\partial\Omega$ and $\nabla\chi\not\equiv0$.
\end{proof}

\subsection{The boundary values}\label{subsec:bv}

We write $[a_1,\dots,a_n]$ for the matrix with columns $a_1,\dots,a_n\in\R^n$. For a unit vector $\nu\in\R^n$, an orthonormal basis $\tau_1,\dots,\tau_{n-1}$ of $\nu^\perp$ is \emph{adapted} if $\det[\tau_1,\dots,\tau_{n-1},\nu]=1$; then
\begin{equation}\label{eq:frame}
\det[\tau_1,\dots,\tau_{n-1},w]=w\cdot\nu\qquad\text{for every }w\in\R^n,
\end{equation}
by multilinearity in the last column.

\begin{lemma}[The coefficient matrix on the boundary]\label{lem:bdryA}
Let $\nu\in\R^n$ be a unit vector and $\tau_1,\dots,\tau_{n-1}$ an adapted basis of $\nu^\perp$.
\begin{enumerate}
\item[(a)] For every $M\in\R^{n\times n}$, every $v\in\R^n$ and every $t\in\R$,
\[
v\cdot(\cof M)\nu=\det[M\tau_1,\dots,M\tau_{n-1},v],\qquad \cof(M+t\,\nu\otimes\nu)\,\nu=(\cof M)\nu .
\]
In particular $(\cof M)\nu\ne0$ if and only if $M\tau_1,\dots,M\tau_{n-1}$ are linearly independent.
\end{enumerate}
Now let $\Omega\subset\R^n$ be a bounded open set, let $\varphi,\psi\in C^1(\bar\Omega;\R^n)$ satisfy \eqref{eq:data}, with common boundary value $g=\varphi|_{\partial\Omega}=\psi|_{\partial\Omega}$, and let $x_0\in\partial\Omega$ be a regular point with outward unit normal $\nu$.
\begin{enumerate}
\item[(b)] $D(\varphi-\psi)(x_0)=c\,\nu\otimes\nu$ for some $c\in\R$. If $\psi_0\in C^1(\R^n;\R^n)$ equals $\psi$ on $\partial\Omega\cap U'$ for a neighbourhood $U'$ of $x_0$, then $D\psi(x_0)\tau_i=D\psi_0(x_0)\tau_i$ for $1\le i\le n-1$. So the vectors $\partial_{\tau_i}g(x_0):=D\psi(x_0)\tau_i=D\varphi(x_0)\tau_i$ depend only on $g$ near $x_0$.
\item[(c)] $A(x_0)\nu=\cof D\psi(x_0)\,\nu=\cof D\varphi(x_0)\,\nu$, and for every $v\in\R^n$
\[
v\cdot A(x_0)\nu=\det\big[\partial_{\tau_1}g(x_0),\dots,\partial_{\tau_{n-1}}g(x_0),v\big].
\]
\item[(d)] $c\,\nu\cdot\cof D\psi(x_0)\,\nu=0$.
\end{enumerate}
\end{lemma}

\begin{proof}
(a) If $M$ is invertible, then by \eqref{eq:frame}
\[
v\cdot(\cof M)\nu=\det M\,(M^{-1}v)\cdot\nu=\det M\,\det[\tau_1,\dots,\tau_{n-1},M^{-1}v]=\det[M\tau_1,\dots,M\tau_{n-1},v];
\]
both ends are polynomials in the entries of $M$, so the identity holds for every $M$. Since $(M+t\,\nu\otimes\nu)\tau_i=M\tau_i$, the right-hand side does not change when $M$ is replaced by $M+t\,\nu\otimes\nu$, which gives the second identity. The linear form $v\mapsto\det[a_1,\dots,a_{n-1},v]$ vanishes identically if and only if $a_1,\dots,a_{n-1}$ are linearly dependent.

(b) The Jacobian matrix of $h=\varphi-\psi$ is symmetric in $\Omega$, and by continuity on $\bar\Omega$. Since, moreover, $h=0$ on $\partial\Omega$, Lemma~\ref{lem:bdry}(b) gives $Dh(x_0)=c\,\nu\otimes\nu$. Lemma~\ref{lem:bdry}(b), applied to $u=\psi-\psi_0$, gives $Du(x_0)z=0$ for every $z\in\nu^\perp$. As $Dh(x_0)\tau_i=0$, also $D\varphi(x_0)\tau_i=D\psi(x_0)\tau_i$.

(c) Let $M=D\psi(x_0)$. Then $D\varphi(x_0)=M+c\,\nu\otimes\nu$ and $(1-t)D\psi(x_0)+tD\varphi(x_0)=M+tc\,\nu\otimes\nu$, so by (a) $\cof D\varphi(x_0)\nu=(\cof M)\nu$, and integration in $t$ gives $A(x_0)\nu=(\cof M)\nu$. The formula for $v\cdot A(x_0)\nu$ is (a) with $M\tau_i=\partial_{\tau_i}g(x_0)$.

(d) By continuity $\det D\varphi(x_0)=\det D\psi(x_0)$, and $\det(M+c\,\nu\otimes\nu)=\det M+c\,\nu\cdot(\cof M)\nu$, as in Remark~\ref{rem:bdrydata}.
\end{proof}

So $\nu\cdot A(x_0)\nu=\det[\partial_{\tau_1}g(x_0),\dots,\partial_{\tau_{n-1}}g(x_0),\nu]$. Whether $\partial\Omega$ is characteristic at $x_0$ for \eqref{eq:lin} therefore depends only on the boundary values, and it is non-characteristic if and only if the differential of $g$ maps $T_{x_0}\partial\Omega$ onto a hyperplane that does not contain $\nu$. For $g=\Id$ near $x_0$ this determinant is $1$. We say that $g$ is an \emph{immersion} of $\partial\Omega$ if every point of $\partial\Omega$ is regular and $\partial_{\tau_1}g(x),\dots,\partial_{\tau_{n-1}}g(x)$ are linearly independent at every $x\in\partial\Omega$, that is, $D\psi(x)$ is injective on $T_x\partial\Omega=\nu(x)^\perp$.

\begin{proof}[Proof of Theorem~\ref{thm:bv}(a)]
Let $U_0\supset\bar\Omega$ be an open set on which $\varphi$ and $\psi$ are real-analytic, define $A$ on $U_0$ by \eqref{eq:A}, and let $G=\sym A$, which is real-analytic. Let $h$ be the extension of $\varphi-\psi$ by zero, and $\chi\in C^1(\R^n)$ with $\nabla\chi=h$ (Lemma~\ref{lem:reduction}). By Step~1 of the proof of Theorem~\ref{thm:analytic}, $\mathcal L\chi=0$ in $\mathcal D'(U_0)$, where $\mathcal L=\sum_{i,j}G_{ij}\partial_i\partial_j$. Take a chart $(U,a)$ at $x_0$, shrunk so that $U\subset U_0$, with $U=B'\times(-r_0,r_0)$ and $B'=B(0,\rho_0)$. We first find $a_*\in C^1(B'')$, $B''=B(0,\rho_0/2)$, with
\[
a_*\le a\ \text{on }B'',\qquad a_*(0)=0,\qquad \nabla a_*(0)=\nabla a(0);
\]
if $a$ is of class $C^1$, take $a_*=a$. In general let $\ell(x')=\nabla a(0)\cdot x'$ and $\omega(\rho)=\max_{|x'|\le\rho}(\ell-a)_+$ for $0\le\rho<\rho_0$. Then $\omega$ is continuous and nondecreasing, and $\omega(\rho)=o(\rho)$ as $\rho\to0$, because $a$ is differentiable at $0$ and $a(0)=0$. Let $\bar\omega(0)=0$ and $\bar\omega(\rho)=(\ln2)^{-1}\int_\rho^{2\rho}\omega(t)\,t^{-1}\,dt$ for $0<\rho<\rho_0/2$. Since $\omega$ is nondecreasing, $\omega(\rho)\le\bar\omega(\rho)\le\omega(2\rho)$, and $\bar\omega'(\rho)=(\omega(2\rho)-\omega(\rho))/(\rho\ln2)\to0$ as $\rho\to0$. So $\bar\omega\in C^1([0,\rho_0/2))$ with $\bar\omega'(0)=0$, and $a_*(x')=\ell(x')-\bar\omega(|x'|)$ belongs to $C^1(B'')$, with $a_*(0)=0$, $\nabla a_*(0)=\nabla a(0)$ and $a_*\le\ell-\omega(|x'|)\le a$. Let $U''=B''\times(-r_0,r_0)$ and $\Psi(x)=a_*(x')-x_n$, a $C^1$ function on $U''$ with $\Psi(x_0)=0$ and $\nabla\Psi(x_0)=(\nabla a(0),-1)=\lambda\nu$, where $\lambda=|(\nabla a(0),-1)|>0$. By Lemma~\ref{lem:bdryA}(c),
\[
\nabla\Psi(x_0)\cdot G(x_0)\nabla\Psi(x_0)=\lambda^2\,\nu\cdot A(x_0)\nu=\lambda^2\,\nu\cdot\cof D\psi(x_0)\,\nu\ne0,
\]
so the hypersurface $\{\Psi=0\}$ is non-characteristic for $\mathcal L$ at $x_0$. The set $U''\setminus\bar\Omega=\{x_n<a(x')\}\cap U''$ is connected, since each of its vertical segments meets $B''\times(-r_0,-r_0/2)$. As $h=0$ on this set, $\chi$ equals a constant $k$ on it, and in particular on $\{x\in U'':\Psi(x)>0\}$, which it contains because $a_*\le a$. Holmgren's theorem, in the form stated at the beginning of this section, applies with $\mathcal O=U''$ to $u=\chi-k$ and shows that $u$, and hence $h=\nabla u$, vanishes in a neighbourhood of $x_0$. So $\varphi=\psi$ on a nonempty open subset of $\Omega$, and since $\varphi-\psi$ is real-analytic on the connected open set $\Omega$, $\varphi\equiv\psi$.

Finally, if $\varphi=\psi=\psi_0$ on $\partial\Omega\cap U'$, with $\psi_0\in C^1(\R^n;\R^n)$, then by Lemma~\ref{lem:bdryA}(b) and (a),
\[
\nu\cdot\cof D\psi(x_0)\,\nu=\det\big[D\psi_0(x_0)\tau_1,\dots,D\psi_0(x_0)\tau_{n-1},\nu\big]=\nu\cdot\cof D\psi_0(x_0)\,\nu ,
\]
which is nonzero if $\sym D\psi_0(x_0)$ is definite, because $\sym\cof D\psi_0(x_0)$ is then definite by Lemma~\ref{lem:matrix}.
\end{proof}

For real-analytic maps, then, the conclusion of Theorem~\ref{thm:id} holds with its hypotheses relaxed: the curls need only be equal, $\det D\varphi>0$ is not needed, $\sym D\psi_0(x_0)$ need only be definite, and $\varphi$, $\psi$ need only agree with $\psi_0$ near $x_0$. As with Theorem~\ref{thm:id}, a connected bounded open set with a regular point $x_0$ suffices. For $C^\infty$ maps the curl hypothesis cannot be weakened to $\curl\varphi=\curl\psi$, even for Jacobian determinant $1$, by Theorem~\ref{thm:nonuniq}(b). The proof of Theorem~\ref{thm:bv}(a) uses real-analyticity only in $\Omega$ and near $x_0$. It suffices that $\varphi,\psi\in C^1(\bar\Omega;\R^n)$ are real-analytic in $\Omega$ and that their restrictions to $\Omega\cap N$ extend to real-analytic maps on a neighbourhood $N$ of $x_0$, because Step~1 of the proof of Theorem~\ref{thm:analytic} applies on $N$ and Holmgren's theorem is applied in $U''\subset N$.

\begin{proof}[Proof of Theorem~\ref{thm:bv}(b)]
We may take $p=0$. First, $\Omega$ is connected and contains $0$. Otherwise some component $\Omega_1$ of $\Omega$ does not contain $0$; let $x_1$ be a point of $\bar\Omega_1$ nearest to $0$. A point of the open set $\Omega_1$ nearest to $0$ would be $0$ itself, so $x_1\in\partial\Omega_1\subset\partial\Omega$. In a chart $(U,a)$ at $x_1$, the set $\Omega\cap U=\{x_n>a(x')\}\cap U$ is connected and meets $\Omega_1$, so $\Omega\cap U\subset\Omega_1$. For small $t>0$ the point $x_1-t\nu(x_1)$ lies in $\Omega\cap U$, because $a$ is differentiable at $0$. Hence $|x_1-t\nu(x_1)|\ge|x_1|$, and differentiating at $t=0$ gives $x_1\cdot\nu(x_1)\le0$, a contradiction.

Suppose that $\varphi\not\equiv\psi$. Every point of $\partial\Omega$ is regular, so by part~(a), $\nu\cdot\cof D\psi\,\nu=0$ at every point of $\partial\Omega$. By Lemma~\ref{lem:bdryA}(a), $X=\cof D\psi\,\nu$ has no zero on $\partial\Omega$, because $g$ is an immersion. So $X$ is a continuous vector field on $\partial\Omega$ without zeros, with $X\cdot\nu=0$; let $\hat X=X/|X|$. For $x\in\partial\Omega$ let
\[
\mathcal H(x,t)=\begin{cases}(1-t)\,x+t\,\nu(x),&0\le t\le1,\\ \cos(\pi(t-1))\,\nu(x)+\sin(\pi(t-1))\,\hat X(x),&1\le t\le2,\\ -(t-2)\,x-(3-t)\,\nu(x),&2\le t\le3 .\end{cases}
\]
The map $\mathcal H$ is continuous on $\partial\Omega\times[0,3]$ and has no zeros: for $t\le1$, $\mathcal H\cdot\nu=(1-t)\,x\cdot\nu+t>0$; for $1\le t\le2$, $|\mathcal H|=1$; and for $t\ge2$, $-\mathcal H\cdot\nu>0$ likewise. Moreover $\mathcal H(x,0)=x$ and $\mathcal H(x,3)=-x$. By the Tietze extension theorem, $\mathcal H$, together with $\mathcal H(x,0)=x$ and $\mathcal H(x,3)=-x$ for $x\in\bar\Omega$, extends to a continuous map on $\bar\Omega\times[0,3]$, which has no zeros on $\partial\Omega\times[0,3]$. By the homotopy invariance (d3) of the Brouwer degree \cite[\S1]{Deimling}, $\dg(\Id,\Omega,0)=\dg(-\Id,\Omega,0)$. But $0\in\Omega$, so $\dg(\Id,\Omega,0)=1$ by the normalization (d1) there, and $\dg(-\Id,\Omega,0)=\operatorname{sign}\det(-I)=(-1)^n=-1$ by \cite[Thm.~1.1]{Deimling}. This contradiction proves $\varphi\equiv\psi$.
\end{proof}

\begin{remark}[On Theorem~\ref{thm:bv}]\label{rem:obstruction}
(1) \emph{Euler characteristic.} Suppose that $\Omega$ is connected with smooth boundary, that $\varphi,\psi$ are real-analytic in a neighbourhood of $\bar\Omega$ with \eqref{eq:data} and $\varphi\not\equiv\psi$, and that the common boundary value is an immersion on a component $\Sigma$ of $\partial\Omega$. Then, as in the proof, $\cof D\psi\,\nu$ is a continuous tangent vector field on $\Sigma$ without zeros, so the Euler characteristic of $\Sigma$ vanishes by the Poincar\'e--Hopf theorem \cite[\S6, p.~35]{Milnor}, applied to a smooth tangent field without zeros that approximates it. For $n=3$ the surface $\Sigma$ is then a torus. The proof of Theorem~\ref{thm:bv}(b) is the special case of this argument for a sphere $\Sigma$, written with the Brouwer degree only.

(2) \emph{Conditions on the data.} By Lemma~\ref{lem:bdryA}(b), the hypotheses of Theorem~\ref{thm:bv} concern only the boundary values. The hypothesis of part~(b) holds if the prescribed Jacobian determinant has no zero on $\partial\Omega$ (since $\det D\varphi=\det D\psi$ on $\bar\Omega$ by continuity), but it is weaker and allows $\det D\psi(x)=0$ at boundary points $x$ with $\ker D\psi(x)\cap T_x\partial\Omega=\{0\}$. In the contrapositive: for odd $n$, if two distinct maps that are real-analytic in a neighbourhood of a closed ball have the same data, then their common boundary value is not an immersion of the sphere, and their common Jacobian determinant vanishes somewhere on it.

(3) \emph{Consistency.} In even dimensions every closed hypersurface has Euler characteristic zero, and real-analytic pairs exist on balls: the polynomial pairs of Corollary~\ref{cor:analytic}(b), which for an invertible skew-symmetric $P$ are diffeomorphisms of $\bar B$ onto $P(\bar B)$. For these diffeomorphisms, by part~(a), $\cof D\psi\,\nu$ is a tangent vector field on $\partial B$ without zeros; for the planar pair of Example~\ref{ex:disk} it is $J\nu$. In odd dimensions the pairs of Proposition~\ref{prop:liftrefl} live on $\Omega\cong S^1\times D$, whose boundary $S^1\times\partial D$ has Euler characteristic zero; for Example~\ref{ex:torus}, $|\cof D\psi\,\nu|\ge6^{-1/2}$ on $\partial\Omega$ (Remark~\ref{rem:liftbdry}(2)). The degenerate pairs of Remark~\ref{rem:degenerate} and of the proof of Corollary~\ref{cor:analytic}(b) exist on every bounded open set, in particular on balls, and their boundary values are not an immersion. At regular points of $\partial\Omega$ the vectors $D\psi\,\tau_i$ vanish for the pairs $M\nabla\chi$, $(M-I)\nabla\chi$ and lie in the range of $P$, of dimension at most $n-2$, for the pairs near $P$, so that $\cof D\psi\,\nu=0$ there. The $C^\infty$ pairs of Theorem~\ref{thm:nonuniq}(b) equal the identity near $\partial B$, where $A=I$, so that $\partial B$ is non-characteristic at every point; Theorem~\ref{thm:bv} fails for $C^\infty$ maps.

(4) \emph{Comparison with Theorem~\ref{thm:analytic}.} For connected $\Omega$ with $C^1$ boundary, Theorem~\ref{thm:bv}(a) contains Theorem~\ref{thm:analytic}. Indeed, let $\tau\in C^1(\bar\Omega)$ satisfy $\nabla\tau\cdot\sym A\nabla\tau\ne0$ on $\bar\Omega$, and let $x_0$ be a maximum point of $\tau$ on $\bar\Omega$. Since $\nabla\tau$ has no zero, $x_0\in\partial\Omega$. The tangential derivatives of $\tau$ vanish at $x_0$, and $\tau(x_0-t\nu)\le\tau(x_0)$ for small $t>0$, so $\nabla\tau(x_0)=\lambda\nu$ with $\lambda>0$. Then $\nu\cdot\cof D\psi(x_0)\,\nu=\nu\cdot A(x_0)\nu=\lambda^{-2}\,\nabla\tau\cdot\sym A\nabla\tau\,(x_0)\ne0$ by Lemma~\ref{lem:bdryA}(c).

(5) \emph{Corners.} At corners of $\partial\Omega$ the argument of Theorem~\ref{thm:bv}(a) applies more easily. Let $\Omega$ be connected, let $\varphi,\psi$ be as in Theorem~\ref{thm:bv}, real-analytic on an open set $U_0\supset\bar\Omega$, and let $x_0\in\partial\Omega$ have a neighbourhood $U'$ such that $\partial\Omega\cap U'$ contains $C^1$ curves $\gamma:[0,1)\to\partial\Omega$ with $\gamma(0)=x_0$ whose tangent vectors $\gamma'(0)$ span $\R^n$. Then $D(\varphi-\psi)(x_0)=0$, because $\varphi-\psi$ vanishes along these curves. Hence $A(x_0)=\cof D\psi(x_0)$, and $D\psi(x_0)$ is determined by the boundary values. If moreover $\Omega\cap U'\subset\{x:e\cdot(x-x_0)<0\}$ for a unit vector $e$ with $e\cdot\cof D\psi(x_0)\,e\ne0$, then $\varphi\equiv\psi$. The proof of Theorem~\ref{thm:bv}(a) applies with $\Psi(x)=e\cdot(x-x_0)$ and with a ball $\mathcal O\subset U'\cap U_0$ about $x_0$ in place of $U''$, since $\{x\in\mathcal O:\Psi(x)>0\}$ is a half-ball that does not meet $\bar\Omega$. Suppose now that near $x_0$ the set $\Omega$ coincides with $x_0+\mathcal K$ for an open convex cone $\mathcal K$ whose closure contains no line, as at a vertex of a convex polytope or at a vertex near which a polyhedral solid torus is convex. Then rays in $\partial\mathcal K$ give the curves, and their directions span $\R^n$. Indeed, since $\bar{\mathcal K}\cap(-\bar{\mathcal K})=\{0\}$ and $\R^n\setminus\{0\}$ is connected, some $v$ has $\pm v\notin\bar{\mathcal K}$. For $y\in\mathcal K$ the line $y+\R v$ then meets $\bar{\mathcal K}$ in a compact segment whose endpoints lie in $\partial\mathcal K\setminus\{0\}$ and have $y$ as a convex combination. The admissible $e$ include the open cone $-\operatorname{int}\mathcal K^*$, where $\mathcal K^*=\{e:e\cdot y\ge0\text{ for all }y\in\mathcal K\}$ has nonempty interior because $\bar{\mathcal K}$ contains no line. Since a nonzero quadratic form cannot vanish identically on a nonempty open cone, $\varphi\equiv\psi$ as soon as $\sym\cof D\psi(x_0)\ne0$, which for odd $n$ holds whenever $\operatorname{rank}D\psi(x_0)\ge n-1$ (Lemma~\ref{lem:symcof0}). For example, consider the cube $(-1,1)^3$ with the boundary values $x\mapsto Mx$, where $M$ is the rotation by $120^\circ$ about $(1,1,1)$. Every regular boundary point, that is, every point of an open face, is characteristic, since $\nu\cdot\cof M\nu=\nu\cdot M\nu=0$ there, so Theorem~\ref{thm:bv} does not apply. But $\sym\cof M=\sym M\ne0$, so real-analytic maps with these boundary values are determined by their Jacobian determinant and curl. Thus a convex vertex makes the topology of $\Omega$ irrelevant. The distinction between balls and solid tori in odd dimensions concerns domains without such vertices, in particular domains with $C^1$ boundary. Non-uniqueness persists, for instance, on $\Sq^{-1}(D)$ for a square $D$, whose boundary has edges but no vertices. For $n=3$, Proposition~\ref{prop:liftrefl}(a) applies with $K=J$, $\Lambda_0(\varsigma)=(2-z,s-2)$, $D=(\frac32,\frac52)\times(-\frac12,\frac12)$ and $\chi=\frac12q^2$, where $q=\big(\frac14-(s-2)^2\big)\big(\frac14-z^2\big)$.
\end{remark}

\begin{remark}[The boundary of the lifted pairs]\label{rem:liftbdry}
(1) \emph{The boundary is characteristic.} Let $\varphi,\psi$ be a pair of Proposition~\ref{prop:liftrefl}(a) with $\partial D$ of class $C^1$. At every point $x$ of $\partial\Omega$, the quadratic form $\xi\mapsto\xi\cdot\sym A(x)\xi$ vanishes on the hyperplane $e_\theta(x)^\perp$, which contains $\nu(x)$. So $\sym A(x)$ has rank at most $2$, and $\partial\Omega$ is characteristic at every point, as Theorem~\ref{thm:bv}(a) requires of real-analytic pairs. Every $\tau\in C^1(\bar\Omega)$ has a point of $\partial\Omega$ at which $\nabla\tau\cdot\sym A\,\nabla\tau=0$, namely a point at which the restriction of $\tau$ to a circle $\Sq^{-1}(\varsigma)\subset\partial\Omega$ is maximal, since $\partial_\theta\tau=0$ there. Hence no $\tau$ satisfies the hypothesis of Theorem~\ref{thm:analytic} or is a time function for $\pm\sym A$ as in Theorem~\ref{thm:hyp}; for time functions this also follows from the degeneracy of $\sym A$ on $\partial\Omega$. The results proved through such a $\tau$, Corollaries~\ref{cor:analytic}(a) and~\ref{cor:linear} and Theorem~\ref{thm:axis}, do not apply either.

To prove the first statement, let $x\in\partial\Omega$ and $\varsigma_0=\Sq(x)\in\partial D$. Lemma~\ref{lem:bdry}(b) in $\R^{n-1}$, applied to $\nabla\chi$, gives $D^2\chi(\varsigma_0)=c\,\nu_D\otimes\nu_D$ with $\nu_D$ the normal of $D$. With $P_{12}=e_1\otimes e_1+e_2\otimes e_2$,
\[
D(\varphi-\psi)=D^2(\chi\circ\Sq)=\chi_s\,P_{12}+D\Sq^\top\big(D^2\chi\circ\Sq\big)D\Sq ,
\]
and $\chi_s(\varsigma_0)=0$, so $D(\varphi-\psi)(x)=c\,y\otimes y$ with $y=D\Sq(x)^\top\nu_D$. As $t\mapsto\cof(N+t\,y\otimes y)$ is affine for every matrix $N$ (Lemma~\ref{lem:rankone}), $A(x)=\cof Dm(x)$ with $m=\frac12(\varphi+\psi)=r^{-1}e_r+b\,e_\theta+\widehat{\Lambda_{0,z}}$. Let $b_0=(2\Lambda_{0,s}-r^{-2})^{1/2}$ near $\varsigma_0$, where $2\Lambda_{0,s}-\frac1{2s}\ge\beta>0$, and $m_0=r^{-1}e_r+b_0e_\theta+\widehat{\Lambda_{0,z}}$. The function $b^2-b_0^2=-\frac s2\chi_s^2$ vanishes together with its gradient at $\varsigma_0$, and $b=b_0>0$ there, so $Dm(x)=Dm_0(x)$. Now let $\xi\perp e_\theta(x)$, so that $\xi=\xi_re_r+\widehat{\xi_z}$, and let $\eta=(\xi_r/r,\xi_z)\in\R^{n-1}$, so that $D\Sq(x)^\top\eta=\xi$. Let $w(\varsigma)=\frac12\big(\eta\cdot(\varsigma-\varsigma_0)\big)^2$ and $F_t=m_0+t\nabla(w\circ\Sq)=(r^{-1}+tw_r)e_r+b_0e_\theta+(\Lambda_{0,z}+t\nabla_zw)^\wedge$. By Lemma~\ref{lem:eq}(a), $\det DF_t=\det D\Lambda_t$ with
\[
\Lambda_t=\Big(\tfrac12\big((r^{-1}+tw_r)^2+b_0^2\big),\,\Lambda_{0,z}+t\nabla_zw\Big)=\Lambda_0+t\nabla w+\tfrac12t^2(w_r^2,0),
\]
because $\frac12(r^{-2}+b_0^2)=\Lambda_{0,s}$ and $r^{-1}w_r=w_s$. At $\varsigma_0$ we have $\nabla w=0$, so $w_r=rw_s$ vanishes and $D(w_r^2)=0$ there; hence $D\Lambda_t(\varsigma_0)=K+t\,\eta\otimes\eta$, while $DF_t(x)=Dm_0(x)+t\,\xi\otimes\xi$ by the formula for $D^2(\chi\circ\Sq)$ applied to $w$. So $\det(Dm_0(x)+t\,\xi\otimes\xi)=\det(K+t\,\eta\otimes\eta)$ for all $t$, and differentiating at $t=0$ gives $\xi\cdot\cof Dm_0(x)\,\xi=\eta\cdot(\cof K)\eta=0$, because $\cof K$ is skew-symmetric: $\cof$ is homogeneous of the odd degree $n-2$ on $\R^{(n-1)\times(n-1)}$, so $(\cof K)^\top=\cof(-K)=-\cof K$. Thus $\xi\cdot\sym A(x)\xi=\xi\cdot\cof Dm_0(x)\,\xi=0$.

(2) \emph{Example~\ref{ex:torus} explicitly.} There $m=r^{-1}e_r+b\,e_\theta+(\frac12r^2-2)e_3$, and since $b^2-b_0^2=-\frac1{25}r^2q^2(s-2)^2$ vanishes to second order on $\partial\Omega$, where $b=b_0=(4-2x_3-r^{-2})^{1/2}>0$, we have $Dm=Dm_0$ on $\partial\Omega$. In the frame $(e_r,e_\theta,e_3)$
\[
Dm_0=\begin{pmatrix}-r^{-2}&-b_0/r&0\\ (r^3b_0)^{-1}&r^{-2}&-1/b_0\\ r&0&0\end{pmatrix},
\]
\[
\sym\cof Dm_0=\begin{pmatrix}0&-\frac r{2b_0}&0\\-\frac r{2b_0}&0&-\frac12\big(b_0+\frac1{r^2b_0}\big)\\0&-\frac12\big(b_0+\frac1{r^2b_0}\big)&0\end{pmatrix},
\]
so $\xi\cdot\sym A\,\xi=-\xi_\theta\big(r\xi_r/b_0+(b_0+r^{-2}b_0^{-1})\xi_3\big)$ on $\partial\Omega$, a form with one positive, one negative and one zero eigenvalue. In particular, near $\partial\Omega$ the matrix $\sym\cof Dm$ is not positive semidefinite, and on $\partial\Omega$ it is degenerate, so neither part of Theorem~\ref{thm:mid} applies. Moreover, a direct computation with the matrix above shows that $\det Dm_0=1$ and $\det\sym Dm_0=0$ at every point where $b_0$ is defined, so the Jacobian matrix of the midpoint $m_0$ of the pair with $\chi=0$ is everywhere invertible with singular symmetric part, the degenerate type of Section~\ref{sec:quarter}. On $\partial\Omega$ the normal is $\nu=\nu_re_r+\nu_3e_3$, and by Lemma~\ref{lem:bdryA}(c) and (1),
\[
\cof D\psi\,\nu=A\nu=\cof Dm_0\,\nu=-\frac{\nu_3}r\,e_r-b_0\nu_3\,e_\theta+\frac{\nu_r}r\,e_3,\qquad |\cof D\psi\,\nu|^2=\frac1{r^2}+b_0^2\nu_3^2\ge\frac16 ,
\]
since $r^2=2s\le6$; equality holds on the circle $\{r^2=6,\ x_3=0\}$, where $\nu=e_r$. Also $D(\varphi-\psi)=c\,\nu\otimes\nu$ on $\partial\Omega$ with $c=\frac15|\nabla(q\circ\Sq)|^2\ge\frac45$, so $\nu\cdot\cof D\psi\,\nu=0$, as Remark~\ref{rem:bdrydata} and Lemma~\ref{lem:bdryA}(d) require.
\end{remark}
\section{The hyperbolic case}\label{sec:energy}

\begin{lemma}[Lorentzian quadratic forms]\label{lem:lorentz}
Let $G\in\Sym(n)$ and $\xi\in\R^n$ with $\xi\cdot G\xi>0$, and let $K_\xi=\{k\in\R^n:k\cdot G\xi=0\}$.
\begin{enumerate}
\item[(a)] $G$ is nondegenerate with exactly one positive eigenvalue if and only if $G$ is negative definite on $K_\xi$.
\item[(b)] In that case the quadratic form $v\mapsto(G\xi\cdot v)^2-\frac12(v\cdot Gv)(\xi\cdot G\xi)$ is positive definite.
\item[(c)] If $G$ is negative definite on some hyperplane, then, since $\xi\cdot G\xi>0$, $G$ is nondegenerate with exactly one positive eigenvalue.
\item[(d)] In the situation of (b), if $\eta\in\R^n$ satisfies $\eta\cdot G\eta\ge0$ and $\eta\cdot G\xi>0$, then $(G\xi\cdot v)(G\eta\cdot v)-\frac12(v\cdot Gv)(\xi\cdot G\eta)\ge0$ for every $v\in\R^n$.
\end{enumerate}
\end{lemma}

\begin{proof}
Since $\xi\notin K_\xi$, $\R^n=\R\xi\oplus K_\xi$, and for $v=\beta\xi+k$ with $k\in K_\xi$ we have $v\cdot Gv=\beta^2\,\xi\cdot G\xi+k\cdot Gk$ and $G\xi\cdot v=\beta\,\xi\cdot G\xi$. We use twice that if $G$ is negative definite on a subspace $\Sigma$ of dimension $n-1$, then every subspace $V$ on which $v\cdot Gv\ge0$ meets $\Sigma$ only in $0$, so $\dim V\le1$. Applied to the span of the eigenvectors with nonnegative eigenvalues, this shows that $G$ has at most one nonnegative eigenvalue, counted with multiplicity, and since $\xi\cdot G\xi>0$ it has exactly one, which is positive. This proves (c) and the ``if'' part of (a), with $\Sigma=K_\xi$. Conversely, let $G$ be nondegenerate with exactly one positive eigenvalue. If some $k\in K_\xi\setminus\{0\}$ had $k\cdot Gk\ge0$, then $v\cdot Gv\ge0$ on the two-dimensional space spanned by $\xi$ and $k$, which meets the $(n-1)$-dimensional span of the eigenvectors with negative eigenvalues in a nonzero vector; this is impossible. For (b),
\[
(G\xi\cdot v)^2-\tfrac12(v\cdot Gv)(\xi\cdot G\xi)=\beta^2(\xi\cdot G\xi)^2-\tfrac12\big(\beta^2\,\xi\cdot G\xi+k\cdot Gk\big)(\xi\cdot G\xi)=\tfrac12(\xi\cdot G\xi)\big(\beta^2\,\xi\cdot G\xi-k\cdot Gk\big),
\]
which is positive unless $\beta=0$ and $k=0$.

For (d), let $c=\xi\cdot G\xi$, write $\eta=a\xi+k_\eta$ and $v=\beta\xi+k$ with $k,k_\eta\in K_\xi$, and let $\langle k_1,k_2\rangle=-k_1\cdot Gk_2$, an inner product on $K_\xi$ by (a). Then $a=(\eta\cdot G\xi)/c>0$, and $\eta\cdot G\eta=a^2c-\langle k_\eta,k_\eta\rangle\ge0$. By the Cauchy--Schwarz inequality, $|\langle k_\eta,k\rangle|\le a\sqrt c\,\langle k,k\rangle^{1/2}$, so the expression in (d) is
\[
\beta c\big(a\beta c-\langle k_\eta,k\rangle\big)-\tfrac12\big(\beta^2c-\langle k,k\rangle\big)ac\ \ge\ \tfrac{ac}2\big(|\beta|\sqrt c-\langle k,k\rangle^{1/2}\big)^2\ \ge\ 0 .
\]
\end{proof}

\begin{lemma}[Gauss--Green for Lipschitz fields]\label{lem:gg}
Let $\Omega$ be a Lipschitz domain and $F\in C^{0,1}(\bar\Omega;\R^n)$. Then $\operatorname{div}F$, defined almost everywhere in $\Omega$, is bounded, and
\[
\int_\Omega\operatorname{div}F\,dx=\int_{\partial\Omega}F\cdot\nu\,d\Hn .
\]
\end{lemma}

\begin{proof}
Let $\tilde F$ be a locally Lipschitz extension of $F$ to $\R^n$, let $U$ be a bounded open set containing $\bar\Omega$ and $L$ the Lipschitz constant of $\tilde F$ on the $1$-neighbourhood of $U$. The weak gradient of $\tilde F$ is its almost-everywhere gradient (Section~\ref{sec:prelim}), so for a standard mollifier $\rho_\varepsilon$ with $\varepsilon<1$, the smooth field $F_\varepsilon=\rho_\varepsilon*\tilde F$ satisfies $DF_\varepsilon=\rho_\varepsilon*D\tilde F$ on $U$. Hence $|DF_\varepsilon|\le\sqrt n\,L$ on $U$ and $DF_\varepsilon\to D\tilde F$ at every Lebesgue point of $D\tilde F$, thus almost everywhere, while $F_\varepsilon\to\tilde F$ uniformly on $\bar\Omega$. The Gauss--Green formula for $F_\varepsilon$ and dominated convergence in $\Omega$, together with uniform convergence on $\partial\Omega$ and $\Hn(\partial\Omega)<\infty$, give the claim.
\end{proof}

For $G:\bar\Omega\to\Sym(n)$, a vector field $X$ and $h:\bar\Omega\to\R^n$, let
\begin{equation}\label{eq:J}
\mathcal E=(X\cdot h)\,Gh-\tfrac12(h\cdot Gh)\,X .
\end{equation}
With $X=G\nabla\tau$ and $h=\nabla\chi$, this is the energy current of the wave operator $G:D^2$ applied to $\chi$, that is, the energy--momentum tensor contracted with $X$, and Lemma~\ref{lem:lorentz}(b) is the positivity of the energy--momentum tensor on timelike vectors \cite[Ch.~4]{Alinhac}. The next lemma shows that the derivatives of $h$ enter $\operatorname{div}\mathcal E$ only through $G:Dh$ and $\curl h$. This cancellation is the reason for the choice of $\mathcal E$, and because of it the argument does not need $h$ to be a gradient.

\begin{lemma}[The energy current]\label{lem:current}
Let $\Omega$ be a bounded open set, let $G\in C^{0,1}(\bar\Omega;\Sym(n))$, $X\in C^{0,1}(\bar\Omega;\R^n)$ and $h\in C^{0,1}(\bar\Omega;\R^n)$, and let $\mathcal E$ be given by \eqref{eq:J}. Then $\mathcal E\in C^{0,1}(\bar\Omega;\R^n)$, and at every point of $\Omega$ at which $G$, $X$ and $h$ are differentiable,
\begin{equation}\label{eq:divJ}
\operatorname{div}\mathcal E=(X\cdot h)\,(G:Dh)+X\cdot(\curl h)\,Gh+\mathcal R,
\end{equation}
where, with $(\operatorname{div}G)_i=\sum_j\partial_jG_{ji}$ and $(X\cdot\nabla)G=\sum_jX_j\partial_jG$,
\[
\mathcal R=\sum_{j,k}\partial_jX_k\,h_k\,(Gh)_j+(X\cdot h)\,(\operatorname{div}G)\cdot h-\tfrac12\,(h\cdot Gh)\operatorname{div}X-\tfrac12\,h\cdot\big((X\cdot\nabla)G\big)h .
\]
\end{lemma}

\begin{proof}
By the product rule, $\operatorname{div}\mathcal E$ is $\mathcal R$ plus the terms containing a derivative of $h$, which are
\[
(X\cdot h)\sum_{j,l}G_{jl}\,\partial_jh_l+\sum_{j,k}X_k\,\partial_jh_k\,(Gh)_j-\sum_{j,k}X_j\,\partial_jh_k\,(Gh)_k ;
\]
the last term comes from $\partial_j(h\cdot Gh)=2\sum_k\partial_jh_k\,(Gh)_k+h\cdot(\partial_jG)h$, which uses $G=G^\top$. The first term is $(X\cdot h)(G:Dh)$. Exchanging $j$ and $k$ in the last term shows that the sum of the last two is $\sum_{j,k}X_k(\partial_jh_k-\partial_kh_j)(Gh)_j=X\cdot(\curl h)Gh$.
\end{proof}

\begin{proof}[Proof of Theorem~\ref{thm:hyp}(b)]
Let $h=\varphi-\psi$, $r=\det D\varphi-\det D\psi$, $G=\sigma\sym A$ and $X=G\nabla\tau$; then $G,X\in C^{0,1}(\bar\Omega)$ and $h\in C^{1,1}(\bar\Omega)$. Let
\[
\Gamma=\max_{\bar\Omega}|G|,\quad \Gamma'=\max_{\bar\Omega}|\skw A|,\quad \Xi=\max_{\bar\Omega}|X|,
\]
and let $C_1$ be the essential supremum over $\Omega$ of $\sup_{|v|=1}|\mathcal R(v)|$, where $\mathcal R(v)$ is the expression $\mathcal R$ of Lemma~\ref{lem:current} with $h$ replaced by $v$. Thus $|\mathcal R|\le C_1|h|^2$ almost everywhere, and $C_1\le c(n)\,(\Gamma\,\Lip(X)+\Xi\,\Lip(G))$.

\emph{Step 1: the divergence.} By Lemma~\ref{lem:jacobi}, $A:Dh=r$ in $\Omega$. Since $A:Dh=\sym A:\sym Dh+\skw A:\skw Dh$, $G:Dh=\sigma\sym A:\sym Dh$ and $\skw Dh=\frac12\curl h$,
\[
G:Dh=\sigma\big(r-\tfrac12\,\skw A:\curl h\big).
\]
By Lemma~\ref{lem:current}, almost everywhere in $\Omega$,
\[
|\operatorname{div}\mathcal E|\le\Xi\,|h|\big(|r|+\tfrac12\Gamma'|\curl h|\big)+\Xi\,\Gamma\,|h|\,|\curl h|+C_1|h|^2\le C_2\,|h|\,q+C_1|h|^2,
\]
where $q=|r|+|\curl h|$ and $C_2=\Xi\,(1+\frac12\Gamma'+\Gamma)$.

\emph{Step 2: the flux.} At each $x\in\bar\Omega$, $\mathcal E\cdot\nabla\tau=(G\nabla\tau\cdot h)^2-\frac12(h\cdot Gh)(\nabla\tau\cdot G\nabla\tau)$. By Lemma~\ref{lem:lorentz}(a),(b), applied to $G(x)$ and $\xi=\nabla\tau(x)$, this is a positive definite quadratic form in $h$. Its coefficients are continuous on the compact set $\bar\Omega$, so the minimum $c_*$ in \eqref{eq:cstar} is positive, and $\mathcal E\cdot\nabla\tau\ge c_*|h|^2$ on $\bar\Omega$. Also $|\mathcal E|\le C_3|h|^2$ with $C_3=\frac32\,\Xi\,\Gamma$.

\emph{Step 3: the weighted identity.} Let $\kappa>0$ and $\Lambda=(C_1+\kappa)/c_*$. The field $e^{-\Lambda\tau}\mathcal E$ belongs to $C^{0,1}(\bar\Omega;\R^n)$, and its divergence is $e^{-\Lambda\tau}(\operatorname{div}\mathcal E-\Lambda\nabla\tau\cdot\mathcal E)$ almost everywhere. By Lemma~\ref{lem:gg} and Steps~1 and~2, with the weight $\varpi=e^{-\Lambda\tau}$,
\begin{align*}
\Lambda c_*\int_\Omega\varpi|h|^2\,dx&\le\Lambda\int_\Omega\varpi\,\nabla\tau\cdot\mathcal E\,dx=\int_\Omega\varpi\operatorname{div}\mathcal E\,dx-\int_{\partial\Omega}\varpi\,\mathcal E\cdot\nu\,d\Hn\\
&\le\int_\Omega\varpi\big(C_1|h|^2+C_2|h|q\big)\,dx+C_3\int_{\partial\Omega}\varpi|h|^2\,d\Hn .
\end{align*}
Let $\alpha^2=\int_\Omega\varpi|h|^2$, $\beta^2=\int_\Omega\varpi q^2$ and $\gamma^2=\int_{\partial\Omega}\varpi|h|^2$. Since $\Lambda c_*-C_1=\kappa$, the Cauchy--Schwarz inequality and Young's inequality give $\kappa\alpha^2\le C_2\alpha\beta+C_3\gamma^2\le\frac\kappa2\alpha^2+\frac{C_2^2}{2\kappa}\beta^2+C_3\gamma^2$, hence $\alpha\le(C_2/\kappa)\beta+(2C_3/\kappa)^{1/2}\gamma$. Since $e^{-\Lambda\max\tau}\le\varpi\le e^{-\Lambda\min\tau}$ on $\bar\Omega$ and $\|q\|_{L^2(\Omega)}\le\|r\|_{L^2(\Omega)}+\|\curl h\|_{L^2(\Omega)}$, we obtain \eqref{eq:stab} with
\begin{equation}\label{eq:C}
C=e^{\Lambda\osc\tau/2}\max\Big\{\frac{C_2}{\kappa},\Big(\frac{2C_3}{\kappa}\Big)^{1/2}\Big\},\qquad \Lambda=\frac{C_1+\kappa}{c_*},
\end{equation}
for any $\kappa>0$. The quantities $\Gamma$, $\Gamma'$, $\Xi$, $\Lip(G)$ and $\Lip(X)$ are bounded in terms of $n$, the bounds for $D\varphi$, $D\psi$, $\nabla\tau$ and their Lipschitz constants, because $A$ is a polynomial in the entries of $D\varphi$ and $D\psi$. With $\kappa=c_*$, the constant \eqref{eq:C} is $e^{(C_1/c_*+1)\osc\tau/2}\max\{C_2/c_*,(2C_3/c_*)^{1/2}\}$, which is nondecreasing in $C_1$, $C_2$, $C_3$, $\osc\tau$ and $1/c_*$, so these quantities may be replaced by upper bounds. This gives the dependence stated in Theorem~\ref{thm:hyp}(b).
\end{proof}

\begin{proof}[Proof of Theorem~\ref{thm:hyp}(a)]
By the convention of Section~\ref{sec:prelim}, $\varphi$, $\psi$ and $\tau$ are restrictions of functions on $\R^n$ of the same class, which we use to define $G=\sigma\sym A$ and $X=G\nabla\tau$ on $\R^n$; these are Lipschitz on bounded sets. Let $h$ be the extension of $\varphi-\psi$ by zero; by Lemma~\ref{lem:ext}, it is Lipschitz on $\R^n$ and has compact support. Define $\mathcal E$ by \eqref{eq:J} on $\R^n$, and let $\kappa$, $\Lambda$ and $\varpi=e^{-\Lambda\tau}$ be as in Step~3 of the proof of part~(b). Since $\bar\Omega$ is compact, $c_*>0$ and $C_1<\infty$ as before. The field $\varpi\mathcal E$ is Lipschitz with compact support, so $\int_{\R^n}\operatorname{div}(\varpi\mathcal E)\,dx=0$, by Lemma~\ref{lem:gg} on a ball containing its support. At every point outside $\Omega$ at which $h$, $G$, $X$ and $\tau$ are differentiable, $\operatorname{div}(\varpi\mathcal E)=0$, because $h$ vanishes there and every term in the product rule for $\operatorname{div}(\varpi\mathcal E)$ contains an undifferentiated factor $h$. Hence $\int_\Omega\varpi\,(\operatorname{div}\mathcal E-\Lambda\nabla\tau\cdot\mathcal E)\,dx=0$. By Steps~1 and~2 of the proof of part~(b), in which now $r=0$ and $\curl h=0$ in $\Omega$,
\[
\Lambda c_*\int_\Omega\varpi|h|^2\,dx\le\Lambda\int_\Omega\varpi\,\nabla\tau\cdot\mathcal E\,dx=\int_\Omega\varpi\operatorname{div}\mathcal E\,dx\le C_1\int_\Omega\varpi|h|^2\,dx ,
\]
so $\kappa\int_\Omega\varpi|h|^2\,dx\le0$, and $h\equiv0$.
\end{proof}

\begin{remark}[On Theorem~\ref{thm:hyp}]\label{rem:energy}
(1) \emph{Regularity.} The proof needs $\operatorname{div}G$ to be bounded, hence the assumption $\varphi,\psi\in C^{1,1}$; Theorem~\ref{thm:main} needs only $C^1$. Whether Theorem~\ref{thm:hyp} holds for $C^1$ maps is open.

(2) \emph{Partial boundary data.} Let $\Omega$ be a Lipschitz domain, and let $\partial_+\Omega$ be the set of points of $\partial\Omega$ at which $\nu$ is defined and satisfies $\nu\cdot G\nu\ge0$ and $\nu\cdot G\nabla\tau>0$, that is, at which the outward normal is future-directed and causal. On $\partial_+\Omega$,
\[
\mathcal E\cdot\nu=(G\nabla\tau\cdot h)(G\nu\cdot h)-\tfrac12(h\cdot Gh)(\nabla\tau\cdot G\nu)\ge0
\]
by Lemma~\ref{lem:lorentz}(d), applied with $\xi=\nabla\tau$ and $\eta=\nu$. So the boundary term in Step~3 of the proof of Theorem~\ref{thm:hyp}(b) is at most $C_3\int_{\partial\Omega\setminus\partial_+\Omega}\varpi|h|^2\,d\Hn$, and \eqref{eq:stab} holds with $\|\varphi-\psi\|_{L^2(\partial\Omega\setminus\partial_+\Omega)}$ in place of $\|\varphi-\psi\|_{L^2(\partial\Omega)}$. In particular, two maps in $C^{1,1}(\bar\Omega;\R^n)$ that have equal Jacobian determinants and curls, and for which $\sigma\sym A$ has a time function for some $\sigma\in\{1,-1\}$, coincide as soon as they agree on $\partial\Omega\setminus\partial_+\Omega$. The set $\partial_+\Omega$ depends on the pair through $G$, and on $\tau$. In the hyperbolic case, the boundary condition in \eqref{eq:data} is thus more than is needed.

(3) \emph{No level sets.} The weight $e^{-\Lambda\tau}$ replaces the usual integration over the sublevel sets $\{\tau<s\}$ followed by Gronwall's inequality. Those sets need not be Lipschitz domains, and the weighted identity avoids them.
\end{remark}

\begin{proof}[Proof of Corollary~\ref{cor:linear}]
Let $G_0=\sigma\sym\cof P$, let $\lambda_1\ge\mu$ be its positive eigenvalue and $\xi_0$ a unit eigenvector for $\lambda_1$; the other eigenvalues of $G_0$ are at most $-\mu$, with eigenvectors spanning $\Sigma=\xi_0^\perp$. Let $\varepsilon_1=(\|P\|+\varepsilon)^{n-1}-\|P\|^{n-1}$; then $\varepsilon_1<\mu$ because $\varepsilon<\varepsilon_P$. For $\varphi,\psi$ as in (a) or (b) and $x\in\bar\Omega$, each $M_t(x)$ satisfies $\|M_t(x)-P\|\le\varepsilon$, so Lemma~\ref{lem:cofbound} gives $\|\cof M_t(x)-\cof P\|\le\varepsilon_1$, and integration in $t$ yields $\|G(x)-G_0\|\le\varepsilon_1$ for $G=\sigma\sym A$. Hence $\xi_0\cdot G(x)\xi_0\ge\lambda_1-\varepsilon_1>0$, and $v\cdot G(x)v\le(-\mu+\varepsilon_1)|v|^2<0$ for $v\in\Sigma\setminus\{0\}$. By Lemma~\ref{lem:lorentz}(c), $\tau(x)=\xi_0\cdot x$ is a time function for $G$, and (a) follows from Theorem~\ref{thm:hyp}(a).

For (b), note that $G(x)$ lies in the compact set $\mathcal K=\{H\in\Sym(n):\|H-G_0\|\le\varepsilon_1\}$, every element of which is nondegenerate with exactly one positive eigenvalue and satisfies $\xi_0\cdot H\xi_0>0$, by the argument just given. By Lemma~\ref{lem:lorentz}(b) the continuous function $(H,v)\mapsto(H\xi_0\cdot v)^2-\frac12(v\cdot Hv)(\xi_0\cdot H\xi_0)$ is positive on $\mathcal K\times\{|v|=1\}$, so it has a positive minimum $c(P,\varepsilon)$, and $c_*\ge c(P,\varepsilon)$. Moreover $\osc\tau\le\diam\Omega$, $|\nabla\tau|=1$, $\nabla\tau$ is constant, and $|D\varphi|,|D\psi|\le\sqrt n(\|P\|+\varepsilon)$. Theorem~\ref{thm:hyp}(b) gives (b).
\end{proof}

\subsection{Three dimensions}\label{subsec:3d}

\begin{lemma}[Cofactor matrices in three dimensions]\label{lem:cof}
Let $n=3$.
\begin{enumerate}
\item[(a)] Let $M=S+W$ with $S$ symmetric and $W$ skew, and let $w$ be the axial vector of $W$, so that $Wv=w\times v$. Then
\[
\sym\cof M=\cof S+w\otimes w,\qquad \det M=\det S+w\cdot Sw,\qquad \det\sym\cof M=\det S\cdot\det M .
\]
\item[(b)] Let $M=S+W$ as in (a); call $S$ indefinite if it has eigenvalues of both signs. If $S$ is nondegenerate and indefinite, then $\cof S$ has exactly one positive eigenvalue. The matrix $\sym\cof M$ is positive definite if and only if $S$ is definite, and it is never negative definite. If $S$ is indefinite and $\det S\cdot\det M\ne0$, then $\sym\cof M$ is nondegenerate, with exactly one positive eigenvalue if $\det S\cdot\det M>0$ and exactly two if $\det S\cdot\det M<0$.
\item[(c)] Let $N=\big(\begin{smallmatrix}N'&\ell\\ a'^\top&a_3\end{smallmatrix}\big)$ with $N'\in\R^{2\times2}$, $\ell,a'\in\R^2$ and $a_3\in\R$. Then
\[
\cof N=\begin{pmatrix}a_3\cof N'-J\ell\otimes Ja'&-(\cof N')\,a'\\[2pt]-\ell^\top\cof N'&\det N'\end{pmatrix},\qquad \cof N'=JN'J^\top .
\]
In particular, for $N=S$ symmetric with $N'=S'$, $\ell=a'=s$ and $a_3=c$, the upper left $2\times2$ block of $\cof S$ is $J(cS'-s\otimes s)J^\top$.
\end{enumerate}
\end{lemma}

\begin{proof}
(a) For $n=3$ the map $\cof$ is quadratic (homogeneous of degree $2$ in the entries), so $\beta(X,Y)=\cof(X+Y)-\cof X-\cof Y$ is bilinear. Since $\cof(M^\top)=(\cof M)^\top$, we get $\beta(S,W)^\top=\beta(S,-W)=-\beta(S,W)$, and a direct computation gives $\cof W=w\otimes w$; hence $\sym\cof M=\cof S+w\otimes w$. For $3\times3$ matrices, $\det(X+Y)=\det X+\cof X:Y+X:\cof Y+\det Y$, the expansion of the cubic polynomial $t\mapsto\det(X+tY)$ evaluated at $t=1$. With $X=S$ and $Y=W$ we have $\cof S:W=0$ because $\cof S$ is symmetric, $S:\cof W=w\cdot Sw$ and $\det W=0$; so $\det M=\det S+w\cdot Sw$. Finally, for invertible $N$ one has $\det(N+w\otimes w)=\det N\,(1+w\cdot N^{-1}w)=\det N+w\cdot(\cof N)^\top w$, and by continuity this holds for all $N$. For invertible symmetric $S$, $\cof S=(\det S)S^{-1}$ and $\cof\cof S=\det(\cof S)(\cof S)^{-1}=(\det S)S$, and again this holds for all $S$ by continuity. With $N=\cof S$ we obtain $\det\sym\cof M=(\det S)^2+\det S\,w\cdot Sw=\det S\cdot\det M$.

(b) Write $S=Q\,\mathrm{diag}(s_1,s_2,s_3)Q^\top$ with $Q$ orthogonal. Since $\cof(XY)=\cof X\cof Y$ and $\cof Q=(\det Q)Q$, we have $\cof S=Q\,\mathrm{diag}(s_2s_3,s_1s_3,s_1s_2)Q^\top$. If $S$ is nondegenerate and indefinite, exactly one of the $s_i$ has a sign different from the other two, and exactly one of the products $s_js_k$ is positive. If $S$ is definite, all three products are positive, and $\sym\cof M=\cof S+w\otimes w$ is positive definite. If $S$ is indefinite and nondegenerate, $\cof S$ is negative definite on a two-dimensional subspace $V$, and $v\cdot(\cof S+w\otimes w)v<0$ for $v\in V\setminus\{0\}$ orthogonal to $w$. If $S$ is degenerate, at most one of the products $s_js_k$ is nonzero, so $\cof S$ has rank at most $1$ and $\cof S+w\otimes w$ is singular. So $\sym\cof M$ is positive definite only if $S$ is definite. It is never negative definite: if $S$ is nondegenerate, $\cof S$ has a positive eigenvalue with eigenvector $e$, and $e\cdot(\cof S+w\otimes w)e>0$; if $S$ is degenerate, $\cof S+w\otimes w$ is singular, as just shown. If $S$ is indefinite and $\det S\cdot\det M\ne0$, then $\sym\cof M$ is nondegenerate by (a), and neither positive nor negative definite, so it has one or two positive eigenvalues; the sign of its determinant, $\det S\cdot\det M$, tells which.

(c) is a direct computation, and the last statement follows from $\cof S'=JS'J^\top$ and $Js\otimes Js=J(s\otimes s)J^\top$.
\end{proof}

\begin{remark}[Rotations]\label{rem:rot}
Let $R_\theta$ be the rotation of $\R^3$ by $\theta\in[0,\pi]$ about the unit vector $e$. Then $S=\sym R_\theta=\cos\theta\,(I-e\otimes e)+e\otimes e$ and the axial vector of $\skw R_\theta$ is $w=\sin\theta\,e$, so by Lemma~\ref{lem:cof}(a),
\[
\sym\cof R_\theta=\cof S+w\otimes w=\cos\theta\,(I-e\otimes e)+\cos^2\theta\,e\otimes e+\sin^2\theta\,e\otimes e=\cos\theta\,(I-e\otimes e)+e\otimes e .
\]
For $\theta\in(\pi/2,\pi]$ this matrix is nondegenerate with exactly one positive eigenvalue, with eigenvector $e$. Here $\mu=|\cos\theta|$ and $\|R_\theta\|=1$, so $\varepsilon_{R_\theta}=(1+|\cos\theta|)^{1/2}-1$. For $\theta\in[0,\pi/2)$, $\sym D\varphi\ge(\cos\theta-\varepsilon)I$ whenever $\|D\varphi-R_\theta\|\le\varepsilon$, and Theorem~\ref{thm:main} gives uniqueness for $C^1$ maps with $\|D\varphi-R_\theta\|,\|D\psi-R_\theta\|<\cos\theta$. Both thresholds tend to $0$ as $\theta\to\pi/2$. Since $\|R_\theta\|=1$ and the eigenvalue of largest modulus of $\sym\cof R_\theta$ is $1$ for every $\theta$, Corollary~\ref{cor:analytic}(a) applies to real-analytic maps with $\varepsilon'_{R_\theta}=\sqrt2-1$.
\end{remark}

Theorem~\ref{thm:main} gives uniqueness within the class of maps whose Jacobian matrix has definite symmetric part, a condition on each map separately. The following theorem gives a class of the same kind in the hyperbolic case. Let $\Omega\subset\R^3$ be a bounded open set, let $\tau\in C^{1,1}(\bar\Omega)$ have $\nabla\tau\ne0$ on $\bar\Omega$, and let $\nu_\tau=\nabla\tau/|\nabla\tau|$. For $F\in C^1(\bar\Omega;\R^3)$ and $x\in\bar\Omega$ let $a_F(x)=\nu_\tau\cdot DF(x)\,\nu_\tau$, let $-b_F(x)$ be the largest eigenvalue of the quadratic form $v\mapsto v\cdot DF(x)v$ on the plane $\nu_\tau(x)^\perp$, and let $w_F=\frac12\nabla\times F$ and $w_F^\tau=w_F-(w_F\cdot\nu_\tau)\nu_\tau$.

\begin{theorem}[Increasing along a time direction, decreasing across it]\label{thm:axis}
Let $\mathcal C_\tau(\Omega)$ be the set of $F\in C^{1,1}(\bar\Omega;\R^3)$ such that, at every point of $\bar\Omega$,
\[
a_F>0,\qquad b_F>0,\qquad |w_F^\tau|^2<a_F\,b_F .
\]
If $\varphi,\psi\in\mathcal C_\tau(\Omega)$ satisfy \eqref{eq:data}, then $\varphi\equiv\psi$.
\end{theorem}

The conditions say that the derivative of $F$ in the direction $\nu_\tau$ has a positive component along $\nu_\tau$, that $\sym DF$ is negative definite on the planes orthogonal to $\nu_\tau$, and that the component of $w_F$ in these planes is small compared with the geometric mean of $a_F$ and $b_F$. For $\tau=x_3$, the rotations by $\theta\in(\pi/2,\pi]$ about $e_3$ belong to $\mathcal C_\tau(\Omega)$, with $a_F=1$, $b_F=-\cos\theta$ and $w_F^\tau=0$, but the class is not perturbative. For instance, it contains the gradients of all functions $-p(x_1)-p(x_2)+p(x_3)$ with $p\in C^2(\R)$, $p''>0$ and $p''$ locally Lipschitz. For $\tau=|x|$, when $0\notin\bar\Omega$, it contains the gradients of the radial functions $p(|x|)$ with $p''>0>p'$ and $p''$ locally Lipschitz, such as $F(x)=-x/|x|^3$.

\begin{proof}[Proof of Theorem~\ref{thm:axis}]
Since $\curl\varphi=\curl\psi$, the skew part of $M_t=(1-t)D\psi+tD\varphi$ is the same for all $t$, with axial vector $w=w_\varphi=w_\psi$, and $\sym M_t=S_t=(1-t)\sym D\psi+t\sym D\varphi$. By Lemma~\ref{lem:cof}(a),
\[
\sym A=\int_0^1\cof S_t\,dt+w\otimes w .
\]
Fix $x\in\bar\Omega$. Since $\cof(O^\top MO)=O^\top(\cof M)O$ for $O\in SO(3)$, and the axial vector of $O^\top WO$ is $O^\top w$ for skew $W$ with axial vector $w$, we may compute in an orthonormal basis whose third vector is $\nu_\tau(x)$. In this basis, $a_F=(DF)_{33}$, the number $-b_F$ is the largest eigenvalue of the upper left $2\times2$ block $S'_F$ of $\sym DF$, and $w_F^\tau=((w_F)_1,(w_F)_2,0)$. Write $S_t=\big(\begin{smallmatrix}S'_t&s_t\\ s_t^\top&c_t\end{smallmatrix}\big)$ as in Lemma~\ref{lem:cof}(c). Then $c_t=(1-t)a_\psi+ta_\varphi>0$ and $S'_t=(1-t)S'_\psi+tS'_\varphi\le-b_tI$ with $b_t=(1-t)b_\psi+tb_\varphi>0$, so $c_tS'_t-s_t\otimes s_t\le-c_tb_t\,I$ and $\det S'_t\ge b_t^2>0$. The function $t\mapsto c_tb_t$ is a product of two affine functions that are positive on $[0,1]$. Its derivative $(a_\varphi-a_\psi)b_t+c_t(b_\varphi-b_\psi)$ is of one sign if $(a_\varphi-a_\psi)(b_\varphi-b_\psi)\ge0$, and the function is concave otherwise, so in either case $c_tb_t\ge m_0=\min\{a_\varphi b_\varphi,a_\psi b_\psi\}$ for $t\in[0,1]$. Let $w'=(w_1,w_2)$; by hypothesis $|w'|^2=|w^\tau|^2<m_0$. By Lemma~\ref{lem:cof}(c), the upper left block of $\sym A$ is
\[
\int_0^1J\big(c_tS'_t-s_t\otimes s_t\big)J^\top\,dt+w'\otimes w'\le\big(-m_0+|w'|^2\big)I<0,
\]
and its $(3,3)$ entry is $\int_0^1\det S'_t\,dt+w_3^2>0$. So $\sym A(x)$ is negative definite on the plane $\nu_\tau(x)^\perp$ and $\nu_\tau(x)\cdot\sym A(x)\nu_\tau(x)>0$. Lemma~\ref{lem:lorentz}(c), applied with $\xi=\nabla\tau(x)$, which is a positive multiple of $\nu_\tau(x)$, shows that $\tau$ is a time function for $\sym A$. Theorem~\ref{thm:hyp}(a) with $\sigma=1$ then gives $\varphi\equiv\psi$.
\end{proof}

\begin{remark}[Checking the hypothesis]\label{rem:simpson}
For $n=3$ and equal curls, $t\mapsto\cof S_t$ is a quadratic polynomial, so Simpson's rule is exact and
\[
\sym A=\tfrac16\big(\cof\sym D\psi+\cof\sym D\varphi\big)+\tfrac23\cof\big(\tfrac12(\sym D\psi+\sym D\varphi)\big)+w\otimes w ;
\]
thus the hypothesis of Theorem~\ref{thm:hyp} can be checked pointwise from the two symmetric parts and the common curl. It is formulated for $\sym A$, and not for the two maps separately, because the set of nondegenerate matrices with exactly one positive eigenvalue for which a given vector is timelike is not convex. For instance, $e_1$ is timelike for $\mathrm{diag}(1,-1,-1)$ and for the matrix with rows $(1,2,0)$, $(2,3,0)$, $(0,0,-1)$, both of which are nondegenerate with exactly one positive eigenvalue, but their average is singular. In Theorem~\ref{thm:axis} convexity is restored by fixing the plane on which the matrices are negative definite.
\end{remark}

\section{Conditions on the midpoint}\label{sec:mid}

In this section $m=\frac12(\varphi+\psi)$ and $H=\frac12(D\varphi-D\psi)$, so that $M_t=Dm+(2t-1)H$. If $\curl\varphi=\curl\psi$, then $H$ is symmetric.

\begin{lemma}[The coefficient matrix and the midpoint]\label{lem:A3}
Let $\Omega\subset\R^3$ be a bounded open set and let $\varphi,\psi\in C^1(\bar\Omega;\R^3)$. Then $A=\cof Dm+\frac13\cof H$, and if $\curl\varphi=\curl\psi$,
\begin{equation}\label{eq:A3}
\sym A=\sym\cof Dm+\tfrac13\cof H .
\end{equation}
\end{lemma}

\begin{proof}
For $n=3$ the map $\cof$ is homogeneous of degree $2$, so $\cof M_t=\cof Dm+(2t-1)\,\beta(Dm,H)+(2t-1)^2\cof H$ with $\beta$ bilinear (Lemma~\ref{lem:cof}(a)). Integrating in $t$ gives the first identity, since $\int_0^1(2t-1)\,dt=0$ and $\int_0^1(2t-1)^2\,dt=\frac13$; the second follows because $\cof H$ is symmetric when $H$ is.
\end{proof}

At a point where $H$ is definite, the data already exclude many midpoints.

\begin{lemma}[Definite perturbations]\label{lem:pert}
Let $N\in\R^{n\times n}$, and let $Y\in\Sym(n)$ be definite. Then $\det(N+Y)\ne\det(N-Y)$ in each of the following cases:
\begin{enumerate}
\item[(i)] $\sym N$ is definite;
\item[(ii)] $n$ is odd and $\sym N$ is semidefinite;
\item[(iii)] $n=3$ and $\sym\cof N$ is positive semidefinite.
\end{enumerate}
\end{lemma}

\begin{proof}
Replacing $Y$ by $-Y$ interchanges $N+Y$ and $N-Y$, so we may assume $Y>0$. In cases (i) and (ii) we may also assume $\sym N\ge0$, because replacing $N$ by $-N$ multiplies both determinants by $(-1)^n$. Let $N_1=Y^{-1/2}NY^{-1/2}$, so that $\det(N+tY)=\det Y\,p(t)$ with $p(t)=\det(tI+N_1)=\prod_{i=1}^n(t+\lambda_i)$, where $\lambda_1,\dots,\lambda_n$ are the eigenvalues of $N_1$. If $N_1v=\lambda v$ with $v\in\mathbb C^n\setminus\{0\}$, then $(\operatorname{Re}\lambda)\,|v|^2=\operatorname{Re}(\bar v\cdot N_1v)=\bar v\cdot(\sym N_1)v\ge0$, because $\sym N_1=Y^{-1/2}(\sym N)Y^{-1/2}\ge0$. The non-real $\lambda_i$ occur in conjugate pairs, so $p$ is a product of factors $t+\lambda$ with $\lambda\ge0$ and $t^2+2(\operatorname{Re}\lambda)t+|\lambda|^2$ with $\operatorname{Re}\lambda\ge0$, and its coefficients $c_0,\dots,c_n$ are nonnegative, with $c_n=1$. Hence
\[
\det(N+Y)-\det(N-Y)=\det Y\,\big(p(1)-p(-1)\big)=2\det Y\sum_{k\ \mathrm{odd}}c_k .
\]
In case (ii) the sum contains $c_n=1$. In case (i), $\sym N_1>0$, so $\operatorname{Re}\lambda_i>0$ for all $i$, all factors have positive coefficients, and $c_1>0$. In case (iii), the expansion $\det(N+Y)=\det N+\cof N:Y+N:\cof Y+\det Y$ for $3\times3$ matrices (proof of Lemma~\ref{lem:cof}(a)) gives
\[
\det(N+Y)-\det(N-Y)=2\big(\sym\cof N:Y+\det Y\big),
\]
because $Y$ is symmetric. Here $\sym\cof N:Y\ge0$, as the trace of the product of two positive semidefinite matrices, and $\det Y>0$.
\end{proof}

If $n$ is even, case (ii) fails, since for skew-symmetric $N$ we have $\det(N-Y)=\det\big((N-Y)^\top\big)=\det(-N-Y)=\det(N+Y)$.

\begin{proof}[Proof of Theorem~\ref{thm:mid}(a)]
As in the proof of Theorem~\ref{thm:main}(a), it suffices to prove $\varphi=\psi$ on a connected component $\Omega_0$ of $\Omega$. Let $h=\varphi-\psi$. By Lemma~\ref{lem:reduction} there is $\chi\in C^1(\bar\Omega_0)$ with $\nabla\chi=h$ on $\bar\Omega_0$; thus $\nabla\chi\in C^1(\bar\Omega_0;\R^n)$ and $\nabla\chi=0$ on $\partial\Omega_0$. Suppose that $h\not\equiv0$ on $\Omega_0$, so that $\chi$ is not constant. By Lemma~\ref{lem:hess} there is $x_*\in\Omega_0$ at which $D^2\chi(x_*)=Dh(x_*)=2H(x_*)$ is definite. Since $D\varphi=Dm+H$ and $D\psi=Dm-H$, Lemma~\ref{lem:pert} with $N=Dm(x_*)$ and $Y=H(x_*)$ gives $\det D\varphi(x_*)\ne\det D\psi(x_*)$, a contradiction.
\end{proof}

\begin{remark}[On Theorem~\ref{thm:mid}(a)]\label{rem:midE}
(1) \emph{Consequences.} Case (i) contains Theorem~\ref{thm:main}(a). Under its hypothesis, $\sym D\varphi$ and $\sym D\psi$ are definite with the same sign on each component of $\Omega$ (Steps~1 and~2 of its proof), so $\sym Dm$ is definite. For $n=2$, case (i) is Proposition~\ref{prop:sum}(a), since $\Pi=2\sym Dm$. The proof is pointwise and gives no stability estimate; the integral identity behind Theorem~\ref{thm:main} does (Theorem~\ref{thm:main}(b)). For $n=3$, case (iii) contains the other two. By Lemma~\ref{lem:cof}(a), $\sym\cof Dm=\cof S+w\otimes w$ with $S=\sym Dm$ and $w=\frac12\curl m$. If $S(x)$ is semidefinite, the eigenvalues $s_js_k$ of $\cof S(x)$ are nonnegative, so $\sym\cof Dm(x)\ge0$. In case (iii), Lemma~\ref{lem:A3} gives $\sym A\ge\frac13\cof H>0$ wherever $H$ is definite, because $\cof Y=(\det Y)Y^{-1}$ is positive definite for every definite $Y\in\Sym(3)$. Hence \eqref{eq:lin} is elliptic at these points.

(2) \emph{Indefinite midpoints.} Case (iii) does not require $\sym Dm$ to be semidefinite. For instance, $Dm=\big(\begin{smallmatrix}1&-2&0\\2&-1&0\\0&0&0\end{smallmatrix}\big)$ has $\sym Dm=\operatorname{diag}(1,-1,0)$ and $\sym\cof Dm=3\,e_3\otimes e_3\ge0$. This can happen only where $Dm$ is singular, since by Lemma~\ref{lem:matrix}, for odd $n$ and invertible $N$, $\sym\cof N\ge0$ if and only if $\sym N$ is semidefinite. So at points where $Dm$ is invertible, case (iii) is case (ii), and case (iii) adds the points at which $\det Dm=0$, $\sym\cof Dm\ge0$ and $\sym Dm$ is indefinite, as in this example.

(3) \emph{The quarter turn.} For the quarter turn $R$ of Section~\ref{sec:quarter}, $\sym R=\sym\cof R=e_3\otimes e_3$ is positive semidefinite, so case (ii) applies. Two maps in $C^1(\bar\Omega;\R^3)$ with the same data whose midpoint is $Rx+c$ therefore coincide on every bounded open set, without the sign or closeness conditions of Proposition~\ref{prop:quarter}, which allows a general third component $m_3$. For $Dm$ near $R$, see Corollary~\ref{cor:midR}.

(4) \emph{Dimension.} In even dimensions, case (ii) fails, and so does the condition $\sym\cof Dm\ge0$ of case (iii). For the pairs of Theorem~\ref{thm:nonuniq}(a), $Dm=K$ is skew-symmetric, so $\sym\cof Dm=0$ by Lemma~\ref{lem:symcof0}, since a skew-symmetric matrix has even rank. For odd $n\ge5$ we do not know whether $\sym\cof Dm\ge0$ in $\Omega$ suffices. This condition contains case (ii), since $\sym\cof N\ge\cof\sym N\ge0$ when $\sym N\ge0$ (Lemma~\ref{lem:matrix} and continuity), and $\cof(-N)=\cof N$ for odd $n$. By Lemma~\ref{lem:matrix}, it coincides with case (ii) at points where $Dm$ is invertible. At the other points, Lemma~\ref{lem:pert} has no analogue. For $N=\operatorname{diag}(1,1,-1,-1,0)$ and $Y=I$ we have $\sym\cof N=e_5\otimes e_5\ge0$, while $\det(N+Y)=\det(N-Y)=0$.
\end{remark}

For part (b) we use the fact that two maps with the same data have the same coefficient matrix as their midpoint on the ``first slice'' of the support of their difference with respect to a function $\tau$.

\begin{lemma}[Cofactors of a rank-one perturbation]\label{lem:rankone}
Let $M,N\in\R^{n\times n}$ with $\operatorname{rank}N\le1$. Then $s\mapsto\cof(M+sN)$ is affine, and $\int_0^1\cof\big(M+(2t-1)N\big)\,dt=\cof M$.
\end{lemma}

\begin{proof}
Each entry of $\cof(M+sN)$ is, up to sign, an $(n-1)\times(n-1)$ minor of $M+sN$. By multilinearity of the determinant in the rows, a minor of $M+sN$ with row set $I$ and column set $I'$ equals $\sum_{I''\subset I}s^{|I''|}\Delta_{I''}$, where $\Delta_{I''}$ is the minor with column set $I'$ of the matrix whose rows with indices in $I''$ are those of $N$ and whose other rows are those of $M$. By the Laplace expansion along the rows $I''$, $\Delta_{I''}$ is a sum of products of minors of $N$ of order $|I''|$ with minors of $M$. Since $\operatorname{rank}N\le1$, all minors of $N$ of order at least $2$ vanish, so only the terms with $|I''|\le1$ remain, and the minor is affine in $s$. The integral follows from $\int_0^1(2t-1)\,dt=0$.
\end{proof}

\begin{lemma}[The first slice]\label{lem:slice}
Let $\Omega\subset\R^n$ be a bounded open set, let $\varphi,\psi\in C^1(\bar\Omega;\R^n)$ satisfy \eqref{eq:data}, and let $h$ be the extension of $\varphi-\psi$ by zero to $\R^n$, with support $K\subset\bar\Omega$. Let $\tau\in C^1(\R^n)$ with $\nabla\tau\ne0$ on $\bar\Omega$. If $K\ne\emptyset$, put $t_*=\min_K\tau$ and $S=\{x\in K:\tau(x)=t_*\}$. Then $S$ is a nonempty compact set, and $A(x)=\cof Dm(x)$ for every $x\in S$.
\end{lemma}

\begin{proof}
The set $K$ is compact and nonempty, so $S$ is nonempty and compact. Let $x_0\in S$, let $\tilde h\in C^1(\R^n;\R^n)$ be the difference of extensions of $\varphi$ and $\psi$, so that $\tilde h=h$ on $\bar\Omega$, let $P=D\tilde h(x_0)=2H(x_0)$, and let $W=\{x\in\Omega:h(x)\ne0\}$, an open set with $\bar W=K$. For small $s>0$ the points $x_0-s\nabla\tau(x_0)$ satisfy $\tau<t_*$, so they do not lie in $K$. Hence $x_0\notin W$, $x_0\in\partial W$, and for every $r>0$ the ball $B_r=B(x_0,r)$ meets both $W$ and $B_r\setminus\bar W$. Moreover $\tilde h=0$ on $\partial W$, because a point of $\partial W$ lies in $\bar\Omega\setminus W$, and thus either in $\Omega$ with $h=0$ or on $\partial\Omega$. For $y,z\in\partial W\cap B_r$,
\[
|P(y-z)|=\Big|\int_0^1\big(P-D\tilde h(z+t(y-z))\big)(y-z)\,dt\Big|\le\omega(r)\,|y-z|,\qquad \omega(r)=\sup_{B_r}\|D\tilde h-P\| ,
\]
and $\omega(r)\to0$ as $r\to0$.

Suppose that $\operatorname{rank}P\ge2$. Let $V=\ker P$, so that $\dim V\le n-2$, let $\pi$ be the orthogonal projection onto $V$, and let $\mu>0$ be the smallest value of $|Pu|$ for unit vectors $u\perp V$. Choose $r$ with $\omega(r)\le\mu/2$. For $y,z\in\partial W\cap B_r$ and $u=y-z$ we get $\mu|u-\pi u|\le|Pu|\le\frac\mu2(|\pi u|+|u-\pi u|)$, hence $|u-\pi u|\le|\pi u|$ and $|y-z|\le2|\pi(y-z)|$. So $\partial W\cap B_r$ is the image of a subset of $V$ under a Lipschitz map, and $\Hn(\partial W\cap B_r)=0$. Now take $a\in W\cap B_r$ and $b\in B_r\setminus\bar W$, and a ball $B'$ about $a$ with $B'\subset W\cap B_r$ and $B'+(b-a)\subset B_r\setminus\bar W$. For $a'\in B'$ the segment $[a',a'+b-a]$ lies in the convex set $B_r$ and joins the disjoint open sets $W\cap B_r$ and $B_r\setminus\bar W$, whose union is $B_r\setminus\partial W$; being connected, it meets $\partial W\cap B_r$. So the orthogonal projection onto the hyperplane $(b-a)^\perp$ maps $\partial W\cap B_r$ onto a set containing the projection of $B'$, which has positive $\Hn$-measure. This is impossible, since the projection does not increase $\Hn$. Hence $\operatorname{rank}H(x_0)\le1$, and Lemma~\ref{lem:rankone} with $M=Dm(x_0)$ and $N=H(x_0)$ gives $A(x_0)=\int_0^1\cof\big(Dm(x_0)+(2t-1)H(x_0)\big)\,dt=\cof Dm(x_0)$.
\end{proof}

\begin{proof}[Proof of Theorem~\ref{thm:mid}(b)]
As in the proof of Theorem~\ref{thm:hyp}(a), $\varphi$, $\psi$ and $\tau$ are restrictions of functions of the same class on $\R^n$, which we use to define $Dm$, $H$, $A$, $G=\sigma\sym A$ and $X=G\nabla\tau$ on $\R^n$; these are Lipschitz on bounded sets. Let $h$ be the extension of $\varphi-\psi$ by zero (Lemma~\ref{lem:ext}), $K=\supp h\subset\bar\Omega$, and suppose that $K\ne\emptyset$. Since $\nabla\tau\cdot(\sigma\sym\cof Dm)\nabla\tau>0$ on $\bar\Omega$, $\nabla\tau\ne0$ there, and Lemma~\ref{lem:slice} applies: with $t_*=\min_K\tau$ and $S=K\cap\{\tau=t_*\}$,
\[
G(x)=\sigma\sym\cof Dm(x)\qquad\text{for every }x\in S .
\]

\emph{Step 1: hyperbolicity near $S$.} For $x,v\in\R^n$ let $q_x(v)=(G(x)\nabla\tau(x)\cdot v)^2-\frac12\,(v\cdot G(x)v)\,(\nabla\tau(x)\cdot G(x)\nabla\tau(x))$, a quadratic form in $v$ whose coefficients are continuous in $x$. For $x\in S$, the matrix $G(x)=\sigma\sym\cof Dm(x)$ is nondegenerate with exactly one positive eigenvalue and $\nabla\tau(x)\cdot G(x)\nabla\tau(x)>0$, so $q_x$ is positive definite by Lemma~\ref{lem:lorentz}(b). The function $(x,v)\mapsto q_x(v)$ is continuous and positive on the compact set $S\times\{|v|=1\}$, so it has a positive minimum $2c$ there. Since the minimum over the unit sphere of a continuous family of quadratic forms is continuous in $x$, the set $N=\{x\in\R^n:\min_{|v|=1}q_x(v)>c\}$ is an open neighbourhood of $S$. On $N$, with $\mathcal E$ given by \eqref{eq:J},
\begin{equation}\label{eq:flux}
\nabla\tau\cdot\mathcal E=q_x(h)\ \ge\ c\,|h|^2 .
\end{equation}

\emph{Step 2: a slab inside $N$.} There is $\delta>0$ with $K\cap\{\tau\le t_*+2\delta\}\subset N$. Otherwise there would be $x_j\in K\setminus N$ with $\tau(x_j)\le t_*+1/j$. A limit point $x$ of $(x_j)$ lies in the closed set $K\setminus N$ and satisfies $\tau(x)\le t_*$, hence $\tau(x)=t_*$ because $t_*=\min_K\tau$. Thus $x\in S\subset N$, a contradiction.

\emph{Step 3: the weighted identity with a cut-off.} Let $B$ be an open ball containing $K$, and let $C_1<\infty$ be the essential supremum over $B$ of $\sup_{|v|=1}|\mathcal R(v)|$, with $\mathcal R$ as in Lemma~\ref{lem:current}; thus $|\mathcal R|\le C_1|h|^2$ almost everywhere in $B$. Let $\kappa>0$, $\Lambda=(C_1+\kappa)/c$ and $\varpi=e^{-\Lambda\tau}$. Let $\zeta\in C^\infty(\R)$ be nonincreasing with $\zeta=1$ on $(-\infty,t_*+\delta]$ and $\zeta=0$ on $[t_*+2\delta,\infty)$, and put
\[
F=\zeta(\tau)\,\varpi\,\mathcal E .
\]
By Lemma~\ref{lem:current}, applied on $B$, $\mathcal E$ is Lipschitz, and so are $\zeta\circ\tau$ and $\varpi$ on $B$; $F$ vanishes outside $K$. So $F$ is Lipschitz with compact support, and Lemma~\ref{lem:gg} on $B$ gives $\int_{\R^n}\operatorname{div}F\,dx=0$. Almost everywhere,
\[
\operatorname{div}F=\zeta(\tau)\,\varpi\,\big(\operatorname{div}\mathcal E-\Lambda\,\nabla\tau\cdot\mathcal E\big)+\zeta'(\tau)\,\varpi\,\nabla\tau\cdot\mathcal E .
\]
We bound the two terms at almost every point $x$ of $B$. If $h(x)=0$ and $h$, $G$, $X$ and $\tau$ are differentiable at this point, both terms vanish there, because $\nabla\tau\cdot\mathcal E$ is quadratic in $h$ and every term in the product rule for $\operatorname{div}\mathcal E$ contains an undifferentiated factor $h$. If $h(x)\ne0$ and $\tau(x)\ge t_*+2\delta$, both terms vanish because $\zeta(\tau(x))=\zeta'(\tau(x))=0$. If $h(x)\ne0$ and $\tau(x)<t_*+2\delta$, then $x\in K\cap\{\tau<t_*+2\delta\}\subset N$, and $x\in\Omega$ because $h=0$ outside $\Omega$. Since $\zeta'\le0$, the second term is $\le0$ by \eqref{eq:flux}. For the first term, Step~1 of the proof of Theorem~\ref{thm:hyp}(b), in which now $r=\det D\varphi-\det D\psi=0$ and $\curl h=0$ in $\Omega$, gives $\operatorname{div}\mathcal E\le C_1|h|^2$, and \eqref{eq:flux} gives $\Lambda\nabla\tau\cdot\mathcal E\ge\Lambda c|h|^2=(C_1+\kappa)|h|^2$. Hence the first term is at most $-\kappa\,\zeta(\tau)\varpi|h|^2$.

Altogether $0=\int_{\R^n}\operatorname{div}F\,dx\le-\kappa\int_\Omega\zeta(\tau)\,\varpi\,|h|^2\,dx$, so $h=0$ almost everywhere on the open set $\{\tau<t_*+\delta\}$, hence everywhere there by continuity, and $K\cap\{\tau<t_*+\delta\}=\emptyset$. This contradicts $\emptyset\ne S\subset K\cap\{\tau=t_*\}$. So $K=\emptyset$, and $\varphi\equiv\psi$.
\end{proof}

\begin{remark}[On Theorem~\ref{thm:mid}(b)]\label{rem:midH}
(1) \emph{Comparison.} For $n=2$, $\sym A=\sym\cof Dm$ (Lemma~\ref{lem:jacobi}), and Theorem~\ref{thm:mid}(b) is Theorem~\ref{thm:hyp}(a), that is, Proposition~\ref{prop:sum}(b). For $n\ge3$ it is new. Theorem~\ref{thm:hyp} needs a time function for $\sigma\sym A$, which for $n=3$ is $\sigma\sym\cof Dm+\frac\sigma3\cof H$ and so involves $D\varphi-D\psi$. Corollary~\ref{cor:linear} and Theorems~\ref{thm:axis} and~\ref{thm:degP} obtain such a time function from conditions on both maps. Theorem~\ref{thm:mid}(b) requires nothing of $D\varphi-D\psi$ beyond the regularity. In exchange it gives no stability estimate.

(2) \emph{The first slice.} The proof uses the hypothesis only on the first slice $S$, where $\sym A=\sym\cof Dm$ without any assumption. Since the position of $S$ is not known in advance, the hypothesis is imposed at every point of $\bar\Omega$. The energy identity is then applied only on a thin slab $\{t_*\le\tau<t_*+2\delta\}$, where $\sym A$ is close to $\sym\cof Dm$ by continuity; no global time function for $\sym A$ is needed.

(3) \emph{Near a degenerate linear map.} Combined with Theorem~\ref{thm:degP}, part~(b) gives uniqueness under conditions on the midpoint alone near every invertible $P\in\R^{3\times3}$ with $\det\sym P=0$ (Remark~\ref{rem:degP}(5)); for the quarter turn, with explicit constants, see Corollary~\ref{cor:midR}.

(4) \emph{Regularity.} As in Theorem~\ref{thm:hyp}, the proof needs $\operatorname{div}G$ to be bounded, hence $C^{1,1}$ maps. Whether Theorem~\ref{thm:mid}(b) holds for $C^1$ maps is open, as for Theorem~\ref{thm:hyp} (Remark~\ref{rem:energy}(1)).
\end{remark}

For a linear midpoint, Theorem~\ref{thm:mid} leaves two cases, which reduce to two scalar equations.

\begin{corollary}[Linear midpoint]\label{cor:linmid}
Let $n=3$, let $P\in\R^{3\times3}$ and $G_0=\sym\cof P$, and let $\varphi,\psi$ satisfy \eqref{eq:data} with $Dm=P$ in $\Omega$.
\begin{enumerate}
\item[(a)] If $G_0$ is positive semidefinite, $\Omega$ is a bounded open set and $\varphi,\psi\in C^1(\bar\Omega;\R^3)$, then $\varphi\equiv\psi$.
\item[(b)] If $G_0$ is nondegenerate, $\Omega$ is a bounded open set and $\varphi,\psi\in C^{1,1}(\bar\Omega;\R^3)$, then $\varphi\equiv\psi$.
\item[(c)] If $G_0$ is neither positive semidefinite nor nondegenerate, then either $G_0$ has exactly one positive and one negative eigenvalue, or $G_0=-\gamma\,e\otimes e$ with $\gamma>0$ and $|e|=1$. In both cases $\det\sym P\cdot\det P=\det G_0=0$; in the second, $P$ is singular.
\end{enumerate}
\end{corollary}

\begin{proof}
(a) is Theorem~\ref{thm:mid}(a). (b) By Lemma~\ref{lem:cof}(b), $G_0$ is not negative definite. If $G_0>0$, (a) applies. Otherwise $\sigma G_0$ has exactly one positive eigenvalue for $\sigma=1$ or $\sigma=-1$; if $\xi$ is a unit eigenvector for it, $\tau(x)=\xi\cdot x$ is a time function for $\sigma\sym\cof Dm=\sigma G_0$, and Theorem~\ref{thm:mid}(b) applies.

(c) Write $P=S+W$ with $S=\sym P$ and $W$ skew with axial vector $w$, so that $G_0=\cof S+w\otimes w$ and $\det G_0=\det S\cdot\det P$ (Lemma~\ref{lem:cof}(a)). Suppose that $G_0$ is singular and not positive semidefinite. If $S$ is nondegenerate, it is indefinite, since otherwise $\cof S>0$ and $G_0>0$. Hence $\cof S$ has exactly one positive and two negative eigenvalues (Lemma~\ref{lem:cof}(b)). As $w\otimes w\ge0$, the eigenvalues $\lambda_1\le\lambda_2\le\lambda_3$ of $G_0$ satisfy $\lambda_3\ge\lambda_3(\cof S)>0$ and, by Weyl's inequality for a rank-one perturbation, $\lambda_1\le\lambda_2(\cof S)<0$; with $\det G_0=0$, the signature is $(+,-,0)$. If $S$ is degenerate, then $\cof S=\gamma'\,e\otimes e$ for a unit eigenvector $e$ of $S$, because at most one product $s_js_k$ of eigenvalues of $S$ is nonzero (proof of Lemma~\ref{lem:cof}(b)), and $\gamma'<0$ because $G_0\not\ge0$. If $w$ is not parallel to $e$, the form $v\mapsto\gamma'(e\cdot v)^2+(w\cdot v)^2$ is indefinite on the plane spanned by $e$ and $w$ and vanishes on its orthogonal complement, so the signature is $(+,-,0)$. If $w=\omega e$, then $G_0=(\gamma'+\omega^2)\,e\otimes e$, and $G_0\not\ge0$ forces $\gamma'+\omega^2<0$. In this last case $\det P=\det S+w\cdot Sw=\omega^2\,e\cdot Se=0$.
\end{proof}

\begin{remark}[The two remaining cases]\label{rem:linmid}
Both cases in (c) occur. For $w=e_1$ and $S=\operatorname{diag}(1,-1,0)$, the matrix $P=S+W=\begin{pmatrix}1&0&0\\0&-1&-1\\0&1&0\end{pmatrix}$ is invertible with $\det\sym P=0$ and $\sym\cof P=\operatorname{diag}(1,0,-1)$; for $P=\begin{pmatrix}1&-\omega&0\\ \omega&-1&0\\0&0&0\end{pmatrix}$ with $|\omega|<1$, $\sym\cof P=(\omega^2-1)\,e_3\otimes e_3$. Pairs with the linear midpoint $Px+c$ have the form $Px+c\pm\frac12\nabla\chi$. For $n=3$ and symmetric $Y$ we have $\det(P+Y)-\det(P-Y)=2\big(G_0:Y+\det Y\big)$, so the two maps have the same data if and only if $G_0:D^2\chi+\frac14\det D^2\chi=0$ in $\Omega$ and $\nabla\chi=0$ on $\partial\Omega$. A linear change of variables replaces $G_0$ by a congruent matrix and multiplies the coefficient of the determinant by a positive constant. After such a change, and after multiplying $\chi$ by a positive constant, a distinct pair with a linear midpoint and $C^{1,1}$ regularity on a bounded open set exists, in the two cases of (c), if and only if one of the equations
\[
\partial_{11}\chi-\partial_{22}\chi+\tfrac14\det D^2\chi=0,\qquad\qquad -\partial_{33}\chi+\tfrac14\det D^2\chi=0
\]
has a nonconstant solution $\chi$ on a bounded open set with $\nabla\chi\in C^{1,1}(\bar\Omega)$ and $\nabla\chi=0$ on $\partial\Omega$. For real-analytic pairs with $\|D^2\chi\|$ small, both cases are excluded by Corollary~\ref{cor:analytic}(a), since $\sym\cof P\ne0$. Theorem~\ref{thm:degP} does not apply to them. Its hypothesis fails if $P$ is singular, which always happens in the second case of (c) and can happen in the first; otherwise the form $Q_x$ vanishes on $V=\ker G_0$, since $Dm=P$. The equations are invariant under $\chi\mapsto\mu^2\chi(\cdot/\mu)$ on $\mu\Omega$, so the size of $D^2\chi$ is not a matter of normalization.
\end{remark}
\section{The degenerate case}\label{sec:quarter}

Throughout this section $n=3$, and $R=\big(\begin{smallmatrix}J&0\\0&1\end{smallmatrix}\big)$ is the rotation by $90^\circ$ about $e_3$, so that $\det R=1$, $\cof R=R$ and $\sym\cof R=e_3\otimes e_3$. For $\varphi,\psi\in C^1(\bar\Omega;\R^3)$ with equal curls we write, as in Section~\ref{sec:mid}, $m=\frac12(\varphi+\psi)$ for the midpoint and $H=\frac12(D\varphi-D\psi)$, which is symmetric, and we use the identity $\sym A=\sym\cof Dm+\frac13\cof H$ of Lemma~\ref{lem:A3}. As in Section~\ref{subsec:deg}, $x=(x',x_3)$, and for a $3\times3$ matrix $N$ we write $N'$ for its upper left $2\times2$ block.

\begin{lemma}[Degenerate linear maps]\label{lem:degP}
Let $P\in\R^{3\times3}$ be invertible with $\det\sym P=0$. Let $S=\sym P$, let $w$ be the axial vector of $\skw P$, and let $G_0=\sym\cof P$ and $V=\ker G_0$. Then $w\cdot Sw=\det P\ne0$, and one of the following holds.
\begin{enumerate}
\item[(a)] $\operatorname{rank}S=2$. Let $s_1,s_2$ be the nonzero eigenvalues of $S$ and $k$ a unit vector with $Sk=0$. Then $G_0=s_1s_2\,k\otimes k+w\otimes w$, $w\notin\R k$, and $V=\R(k\times w)$; on $V^\perp=\operatorname{span}\{k,w\}$, $G_0$ is positive definite if $s_1s_2>0$ and indefinite if $s_1s_2<0$.
\item[(b)] $\operatorname{rank}S=1$. Then $G_0=w\otimes w$ and $V=w^\perp$.
\end{enumerate}
For $P=R$, case (b) holds with $w=e_3$.
\end{lemma}

\begin{proof}
By Lemma~\ref{lem:cof}(a), $G_0=\cof S+w\otimes w$ and $\det P=\det S+w\cdot Sw=w\cdot Sw$; so $w\cdot Sw\ne0$, and in particular $S\ne0$ and $w\ne0$. If $\operatorname{rank}S=2$, then, as in the proof of Lemma~\ref{lem:cof}(b), $\cof S$ has the eigenvalue $s_1s_2$ with eigenvector $k$ and the eigenvalue $0$ on $k^\perp$, so $\cof S=s_1s_2\,k\otimes k$. Since $k\cdot Sk=0\ne w\cdot Sw$, we have $w\notin\R k$. Hence $G_0v=s_1s_2(k\cdot v)k+(w\cdot v)w$ vanishes if and only if $k\cdot v=w\cdot v=0$, which gives $V$. On $\operatorname{span}\{k,w\}$, the form $v\mapsto s_1s_2(k\cdot v)^2+(w\cdot v)^2$ vanishes only at $v=0$ if $s_1s_2>0$; if $s_1s_2<0$, it is negative at the nonzero vectors of $\operatorname{span}\{k,w\}$ orthogonal to $w$ and positive at those orthogonal to $k$. If $\operatorname{rank}S=1$, all $2\times2$ minors of $S$ vanish, so $\cof S=0$ and $G_0=w\otimes w$. For $R$, $S=e_3\otimes e_3$ and $w=e_3$.
\end{proof}

Near such $P$, the type of \eqref{eq:lin} is decided on $V$, where $G_0$ vanishes, by the quadratic form of the cofactor matrix of the midpoint.

\begin{theorem}[Near a degenerate linear map]\label{thm:degP}
Let $P\in\R^{3\times3}$ be invertible with $\det\sym P=0$, let $G_0=\sym\cof P$ and $V=\ker G_0$ (Lemma~\ref{lem:degP}), let $d=\dim V$, let $\mu_0$ be the smallest modulus of a nonzero eigenvalue of $G_0$, and put
\[
c_P=2\|P\|+\tfrac43,\qquad \varepsilon_0=\min\Big\{1,\frac{\mu_0}{2c_P}\Big\},\qquad C_0=1+\frac{2c_P^2}{\mu_0}.
\]
Let $\Omega\subset\R^3$ be a bounded open set, $0<\varepsilon\le\varepsilon_0$ and $\delta\ge C_0\varepsilon^2$. Let $\varphi,\psi\in C^{1,1}(\bar\Omega;\R^3)$ satisfy \eqref{eq:data} and $\|D\varphi-P\|\le\varepsilon$, $\|D\psi-P\|\le\varepsilon$ on $\bar\Omega$, and for $x\in\bar\Omega$ let $Q_x$ be the quadratic form $v\mapsto v\cdot\cof Dm(x)\,v$ on $V$. Suppose that one of the following holds.
\begin{enumerate}
\item[(i)] $Q_x(v)\ge\delta|v|^2$ for all $x\in\bar\Omega$ and $v\in V$.
\item[(ii)] $Q_x(v)\le-\delta|v|^2$ for all $x\in\bar\Omega$ and $v\in V$.
\item[(iii)] $d=2$; at every $x\in\bar\Omega$ the form $Q_x$ has an eigenvalue $\ge\delta$; and there is $\tau\in C^{1,1}(\bar\Omega)$ with $\nabla\tau\in V\setminus\{0\}$ and $Q_x(\nabla\tau(x))\le-\delta|\nabla\tau(x)|^2$ for all $x\in\bar\Omega$.
\end{enumerate}
Then $\varphi\equiv\psi$. In case (i), if $G_0$ is positive semidefinite, it suffices that $\varphi,\psi\in C^1(\bar\Omega;\R^3)$.
\end{theorem}

\begin{proof}
Let $h=\varphi-\psi$ and $G=\sym A$. Since $Dm-P=\frac12(D\varphi-P)+\frac12(D\psi-P)$ and $H=\frac12(D\varphi-P)-\frac12(D\psi-P)$, we have $\|Dm-P\|\le\varepsilon$ and $\|H\|\le\varepsilon$. By \eqref{eq:A3} and Lemma~\ref{lem:cofbound},
\[
\|G-G_0\|\le\|\cof Dm-\cof P\|+\tfrac13\|\cof H\|\le2\|P\|\varepsilon+\varepsilon^2+\tfrac13\varepsilon^2=:\varepsilon_1\le c_P\varepsilon\le\tfrac{\mu_0}2 ,
\]
since $\varepsilon\le1$ and $\varepsilon\le\mu_0/(2c_P)$. At every point of $\bar\Omega$ we have the following.
\begin{enumerate}
\item[(1)] For $u\in V^\perp$ and $v\in V$, $|u\cdot Gv|=|u\cdot(G-G_0)v|\le\varepsilon_1|u||v|$.
\item[(2)] For $v\in V$, $|v\cdot Gv-Q_x(v)|=\frac13|v\cdot(\cof H)v|\le\frac13\varepsilon^2|v|^2$, by \eqref{eq:A3} and $\|\cof H\|\le\|H\|^2$.
\item[(3)] For $u\in V^\perp$, $|u\cdot Gu-u\cdot G_0u|\le\frac{\mu_0}2|u|^2$.
\end{enumerate}
We also use the following observation. If $U_1,U_2$ are subspaces with $u\cdot Gu\ge\alpha|u|^2$ for $u\in U_1$, $v\cdot Gv\ge\beta|v|^2$ for $v\in U_2$ and $|u\cdot Gv|\le\varepsilon_1|u||v|$ for $u\in U_1$, $v\in U_2$, where $\alpha,\beta>0$ and $\alpha\beta>\varepsilon_1^2$, then $G$ is positive definite on $U_1+U_2$, because $\alpha|u|^2-2\varepsilon_1|u||v|+\beta|v|^2>0$ unless $u=v=0$. We apply it with $\alpha=\mu_0/2$ and $\beta=\delta-\varepsilon^2/3$; then $\alpha\beta>\varepsilon_1^2$, since $\delta\ge C_0\varepsilon^2$ gives $\beta>2c_P^2\varepsilon^2/\mu_0\ge2\varepsilon_1^2/\mu_0$. By (2), $v\cdot Gv\ge\beta|v|^2$ on $V$ in case (i), $v\cdot Gv\le-\beta|v|^2$ on $V$ in case (ii), and, in case (iii), $v_+\cdot Gv_+\ge\beta$ for a unit eigenvector $v_+\in V$ of $Q_x$ with eigenvalue at least $\delta$.

\emph{The case $d=1$.} Let $v_0$ be a unit vector spanning $V$. Suppose first that $G_0$ is positive definite on $V^\perp$; then $G\ge\frac{\mu_0}2$ on $V^\perp$ by (3). In case (i), $G$ is positive definite on $V^\perp+V=\R^3$, by (1) and the observation. In case (ii), $G$ is positive definite on the plane $V^\perp$ and $v_0\cdot Gv_0<0$; by Lemma~\ref{lem:lorentz}(c), applied to $-G$ and $\xi=v_0$, the matrix $-G$ is nondegenerate with exactly one positive eigenvalue, and $\tau(x)=v_0\cdot x$ is a time function for $-G$. Suppose next that $G_0$ is indefinite on $V^\perp$, and let $u_\pm\in V^\perp$ be unit eigenvectors of $G_0$ with $\pm u_\pm\cdot G_0u_\pm\ge\mu_0$, so that $\pm u_\pm\cdot Gu_\pm\ge\frac{\mu_0}2$ by (3). In case (i), $G$ is positive definite on the plane $\operatorname{span}\{u_+,v_0\}$ and $u_-\cdot Gu_-<0$, so $\tau(x)=u_-\cdot x$ is a time function for $-G$ by Lemma~\ref{lem:lorentz}(c). In case (ii), the observation applied to $-G$ shows that $G$ is negative definite on $\operatorname{span}\{u_-,v_0\}$, and $u_+\cdot Gu_+>0$, so $\tau(x)=u_+\cdot x$ is a time function for $G$.

\emph{The case $d=2$.} Here $G_0=w\otimes w$, $\mu_0=|w|^2$ and $V=w^\perp$; let $\hat w=w/|w|$, so that $\hat w\cdot G\hat w\ge\frac{\mu_0}2$ by (3). In case (i), $G$ is positive definite on $\R\hat w+V=\R^3$. In case (ii), $G$ is negative definite on the plane $V$ and $\hat w\cdot G\hat w>0$, so $\tau(x)=\hat w\cdot x$ is a time function for $G$. In case (iii), $G$ is positive definite on the plane $\operatorname{span}\{\hat w,v_+\}$, and by (2), $\nabla\tau\cdot G\nabla\tau\le(-\delta+\frac13\varepsilon^2)|\nabla\tau|^2<0$; by Lemma~\ref{lem:lorentz}(c), applied to $-G$ and $\xi=\nabla\tau(x)$, the function $\tau$ is a time function for $-G$.

In every case, either $G$ is positive definite on $\bar\Omega$, and \eqref{eq:identity} with $r=0$ gives $\int_\Omega h\cdot Gh\,dx=0$, hence $h\equiv0$; or Theorem~\ref{thm:hyp}(a) applies with $\sigma=1$ or $\sigma=-1$. The first alternative occurs exactly in case (i) with $G_0$ positive semidefinite, and it needs only $\varphi,\psi\in C^1(\bar\Omega;\R^3)$.
\end{proof}

For $P=R$ the form $Q_x$ is expressed through the matrix $S'$ of \eqref{eq:Sprime}, and Theorem~\ref{thm:degP} becomes the following statement.

\begin{corollary}[Near the quarter turn]\label{cor:quarter}
Let $\Omega\subset\R^3$ be a bounded open set, $0<\varepsilon\le\frac1{29}$ and $\delta\ge29\varepsilon^2$. Let $\varphi,\psi\in C^{1,1}(\bar\Omega;\R^3)$ satisfy \eqref{eq:data} and $\|D\varphi-R\|\le\varepsilon$, $\|D\psi-R\|\le\varepsilon$ on $\bar\Omega$, and let $S'$ be given by \eqref{eq:Sprime}. Suppose that one of the following holds.
\begin{enumerate}
\item[(i)] $S'\ge\delta I$ on $\bar\Omega$.
\item[(ii)] $S'\le-\delta I$ on $\bar\Omega$.
\item[(iii)] At every point of $\bar\Omega$, $S'$ has an eigenvalue $\ge\delta$; and there is $\tau\in C^{1,1}(\bar\Omega)$ with $\partial_3\tau=0$, $\nabla'\tau\ne0$ and $\nabla'\tau^\perp\cdot S'\,\nabla'\tau^\perp\le-\delta|\nabla'\tau|^2$ on $\bar\Omega$, where $\nabla'\tau=(\partial_1\tau,\partial_2\tau)$; for instance $S'_{22}\le-\delta$ on $\bar\Omega$, with $\tau=x_1$.
\end{enumerate}
Then $\varphi\equiv\psi$. In case (i) it suffices that $\varphi,\psi\in C^1(\bar\Omega;\R^3)$.
\end{corollary}

\begin{proof}
For $P=R$, Lemma~\ref{lem:degP}(b) gives $G_0=e_3\otimes e_3$, $V=\{v_3=0\}$, $d=2$ and $\mu_0=1$; with $\|R\|=1$ we get $c_P=\frac{10}3$, $\varepsilon_0=\frac3{20}$ and $C_0=\frac{209}9$, and $\varepsilon\le\frac1{29}<\varepsilon_0$. Let $E=Dm-R$, so that $\|E\|\le\varepsilon$. By Lemma~\ref{lem:cof}(c) with $N=Dm$, $N'=J+E'$, $\ell=(E_{13},E_{23})$, $a'=(E_{31},E_{32})$ and $a_3=1+E_{33}$, and since $\cof(J+E')=J+JE'J^\top$ and $v'\cdot Jv'=0$, for $v=(v',0)\in V$
\[
Q_x(v)=a_3\,v'\cdot JE'J^\top v'-(J\ell\cdot v')(Ja'\cdot v')=a_3\,v'^\perp\cdot S'v'^\perp-(J\ell\cdot v')(Ja'\cdot v'),
\]
where $S'=\sym E'$ because $\sym J=0$. As $|\ell|,|a'|\le\|E\|\le\varepsilon$ and $|a_3-1|\le\varepsilon$, we obtain $|Q_x(v)-a_3\,v'^\perp\cdot S'v'^\perp|\le\varepsilon^2|v|^2$. Put $\delta'=(1-\varepsilon)\delta-\varepsilon^2$; then $\delta'\ge\big(29(1-\varepsilon)-1\big)\varepsilon^2\ge\frac{209}9\varepsilon^2=C_0\varepsilon^2$, because $\varepsilon\le\frac3{20}$. In case (i), $Q_x(v)\ge(a_3\delta-\varepsilon^2)|v|^2\ge\delta'|v|^2$; in case (ii), likewise $Q_x(v)\le-\delta'|v|^2$. In case (iii), if $v_1$ is a unit eigenvector of $S'(x)$ with eigenvalue at least $\delta$ and $v'=J^\top v_1$, so that $v'^\perp=v_1$, then $Q_x(v)\ge\delta'$, so $Q_x$ has an eigenvalue at least $\delta'$; and $\nabla\tau=(\nabla'\tau,0)\in V$ satisfies $Q_x(\nabla\tau)\le-\delta'|\nabla\tau|^2$. Theorem~\ref{thm:degP} with $\delta'$ in place of $\delta$ gives $\varphi\equiv\psi$, and in case (i), $G_0$ is positive semidefinite.
\end{proof}

The estimates in these two proofs are pointwise, and they also give the type of \eqref{eq:lin} at each point.

\begin{lemma}[The type near the quarter turn]\label{lem:typeR}
Let $\Omega\subset\R^3$ be a bounded open set, let $\varphi,\psi\in C^1(\bar\Omega;\R^3)$ and $0<\varepsilon\le\frac1{29}$, and let $x\in\bar\Omega$ be a point at which $\curl\varphi(x)=\curl\psi(x)$, $\|D\varphi(x)-R\|\le\varepsilon$ and $\|D\psi(x)-R\|\le\varepsilon$. If both eigenvalues of $S'(x)$, with $S'$ as in \eqref{eq:Sprime}, have modulus at least $29\varepsilon^2$, then $\sym A(x)$ is nondegenerate, and it has one more positive eigenvalue than $S'(x)$.
\end{lemma}

\begin{proof}
Let $G=\sym A(x)$, $V=\{v\in\R^3:v_3=0\}$ and $E=Dm(x)-R$. For $P=R$ we have $G_0=e_3\otimes e_3$ and $\mu_0=1$, and the estimates in the proofs of Theorem~\ref{thm:degP} and Corollary~\ref{cor:quarter} hold at $x$. With $\varepsilon_1=2\varepsilon+\frac43\varepsilon^2\le\frac{10}3\varepsilon\le\frac12$, they give $\|G-e_3\otimes e_3\|\le\varepsilon_1$, hence $e_3\cdot Ge_3\ge\frac12$ and $|e_3\cdot Gv|\le\varepsilon_1|v|$ for $v\in V$. With $a_3=1+E_{33}\ge1-\varepsilon$, we also have
\[
\big|v\cdot Gv-a_3\,v'^\perp\cdot S'v'^\perp\big|\le\tfrac43\varepsilon^2|v|^2\qquad\text{for }v=(v',0)\in V,
\]
by (2) in the proof of Theorem~\ref{thm:degP} and the estimate for $Q_x$ in the proof of Corollary~\ref{cor:quarter}. Let $s_1,s_2$ be the eigenvalues of $S'(x)$. Since $v\mapsto v'^\perp$ is an isometry of $V$ onto $\R^2$, the quadratic form $v\mapsto a_3\,v'^\perp\cdot S'v'^\perp$ on $V$ has the eigenvalues $a_3s_1$ and $a_3s_2$, whose moduli are at least $29(1-\varepsilon)\varepsilon^2$. By Weyl's inequality, the restriction of the form $v\mapsto v\cdot Gv$ to $V$ has eigenvalues with the signs of $s_1$ and $s_2$ and with moduli at least $\beta=29(1-\varepsilon)\varepsilon^2-\frac43\varepsilon^2$, and $\beta>2\varepsilon_1^2$. Let $V_+$ and $V_-$ be the spans of its eigenvectors with positive and with negative eigenvalues. Then $v\cdot Gv\ge\beta|v|^2$ on $V_+$ and $v\cdot Gv\le-\beta|v|^2$ on $V_-$, and the observation in the proof of Theorem~\ref{thm:degP}, with $\alpha=\frac12$, shows that $G$ is positive definite on $\R e_3+V_+$. Since $G$ is also negative definite on $V_-$ and $\dim(\R e_3+V_+)+\dim V_-=3$, the matrix $G$ is nondegenerate with exactly $1+\dim V_+$ positive eigenvalues, and $\dim V_+$ is the number of positive eigenvalues of $S'(x)$.
\end{proof}

The proofs of Theorem~\ref{thm:degP} and Corollary~\ref{cor:quarter} use the closeness of both maps to $P$ only to bound the term $\frac13\cof H$ in $\sym A$. With Theorem~\ref{thm:mid} this term can be avoided, and a condition on the midpoint suffices.

\begin{corollary}[Near the quarter turn: conditions on the midpoint]\label{cor:midR}
Let $0<\varepsilon<1$. Let $\Omega\subset\R^3$ be a bounded open set, let $\varphi,\psi\in C^1(\bar\Omega;\R^3)$ satisfy \eqref{eq:data} and $\|Dm-R\|\le\varepsilon$ on $\bar\Omega$, and let $S'$ be given by \eqref{eq:Sprime}.
\begin{enumerate}
\item[(a)] If $S'\ge\frac{\varepsilon^2}{1-\varepsilon}I$ on $\bar\Omega$, then $\varphi\equiv\psi$.
\item[(b)] Let $\varphi,\psi\in C^{1,1}(\bar\Omega;\R^3)$. If $S'$ is negative definite on $\bar\Omega$, or if (iii) of Corollary~\ref{cor:quarter} holds with some $\delta>\frac{\varepsilon^2}{1-\varepsilon}$, then $\varphi\equiv\psi$.
\end{enumerate}
No condition is imposed on $D\varphi-D\psi$.
\end{corollary}

\begin{proof}
Fix $x\in\bar\Omega$, and let $N=Dm(x)$, $E=N-R$ and $G_m=\sym\cof N$; thus $\|E\|\le\varepsilon$. Since $\|R^\top E\|<1$, the matrices $I+tR^\top E$, $t\in[0,1]$, are invertible, and $\det N=\det(I+R^\top E)>0$. Write $\sym N=\big(\begin{smallmatrix}S'&b\\ b^\top&a_3\end{smallmatrix}\big)$ with $a_3=1+E_{33}\ge1-\varepsilon$ and $|b|\le\|E\|\le\varepsilon$. With $L=\big(\begin{smallmatrix}I&-b/a_3\\0&1\end{smallmatrix}\big)$,
\begin{equation}\label{eq:midR1}
L\,(\sym N)\,L^\top=\begin{pmatrix}S'-b\otimes b/a_3&0\\0&a_3\end{pmatrix},\qquad 0\le b\otimes b/a_3\le\frac{\varepsilon^2}{1-\varepsilon}\,I ,
\end{equation}
so $\sym N$ has the inertia of $S'-b\otimes b/a_3$ together with one positive eigenvalue.

(a) By \eqref{eq:midR1}, $\sym Dm$ is positive semidefinite on $\bar\Omega$, and Theorem~\ref{thm:mid}(a), case (ii), gives $\varphi\equiv\psi$.

(b) If $S'(x)$ is negative definite, so is $S'-b\otimes b/a_3$. Then $\sym N$ is nondegenerate with one positive and two negative eigenvalues, so $\det\sym N\cdot\det N>0$, and by Lemma~\ref{lem:cof}(b), $G_m$ is nondegenerate with exactly one positive eigenvalue. Its last diagonal entry is $\det(J+E')$ (Lemma~\ref{lem:cof}(c)), which is positive, as for $\det N$, because $\|J^\top E'\|\le\varepsilon<1$. So $\tau(x)=x_3$ is a time function for $\sym\cof Dm$. In case (iii), $S'(x)$ has an eigenvalue at least $\delta$ and, by the condition on $\tau$, an eigenvalue at most $-\delta$. Since $\delta>\varepsilon^2/(1-\varepsilon)$, the matrix $S'-b\otimes b/a_3$ then has a positive and a negative eigenvalue. Hence $\sym N$ has two positive eigenvalues and one negative, so $\det\sym N\cdot\det N<0$, and by Lemma~\ref{lem:cof}(b), $-G_m$ is nondegenerate with exactly one positive eigenvalue. The estimate for $Q_x$ in the proof of Corollary~\ref{cor:quarter} uses only $\|Dm-R\|\le\varepsilon$, and since $v\cdot G_mv=Q_x(v)$ for $v\in V=\{v_3=0\}$, it gives, for $\nabla\tau(x)=(\nabla'\tau(x),0)$,
\[
\nabla\tau\cdot G_m\nabla\tau\le\big(-a_3\delta+\varepsilon^2\big)|\nabla\tau|^2\le\big(-(1-\varepsilon)\delta+\varepsilon^2\big)|\nabla\tau|^2<0 .
\]
So $\tau$ is a time function for $-\sym\cof Dm$. In both cases Theorem~\ref{thm:mid}(b) gives $\varphi\equiv\psi$.
\end{proof}

If $\|D\varphi-R\|\le\varepsilon$ and $\|D\psi-R\|\le\varepsilon$, then $\|Dm-R\|\le\varepsilon$, and $29\varepsilon^2>\varepsilon^2/(1-\varepsilon)$ for $\varepsilon\le\frac1{29}$. Corollary~\ref{cor:midR} therefore contains Corollary~\ref{cor:quarter}. Its part (a), and with it Corollary~\ref{cor:quarter}(i), is an instance of Theorem~\ref{thm:mid}(a) for a midpoint with semidefinite symmetric part, and in case (ii) no lower bound on the eigenvalues of $-S'$ is needed. Since the eigenvalues of $S'$ have modulus at most $\|Dm-R\|\le\varepsilon$, the hypothesis of (a) can hold only if $\varepsilon\le\frac12$, and (iii) with $\delta>\frac{\varepsilon^2}{1-\varepsilon}$ only if $\varepsilon<\frac12$. For $\frac12<\varepsilon<1$, only the case of negative definite $S'$ remains. The threshold of order $\varepsilon^2$ cannot be dropped in (a) for the pointwise conclusion, since for $\varepsilon=\frac1{10}$ there are $E$ with $\|E\|\le\varepsilon$, $S'=0.003\,I$ and $\sym(R+E)$ not positive semidefinite.

\begin{remark}[On Theorem~\ref{thm:degP} and Corollaries~\ref{cor:quarter} and~\ref{cor:midR}]\label{rem:degP}
(1) \emph{Orders of magnitude.} Since $v\cdot(\cof P)v=v\cdot G_0v=0$ for $v\in V$, the form $Q_x$ is of first order in $Dm-P$, while the terms neglected in $\sym A$ are of second order; this explains the hypothesis $\delta\gg\varepsilon^2$. The constants are not optimized, and the hypotheses can restrict $\varepsilon$ more than the statements do. By Lemma~\ref{lem:cofbound}, $|Q_x(v)|=|v\cdot(\cof Dm-\cof P)v|\le(2\|P\|\varepsilon+\varepsilon^2)|v|^2$ for $v\in V$, so each of (i), (ii) and (iii) in Theorem~\ref{thm:degP} can hold only if $C_0\varepsilon^2\le2\|P\|\varepsilon+\varepsilon^2$, that is, if $\varepsilon\le\|P\|\mu_0/c_P^2$. This bound is smaller than $\varepsilon_0$ when $\|P\|\mu_0<c_P^2$; for $P=R$ it means $\varepsilon\le\frac9{100}$, while $\varepsilon_0=\frac3{20}$. For $P=R$ the eigenvalues of $S'$ have modulus at most $\|Dm-R\|\le\varepsilon$, so the hypotheses of Corollary~\ref{cor:quarter} and of Lemma~\ref{lem:typeR} can hold only if $29\varepsilon^2\le\varepsilon$. For this reason both assume $\varepsilon\le\frac1{29}$, while the proofs use only $\varepsilon\le\frac3{20}$. For real-analytic maps, Corollary~\ref{cor:analytic}(a) applies near every such $P$, because $\sym\cof P\ne0$.

(2) \emph{Case (iii) needs a global time function.} In case (iii) the pointwise condition does not by itself provide $\tau$. The vectors $\nabla'\tau^\perp$ must lie in the negative cone of $S'$, and since $\nabla'\tau^\perp=J\nabla'\tau$ is a Hamiltonian field, this is a global condition. For example, let $\Omega=\{x:1<|x'|<2,\ 0<x_3<1\}$, let $\Phi(x')=\delta\big(4|x'|-\frac12|x'|^2\big)$ and $m=(Jx'+\nabla'\Phi(x'),x_3)$. Then $S'=D'^2\Phi$ has the eigenvalue $-\delta$ in the radial direction and the eigenvalue $\delta(4-|x'|)/|x'|\in[\delta,3\delta]$ in the tangential direction. So the condition $\nabla'\tau^\perp\cdot S'\nabla'\tau^\perp\le-\delta|\nabla'\tau|^2$ forces $\nabla'\tau^\perp$ to be radial, that is, $\nabla'\tau$ to be tangential and nonvanishing on every circle $\{|x'|=\rho\}\times\{x_3\}$, which is impossible, because the integral of $\nabla'\tau$ along such a circle would not vanish. With $\Phi(x')=\delta\big(\frac12|x'|^2-4|x'|\big)$ instead, the radial eigenvalue is $\delta$, the tangential one is $\delta(|x'|-4)/|x'|\in[-3\delta,-\delta]$, and $\tau=|x'|$ is admissible. %
Another uncovered regime is the one in which $\det S'$ changes sign; there \eqref{eq:lin} is in general of mixed type (Lemma~\ref{lem:typeR}).

(3) \emph{The two examples as midpoints.} These examples prescribe only the midpoint. Since $Dm$ is block diagonal with the blocks $J+D'^2\Phi$ and $1$, Lemmas~\ref{lem:cof}(c) and~\ref{lem:2d} show that $\sym\cof Dm$ has the eigenvalues $\Phi'/\rho$, $\Phi''$ and $1+\Phi'\Phi''/\rho$ in the radial, tangential and vertical directions, where $\Phi$ is regarded as a function of $\rho=|x'|$. Compared with $S'=D'^2\Phi$, the radial and the tangential eigenvalue are exchanged. Let $\delta<1/\sqrt3$. In the second example, $-\sym\cof Dm$ is then nondegenerate with exactly one positive eigenvalue, $\delta(4-\rho)/\rho$, in the radial direction, and $\tau=|x'|$ is a time function for it. So Theorem~\ref{thm:mid}(b) excludes distinct $C^{1,1}$ pairs with equal data and this midpoint. For $\delta<\frac1{12}$, so does Corollary~\ref{cor:midR}(b), through (iii) of Corollary~\ref{cor:quarter} with $\tau=|x'|$ and $\varepsilon=3\delta$, since $\|Dm-R\|=\delta(4-\rho)/\rho\le3\delta$ on $\bar\Omega$. In the first example, $\sym\cof Dm$ has two positive eigenvalues, and $-\sym\cof Dm$ has its only positive eigenvalue in the tangential direction. A time function for it would therefore have a tangential derivative without zeros on the circles in (2), which is impossible, as shown there. So Theorem~\ref{thm:mid}(b) does not apply; nor does Theorem~\ref{thm:mid}(a), since $\sym Dm$ is indefinite and $\sym\cof Dm$ has the eigenvalue $\Phi''=-\delta$; nor, by (2), does Corollary~\ref{cor:midR}. We do not know whether there are distinct $C^\infty$ pairs with equal data and this midpoint. Distinct real-analytic pairs with equal data and either midpoint are excluded by Theorem~\ref{thm:bv}(a). On the face $\{x_3=1\}$, where $\nu=e_3$ and both maps equal $m$, Lemma~\ref{lem:bdryA}(b),(c) gives $\nu\cdot\cof D\psi\,\nu=\det[\partial_1m,\partial_2m,e_3]=\det(J+D'^2\Phi)=1+\Phi'\Phi''/\rho\ge1-3\delta^2>0$. In the plane, for either choice of $\Phi$, two maps of class $C^1$ on the closed annulus $\{1\le|x|\le2\}$ with equal data and the midpoint $Jx+\nabla\Phi(x)$ coincide, because there $\sym A=\cof D^2\Phi$ depends only on the midpoint, its eigenvalue $\Phi'/\rho$ in the radial direction does not vanish, and Remark~\ref{rem:analytic}(3) applies with $\tau=|x|$.

(4) \emph{Other quarter turns.} If $O$ is orthogonal, the maps $O^\top\varphi(Ox)$ and $O^\top\psi(Ox)$ satisfy \eqref{eq:data} on $O^\top\Omega$ whenever $\varphi,\psi$ do on $\Omega$, so Corollaries~\ref{cor:quarter} and~\ref{cor:midR} apply near every rotation by $90^\circ$, with $S'$ computed in an orthonormal frame in which the rotation has the matrix $R$.

(5) \emph{Conditions on the midpoint near $P$.} Theorem~\ref{thm:degP} also holds with the hypotheses $\|D\varphi-P\|\le\varepsilon$ and $\|D\psi-P\|\le\varepsilon$ replaced by $\|Dm-P\|\le\varepsilon$ on $\bar\Omega$, for $C^{1,1}$ maps, and for $C^1$ maps in case~(i) with $G_0$ positive semidefinite. Indeed, $G_m=\sym\cof Dm$ satisfies (1) and (3) of its proof with $\varepsilon_1$ replaced by $2\|P\|\varepsilon+\varepsilon^2\le c_P\varepsilon$, by Lemma~\ref{lem:cofbound}, and $v\cdot G_mv=Q_x(v)$ for $v\in V$, in place of (2). So the proof, with $G_m$ in place of $G$ and $\beta=\delta$, shows that $G_m$ is positive definite on $\bar\Omega$ in case~(i) with $G_0$ positive semidefinite, or that $\sigma G_m$ has a time function for some $\sigma\in\{1,-1\}$ in all other cases. Theorem~\ref{thm:mid} then applies. Corollary~\ref{cor:midR} is the case $P=R$, with better constants.
\end{remark}

The fully degenerate case $S'\equiv0$ is not covered by Corollary~\ref{cor:quarter}. It has the following description.

\begin{lemma}[Vanishing $S'$]\label{lem:Szero}
Let $\Omega\subset\R^3$ be open and let $m'\in C^1(\Omega;\R^2)$ satisfy $\sym D'm'=0$ in $\Omega$. Let $t\in\R$, and let $\omega$ be a connected component of the open set $\{x'\in\R^2:(x',t)\in\Omega\}$. Then there are $\lambda\in\R$ and $c\in\R^2$ with $m'(x',t)=\lambda Jx'+c$ for all $x'\in\omega$.
\end{lemma}

\begin{proof}
The map $x'\mapsto m'(x',t)$ belongs to $C^1(\omega;\R^2)$ and has a skew-symmetric Jacobian matrix. So $\partial_1m_1=\partial_2m_2=0$ and $D'm'=\theta J$ on $\omega\times\{t\}$, where $\theta=\partial_1m_2=-\partial_2m_1$ is continuous. In the sense of distributions on $\omega$, $\partial_1\theta=-\partial_2\partial_1m_1=0$ and $\partial_2\theta=\partial_1\partial_2m_2=0$, so $\theta$ equals a constant $\lambda$ on the connected open set $\omega$. Hence $x'\mapsto m'(x',t)-\lambda Jx'$ has vanishing derivative on $\omega$, and it is constant there.
\end{proof}

The constants may depend on $t$ and on $\omega$. For instance, $m'(x)=\lambda(x_3)Jx'+c(x_3)$ has $S'\equiv0$ for all $\lambda\in C^1(\R)$ and $c\in C^1(\R;\R^2)$; and if $\Omega$ is the union of two balls with disjoint closures, centred on the $x_1$-axis, $m'$ can equal $Jx'$ on one ball and $0$ on the other. The next result concerns midpoints for which the constants are the same for all sections and components.

\begin{proposition}[Midpoint with a quarter turn in the horizontal variables]\label{prop:quarter}
Let $\Omega\subset\R^3$ be a bounded open set, and let $\varphi,\psi\in C^1(\bar\Omega;\R^3)$ satisfy \eqref{eq:data} and, for some constants $\lambda\in\R$ and $c\in\R^2$, $m'(x)=\lambda Jx'+c$ in $\Omega$, where $m'=(m_1,m_2)$. Then $\varphi\equiv\psi$ in each of the following cases:
\begin{enumerate}
\item[(a)] the common Jacobian determinant does not change sign in $\Omega$ and its zero set has empty interior;
\item[(b)] $\lambda^2+\det H'>0$ on $\bar\Omega$; this holds in particular if $\lambda\ne0$ and $\|D\varphi-D\psi\|<2|\lambda|$ on $\bar\Omega$.
\end{enumerate}
No condition is imposed on $m_3$.
\end{proposition}

\begin{proof}
Let $v=\frac12(\varphi-\psi)$. Then $v\in C^1(\bar\Omega;\R^3)$, $v=0$ on $\partial\Omega$, and $H=Dv$ is symmetric. Let $u=v_3$; since $H$ is symmetric, $\nabla u=He_3=\partial_3v$. Put $f=\det D\varphi=\det D\psi$, $g=\nabla m_3$ and
\[
W=\lambda^2e_3+\lambda\,g\times e_3+(\cof H)\,e_3\in C^0(\bar\Omega;\R^3).
\]

\emph{Step 1: two pointwise identities.} The rows of $Dm$ are $(0,-\lambda,0)$, $(\lambda,0,0)$ and $g^\top$, so
\[
\cof Dm=\begin{pmatrix}0&-\lambda g_3&\lambda g_2\\ \lambda g_3&0&-\lambda g_1\\ 0&0&\lambda^2\end{pmatrix},\qquad \det Dm=\lambda^2g_3 .
\]
Since $H$ is symmetric, this gives $\cof Dm:H=\lambda(g\times e_3)\cdot He_3+\lambda^2e_3\cdot He_3$ and $Dm:\cof H=g\cdot(\cof H)e_3$, and the expansion along the third column gives $\det H=He_3\cdot(\cof H)e_3$. With $\det(Dm\pm H)=\det Dm\pm\cof Dm:H+Dm:\cof H\pm\det H$, the expansion used in the proof of Lemma~\ref{lem:cof}(a), and $g\cdot(g\times e_3)=0$, we obtain in $\Omega$
\[
W\cdot\nabla u=\tfrac12\big(\det D\varphi-\det D\psi\big)=0,\qquad W\cdot\nabla m_3=\tfrac12\big(\det D\varphi+\det D\psi\big)=f .
\]

\emph{Step 2: $W$ is weakly divergence free.} Let $\zeta\in C^1(\bar\Omega)$ vanish on $\partial\Omega$. Then $\int_\Omega W\cdot\nabla\zeta\,dx=0$. Indeed, $\int_\Omega\partial_3\zeta\,dx=0$ by Lemma~\ref{lem:ext} applied to $\zeta e_3$. The vector $g\times e_3$ is the third row of $\cof D\Theta$ for $\Theta=(m_3,x_3,0)\in C^1(\bar\Omega;\R^3)$, because the third row of the cofactor matrix of a $3\times3$ matrix is the cross product of its first two rows. Hence $\int_\Omega(g\times e_3)\cdot\nabla\zeta\,dx=\int_\Omega\cof D\Theta:D(\zeta e_3)\,dx=0$ by Lemma~\ref{lem:piola}. Finally, $\cof H$ is symmetric, so $(\cof H)e_3$ is the third row of $\cof Dv$, and $\int_\Omega(\cof H)e_3\cdot\nabla\zeta\,dx=\int_\Omega\cof Dv:D(\zeta e_3)\,dx=0$, again by Lemma~\ref{lem:piola}.

\emph{Step 3: case (a), a conserved quantity.} The function $\zeta=u^2m_3$ belongs to $C^1(\bar\Omega)$ and vanishes on $\partial\Omega$, because $u$ does. By Steps~1 and~2,
\[
0=\int_\Omega W\cdot\nabla\zeta\,dx=\int_\Omega\big(2u\,m_3\,W\cdot\nabla u+u^2\,W\cdot\nabla m_3\big)\,dx=\int_\Omega u^2f\,dx .
\]
Since $f$ does not change sign, $u^2f=0$ in $\Omega$, so $u=0$ on the open set $\{f\ne0\}$, which is dense in $\Omega$. By continuity, $u\equiv0$.

\emph{Step 3$'$: case (b), the integral curves of $W$.} The third component of $W$ is $W_3=\lambda^2+(\cof H)_{33}=\lambda^2+\det H'$ by Lemma~\ref{lem:cof}(c), so by hypothesis and compactness $W_3\ge c_0>0$ on $\bar\Omega$. %
Since $W$ is only continuous, we approximate it. By the Weierstrass approximation theorem there are polynomial vector fields $W_k$ on $\R^3$ with $\sup_{\bar\Omega}|W_k-W|\le1/k$, and for $k\ge2/c_0$ we have $(W_k)_3\ge c_0/2$ on $\bar\Omega$. Fix $x\in\Omega$ and let $\gamma_k$ be the maximal solution of $\gamma_k'=W_k(\gamma_k)$, $\gamma_k(0)=x$. Let $T_k=\inf\{t\le0:\gamma_k(s)\in\Omega\text{ for all }s\in(t,0]\}$. For $s\in(T_k,0]$ we have $(\gamma_k)_3'(s)\ge c_0/2$, hence $(\gamma_k)_3(s)\le x_3-c_0|s|/2$, and since $\gamma_k(s)\in\Omega$ this gives $|T_k|\le2\diam\Omega/c_0$. On $(T_k,0]$ the solution stays in the compact set $\bar\Omega$, so it extends to $T_k$, and $\gamma_k(T_k)\in\partial\Omega$. If $\gamma_k(T_k)$ were in $\Omega$, then $\gamma_k(s)\in\Omega$ for $s$ slightly below $T_k$ as well, contradicting the definition of $T_k$. On $(T_k,0]$ the chain rule and Step~1 give
\[
\frac{d}{ds}\,u(\gamma_k(s))=\nabla u(\gamma_k(s))\cdot W_k(\gamma_k(s))=\nabla u(\gamma_k(s))\cdot\big(W_k-W\big)(\gamma_k(s)),
\]
so $|u(x)-u(\gamma_k(T_k))|\le\|\nabla u\|_{L^\infty(\Omega)}\,|T_k|/k\le2\diam\Omega\,\|\nabla u\|_{L^\infty(\Omega)}/(c_0k)$. Here $u(\gamma_k(T_k))=0$ because $u\in C^1(\bar\Omega)$ vanishes on $\partial\Omega$; letting $k\to\infty$ gives $u(x)=0$. Thus $u\equiv0$ in $\Omega$. Finally, if $\|D\varphi-D\psi\|<2|\lambda|$ on $\bar\Omega$, then $\|H'\|\le\|H\|<|\lambda|$, and $\det H'\ge-\|H'\|^2>-\lambda^2$, since $\det H'$ is the product of the two eigenvalues of the symmetric matrix $H'$.

\emph{Step 4: conclusion.} In both cases $u\equiv0$, so $\partial_3v=\nabla u=0$ in $\Omega$, and $v$ is constant on every vertical segment contained in $\Omega$. For $x\in\Omega$, the connected component of $\{x+se_3:s\in\R\}\cap\Omega$ containing $x$ is a bounded open segment, whose endpoints lie on $\partial\Omega$. By continuity, $v(x)$ equals the value of $v$ at an endpoint, which is $0$. So $\varphi\equiv\psi$.
\end{proof}

\begin{remark}[On Proposition~\ref{prop:quarter}]\label{rem:quarter}
(1) \emph{Where the argument stops.} The exact form of $m'$ is used in Step~1, and the constancy of $\lambda$ also in Step~2, where $\lambda^2e_3$ and $\lambda\,g\times e_3$ must be weakly divergence free. In general, $\cof Dm:H=\sum_{i=1}^3(\cof Dm)^\top e_i\cdot\nabla v_i$, and only the term $i=3$ involves $\nabla u=\nabla v_3$. For a general horizontal part $m'$, the terms $i=1,2$ contain the horizontal entries $\partial_jv_i$, $i,j\le2$, of $H$, which are not controlled by $u$; we do not know how to close the argument. %
Near the quarter turn, the following results apply to pairs of finite regularity: Corollaries~\ref{cor:quarter} and~\ref{cor:midR}, Proposition~\ref{prop:quarter}, Theorem~\ref{thm:mid}(a) for midpoints $Rx+c$ (Remark~\ref{rem:midE}(3)), Theorem~\ref{thm:mid}(b) (which covers more midpoints than Corollary~\ref{cor:midR}(b), see Remark~\ref{rem:degP}(3)), Corollary~\ref{cor:linear}, near rotations by angles slightly larger than $\pi/2$, and Theorem~\ref{thm:main}, near rotations by angles slightly smaller than $\pi/2$. They cover different sets of pairs, which together do not exhaust a neighbourhood of $R$; for real-analytic pairs, Corollary~\ref{cor:analytic}(a) does.

(2) \emph{Constructions excluded.} In even dimensions, the reflection pairs $Kx\mp\nabla u$ of Theorem~\ref{thm:nonuniq}(a) have the linear midpoint $Kx$. In $\R^3$, the analogous pairs with a quarter turn in the horizontal variables are excluded. If two maps satisfying \eqref{eq:data} differ only inside an open set $\Omega'\subset\Omega$ on which the horizontal part of their midpoint is $\lambda Jx'$ plus a constant, and if either their Jacobian determinant does not change sign and vanishes only on a set with empty interior, or $\|D\varphi-D\psi\|<2|\lambda|$ on $\bar\Omega'$, then Proposition~\ref{prop:quarter} on $\Omega'$ shows that they coincide. A counterexample of this form would therefore need a Jacobian determinant that changes sign or vanishes on an open set, and $\det H'\le-\lambda^2$ somewhere on $\bar\Omega'$, so that the two Jacobian matrices differ by at least $2|\lambda|$ there. The odd-dimensional counterexamples of Theorem~\ref{thm:nonuniq} are obtained differently, by lifting (Section~\ref{subsec:lift}), and their midpoints are not of this form (Remark~\ref{rem:lifted}(3)).
\end{remark}

\section{Open problems}\label{sec:open}

\begin{enumerate}
\item\label{op:odd} \emph{Odd dimensions.} For odd $n$, uniqueness fails for volume-preserving $C^\infty$ diffeomorphisms of the ball and for real-analytic diffeomorphisms of a solid torus (Theorem~\ref{thm:nonuniq}(b),(c)), and if the common Jacobian determinant may vanish, also for polynomial maps on every ball (Remark~\ref{rem:degenerate}). For real-analytic maps on a ball, uniqueness holds when the boundary values are an immersion (Theorem~\ref{thm:bv}(b)). Three questions remain.

(a) \emph{Real-analytic pairs on a ball.} Are there, for odd $n$, two distinct maps that are real-analytic in a neighbourhood of a closed ball, satisfy \eqref{eq:data}, and have a common Jacobian determinant without zeros in the open ball? By Theorem~\ref{thm:bv}(b) and Remark~\ref{rem:obstruction}(2), their boundary values would not be an immersion, and their Jacobian determinant would vanish somewhere on the sphere. The lifted pairs of Section~\ref{subsec:lift} live on sets $\Sq^{-1}(D)$, which do not meet the subspace $\{x_1=x_2=0\}$.

(b) \emph{Pairs that coincide on no open set.} The pairs of Theorem~\ref{thm:nonuniq}(b) coincide near $\partial B$. Are there, for odd $n$, two distinct maps in $C^1(\bar B;\R^n)$ satisfying \eqref{eq:data}, with a common Jacobian determinant without zeros on $\bar B$, that do not coincide on any nonempty open subset of $B$? For even $n$ the polynomial diffeomorphisms of Corollary~\ref{cor:analytic}(b) are such pairs. For odd $n$, such a pair must satisfy $D(\varphi-\psi)=0$ on a nonempty open subset of $\partial B$. Indeed, its boundary values are an immersion, because $D\psi$ is invertible on $\partial B$. By Lemma~\ref{lem:bdryA}(b),(d), $D(\varphi-\psi)=c\,\nu\otimes\nu$ on $\partial B$, with $c$ continuous and $c\,\nu\cdot\cof D\psi\,\nu=0$. If $\{c\ne0\}$ were dense in $\partial B$, then $\nu\cdot\cof D\psi\,\nu=0$ on $\partial B$, and the proof of Theorem~\ref{thm:bv}(b) would give a contradiction. The same argument applies on every set $\Omega$ as in Theorem~\ref{thm:bv}(b) to $C^1$ pairs whose boundary values are an immersion.

(c) \emph{Curl-free maps.} By Theorem~\ref{thm:nonuniq}(b), in every dimension the hypothesis $\curl\varphi=\curl\psi=0$ of Theorem~\ref{thm:id} cannot be weakened to $\curl\varphi=\curl\psi$, even for $\psi_0=\Id$ and $\det D\varphi=\det D\psi=1$. For real-analytic maps the curls need only be equal and the sign condition can be dropped (Theorem~\ref{thm:bv}(a)), while for even $n$ and $C^1$ maps it cannot (Remark~\ref{rem:MA}). For odd $n$, can the sign condition be dropped for curl-free maps of finite regularity? A negative answer would follow from a local construction. If $\mathcal O\subset B$ is open and $u_1,u_2\in C^2(\mathcal O)$ satisfy $\det D^2u_1=\det D^2u_2$ and $0\ne u_1-u_2\in C^2_c(\mathcal O)$, let $\zeta\in C_c^\infty(\mathcal O)$ equal $1$ near $\supp(u_1-u_2)$, $u=\zeta u_1+(1-\zeta)\frac12|x|^2$ and $v=u-(u_1-u_2)$. Then $\nabla u\ne\nabla v$ are curl free, equal to the identity near $\partial B$, and have the same Jacobian determinant, which by Theorem~\ref{thm:id} is not positive everywhere. For odd $n$, radial curl-free maps equal to the identity on $\partial B$ are determined by their Jacobian determinant (Remark~\ref{rem:MA}), and the lifted reflection pairs of Proposition~\ref{prop:liftrefl} are never curl free (Remark~\ref{rem:lifted}(1)).

\item\label{op:deg} \emph{The degenerate case at finite regularity.} By Corollary~\ref{cor:analytic}(a) and Remark~\ref{rem:rot}, two real-analytic maps with the same data whose Jacobian matrices are within $\varepsilon<\sqrt2-1$ of the same rotation of $\R^3$ coincide. Does this hold for $C^\infty$ maps near a quarter turn, or near any invertible $P\in\R^{3\times3}$ with $\det\sym P=0$? By Theorem~\ref{thm:mid}, a distinct $C^{1,1}$ pair near $P$ needs $\sym Dm$ to be indefinite somewhere, and neither $\sym\cof Dm$ nor $-\sym\cof Dm$ to have a time function. Near $P$ the matrix $Dm$ is invertible, and case (iii) of Theorem~\ref{thm:mid}(a) is then case (ii) (Lemma~\ref{lem:matrix}). If such a pair has $\|Dm-R\|\le\varepsilon<1$, the proof of Corollary~\ref{cor:midR} shows that $S'\ge\frac{\varepsilon^2}{1-\varepsilon}I$ fails at some point of $\Omega$ and $S'$ has a nonnegative eigenvalue at some point of $\bar\Omega$. Besides midpoints such as the first example of Remark~\ref{rem:degP}(2),(3), with $\det S'<0$ but no time function, the first case to understand is the mixed one, where $\det S'$ changes sign. Since the Jacobian determinants are positive near $R$, Proposition~\ref{prop:quarter} excludes $S'\equiv0$ with constant $\lambda$ and $c$, and Theorem~\ref{thm:mid}(a) excludes midpoints $Rx+c$. The proposition does not exclude $m'=\lambda(x_3)Jx'+c(x_3)$, the form that Lemma~\ref{lem:Szero} gives when the horizontal sections of $\Omega$ are connected; for such midpoints $u=\frac12(\varphi_3-\psi_3)$ is no longer a first integral of the field $W$. %
Pairs that are equivariant under the rotations about the $x_3$-axis, such as the lifted pairs, can bear on this question only near the matrices $\operatorname{diag}(bJ,d)$, which simple substitutions reduce to the quarter turn (Remark~\ref{rem:lifted}(2)); the pair of Example~\ref{ex:torus} is not uniformly close to any matrix.
For $C^\infty$ coefficients, H\"ormander's theorem gives unique continuation across hypersurfaces that are strongly pseudoconvex with respect to the operator \cite[Thm.~2.2]{LL23}; in the mixed regime this condition involves second derivatives of the maps, and we do not know how to verify it.

\item\label{op:plane} \emph{The plane.} For the data, uniqueness holds if $f>g^2/4$ in $\Omega$ (Corollary~\ref{thm:2d}), and it can fail if $f<g^2/4$ on $\bar\Omega$ (Example~\ref{ex:annulus}). Does $f\ge g^2/4$ in $\Omega$ suffice? If one of the maps is linear, Remark~\ref{rem:linear}(1) settles this, on Lipschitz domains when the linear map has nonzero symmetric part. For the data most often prescribed in grid generation, $\varphi=\Id$ on $\partial\Omega$ and $\det D\varphi\equiv1$, this is the case $|g|\le2$; the maps of Theorem~\ref{thm:nonuniq}(b) have $g>2$ somewhere (Section~\ref{subsec:nonuniq}). For the pair, Proposition~\ref{prop:sum}(b) needs, besides $\det\Pi<0$ on $\bar\Omega$, a function $\tau$ whose level curves are nowhere tangent to a null direction of $\Pi=\sym(D\varphi+D\psi)$. On an annulus this hypothesis cannot be dropped (Example~\ref{ex:annulus}), although uniqueness can hold without it (Remark~\ref{rem:analytic}(3)). We have not pursued the question whether $\det\Pi<0$ on $\bar\Omega$ suffices on simply connected domains. Pairs for which $\det\Pi$ vanishes somewhere in $\Omega$, or is negative on a component of $\Omega$ and vanishes somewhere on its boundary, are not covered by Proposition~\ref{prop:sum}; near a linear map whose symmetric part has rank one, they are the only case left for $C^{1,1}$ maps (Remark~\ref{rem:linear}(2)).

\item \emph{Higher dimensions.} For $n\ge4$, $\sym A$ can have $p\ge2$ positive and $q\ge2$ negative eigenvalues; then \eqref{eq:lin} is ultrahyperbolic, and Theorems~\ref{thm:hyp} and~\ref{thm:mid}(b) do not apply. Uniqueness holds for real-analytic maps near a linear map of this type (Corollary~\ref{cor:analytic}(a)). Are there counterexamples of finite regularity near such a map? The known counterexamples near linear maps sit at matrices $P$ with $\sym\cof P=0$ (Corollary~\ref{cor:analytic}(b)).

\item \emph{Regularity and stability.} Do Theorems~\ref{thm:hyp} and~\ref{thm:mid}(b), and Theorem~\ref{thm:degP} outside case (i) with $G_0$ positive semidefinite, hold for $C^1$ maps? Which results extend to Sobolev maps, for instance to $W^{1,\infty}$ maps? Step~1 of the proof of Theorem~\ref{thm:main} uses the continuity of $D\varphi$ and $D\psi$, and Lemmas~\ref{lem:ext} and~\ref{lem:piola} use extensions to $\R^n$. In the setting of Theorem~\ref{thm:main}(b), is there an elliptic stability estimate that also accounts for differences of the curls and of the boundary values, as \eqref{eq:stab} does in the hyperbolic case?
\item \emph{The elliptic class.} For $n\ge3$, is a map $\psi\in C^1(\bar\Omega;\R^n)$ whose Jacobian matrix has definite symmetric part on $\bar\Omega$ unique among all maps in $C^1(\bar\Omega;\R^n)$ with its data? Theorem~\ref{thm:main} gives uniqueness among the maps with this property. On a Lipschitz domain, every $\varphi\in C^1(\bar\Omega;\R^n)$ with the same data satisfies $D\varphi=D\psi$ on $\partial\Omega$, so that $\sym D\varphi$ is definite near $\partial\Omega$ (Remark~\ref{rem:bdrydata}); whether it can lose definiteness in $\Omega$ is open. For $n=2$ the answer is yes, since the hypothesis is then a condition on the data (Corollary~\ref{thm:2d}), and among maps that are real-analytic in a neighbourhood of $\bar\Omega$ it is yes on every Lipschitz domain (Theorem~\ref{thm:bv}(a) and Remark~\ref{rem:bdrydata}).

\end{enumerate}

\section*{Statements and declarations}
\subsection*{Funding} No funding was received for conducting this study.

\subsection*{Competing interests} The authors have no competing interests to declare that are relevant to the content of this article.

\subsection*{Data availability} Data sharing is not applicable to this article, as no datasets were generated or analysed during the current study.


\begin{thebibliography}{99}

\bibitem{Alinhac} S.~Alinhac, \emph{Geometric Analysis of Hyperbolic Differential Equations: An Introduction}, London Mathematical Society Lecture Note Series 374, Cambridge University Press, Cambridge, 2010. \url{https://doi.org/10.1017/CBO9781139107198}.

\bibitem{BaDa09} S.~Bandyopadhyay and B.~Dacorogna, On the pullback equation $\varphi^*(g)=f$, \emph{Ann. Inst. H. Poincar\'e Anal. Non Lin\'eaire} 26 (2009), no.~5, 1717--1741. \url{https://doi.org/10.1016/j.anihpc.2008.10.006}.

\bibitem{Bebendorf} M.~Bebendorf, A note on the Poincar\'e inequality for convex domains, \emph{Z. Anal. Anwendungen} 22 (2003), no.~4, 751--756. \url{https://doi.org/10.4171/ZAA/1170}.

\bibitem{BD} D.~G.~Bourgin and R.~Duffin, The Dirichlet problem for the vibrating string equation, \emph{Bull. Amer. Math. Soc.} 45 (1939), no.~12, 851--858. \url{https://doi.org/10.1090/S0002-9904-1939-07103-6}.

\bibitem{Brenier} Y.~Brenier, Polar factorization and monotone rearrangement of vector-valued functions, \emph{Comm. Pure Appl. Math.} 44 (1991), no.~4, 375--417. \url{https://doi.org/10.1002/cpa.3160440402}.

\bibitem{BK98} D.~Burago and B.~Kleiner, Separated nets in Euclidean space and Jacobians of biLipschitz maps, \emph{Geom. Funct. Anal.} 8 (1998), no.~2, 273--282. \url{https://doi.org/10.1007/s000390050056}; arXiv:dg-ga/9703022. Results are cited with the numbering of the arXiv version.

\bibitem{CD12} G.~Carlier and B.~Dacorogna, R\'esolution du probl\`eme de Dirichlet pour l'\'equation du Jacobien prescrit via l'\'equation de Monge--Amp\`ere, \emph{C. R. Math. Acad. Sci. Paris} 350 (2012), no.~7--8, 371--374. \url{https://doi.org/10.1016/j.crma.2012.04.005}.

\bibitem{Chen16} X.~Chen, \emph{Numerical Construction of Diffeomorphism and the Applications to Grid Generation and Image Registration}, PhD thesis, University of Texas at Arlington, 2016.

\bibitem{CDK12} G.~Csat\'o, B.~Dacorogna and O.~Kneuss, \emph{The Pullback Equation for Differential Forms}, Progress in Nonlinear Differential Equations and Their Applications 83, Birkh\"auser, Boston, 2012. \url{https://doi.org/10.1007/978-0-8176-8313-9}.

\bibitem{CDK09} G.~Cupini, B.~Dacorogna and O.~Kneuss, On the equation $\det\nabla u=f$ with no sign hypothesis, \emph{Calc. Var. Partial Differential Equations} 36 (2009), no.~2, 251--283. \url{https://doi.org/10.1007/s00526-009-0228-3}.

\bibitem{DM} B.~Dacorogna and J.~Moser, On a partial differential equation involving the Jacobian determinant, \emph{Ann. Inst. H. Poincar\'e Anal. Non Lin\'eaire} 7 (1990), no.~1, 1--26. \url{https://doi.org/10.1016/S0294-1449(16)30307-9}.

\bibitem{Deimling} K.~Deimling, \emph{Nonlinear Functional Analysis}, Springer-Verlag, Berlin, 1985.

\bibitem{Evans} L.~C.~Evans, \emph{Partial Differential Equations}, 2nd ed., Graduate Studies in Mathematics 19, American Mathematical Society, Providence, RI, 2010.

\bibitem{EG} L.~C.~Evans and R.~F.~Gariepy, \emph{Measure Theory and Fine Properties of Functions}, revised ed., CRC Press, Boca Raton, FL, 2015.

\bibitem{GT} D.~Gilbarg and N.~S.~Trudinger, \emph{Elliptic Partial Differential Equations of Second Order}, Classics in Mathematics, Springer-Verlag, Berlin, 2001. Reprint of the 1998 edition.

\bibitem{Gruber} A.~Gruber, Planar immersions with prescribed curl and Jacobian determinant are unique, \emph{Bull. Aust. Math. Soc.} 106 (2022), no.~1, 126--131. \url{https://doi.org/10.1017/S0004972721000812}.

\bibitem{GKL21dir} A.~Guerra, L.~Koch and S.~Lindberg, The Dirichlet problem for the Jacobian equation in critical and supercritical Sobolev spaces, \emph{Calc. Var. Partial Differential Equations} 60 (2021), no.~2, Paper No.~55. \url{https://doi.org/10.1007/s00526-021-01931-9}.

\bibitem{GKL21min} A.~Guerra, L.~Koch and S.~Lindberg, Energy minimisers with prescribed Jacobian, \emph{Arch. Ration. Mech. Anal.} 242 (2021), no.~2, 1059--1090. \url{https://doi.org/10.1007/s00205-021-01699-4}.

\bibitem{Hor63} L.~H\"ormander, \emph{Linear Partial Differential Operators}, Grundlehren der mathematischen Wissenschaften 116, Springer-Verlag, Berlin, 1963. \url{https://doi.org/10.1007/978-3-642-46175-0}.

\bibitem{HJ} R.~A.~Horn and C.~R.~Johnson, \emph{Matrix Analysis}, 2nd ed., Cambridge University Press, Cambridge, 2013.

\bibitem{Johnson72} C.~R.~Johnson, \emph{Matrices whose Hermitian Part is Positive Definite}, PhD thesis, California Institute of Technology, Pasadena, CA, 1972. \url{https://doi.org/10.7907/ZXNF-SB10}.

\bibitem{LL23} C.~Laurent and M.~L\'eautaud, Lectures on unique continuation for waves, arXiv:2307.02155, 2023.

\bibitem{LP} Z.~Liu and M.~R.~Pakzad, Rigidity and regularity of codimension-one Sobolev isometric immersions, \emph{Ann. Sc. Norm. Super. Pisa Cl. Sci. (5)} 14 (2015), 767--817; arXiv:1302.0075. Results are cited with the numbering of the arXiv version.

\bibitem{McM98} C.~T.~McMullen, Lipschitz maps and nets in Euclidean space, \emph{Geom. Funct. Anal.} 8 (1998), no.~2, 304--314. \url{https://doi.org/10.1007/s000390050058}.

\bibitem{Milnor} J.~W.~Milnor, \emph{Topology from the Differentiable Viewpoint}, University Press of Virginia, Charlottesville, VA, 1965.

\bibitem{Mo65} J.~Moser, On the volume elements on a manifold, \emph{Trans. Amer. Math. Soc.} 120 (1965), no.~2, 286--294. \url{https://doi.org/10.1090/S0002-9947-1965-0182927-5}.

\bibitem{NC1} H.~T.~Ngoan and T.~T.~K.~Chung, Elliptic solutions to nonsymmetric Monge--Amp\`ere type equations~I. The $d$-concavity and the comparison principle, \emph{Acta Math. Vietnam.} 44 (2019), no.~2, 469--491. \url{https://doi.org/10.1007/s40306-017-0231-2}; arXiv:1709.06225. Results are cited with the numbering of the arXiv version.

\bibitem{NC2} H.~T.~Ngoan and T.~T.~K.~Chung, Elliptic solutions to nonsymmetric Monge--Amp\`ere type equations~II. A priori estimates and the Dirichlet problem, \emph{Acta Math. Vietnam.} 44 (2019), no.~3, 723--749. \url{https://doi.org/10.1007/s40306-018-0270-3}.

\bibitem{OT} A.~Ostrowski and O.~Taussky, On the variation of the determinant of a positive definite matrix, \emph{Nederl. Akad. Wetensch. Proc. Ser. A} 54 = \emph{Indag. Math.} 13 (1951), 383--385. \url{https://doi.org/10.1016/S1385-7258(51)50055-0}.

\bibitem{PW} L.~E.~Payne and H.~F.~Weinberger, An optimal Poincar\'e inequality for convex domains, \emph{Arch. Rational Mech. Anal.} 5 (1960), 286--292. \url{https://doi.org/10.1007/BF00252910}.

\bibitem{RY96} T.~Rivi\`ere and D.~Ye, Resolutions of the prescribed volume form equation, \emph{NoDEA Nonlinear Differential Equations Appl.} 3 (1996), no.~3, 323--369. \url{https://doi.org/10.1007/BF01194070}.

\bibitem{BNTT2} B.~V.~Tran, N.~T.~Ha, T.~H.~Nguyen and T.~T.~Phan, The Dirichlet problem for nonsymmetric augmented $k$-Hessian type equations, \emph{Nonlinear Anal.} 251 (2025), Paper No.~113684. \url{https://doi.org/10.1016/j.na.2024.113684}.

\bibitem{Ye94} D.~Ye, Prescribing the Jacobian determinant in Sobolev spaces, \emph{Ann. Inst. H. Poincar\'e Anal. Non Lin\'eaire} 11 (1994), no.~3, 275--296. \url{https://doi.org/10.1016/S0294-1449(16)30185-8}.

\bibitem{ZCCL17} Z.~Zhou, X.~Chen, X.~X.~Cai and G.~Liao, Uniqueness of transformation based on Jacobian determinant and curl-vector, arXiv:1712.03443, 2017.

\bibitem{ZL22} Z.~Zhou and G.~Liao, Recent insights on the uniqueness problem of diffeomorphisms determined by prescribed Jacobian determinant and curl, arXiv:2207.13053, 2022.

\bibitem{ZL22construct} Z.~Zhou and G.~Liao, Construction of diffeomorphisms with prescribed Jacobian determinant and curl: that forms a new definition of averaging diffeomorphisms, in: L.-Y.~Cheng (ed.), \emph{ICGG 2022 -- Proceedings of the 20th International Conference on Geometry and Graphics}, Lecture Notes on Data Engineering and Communications Technologies, vol.~146, Springer, Cham, 2023, pp.~598--611. \url{https://doi.org/10.1007/978-3-031-13588-0_52}; arXiv:2105.09302.

\bibitem{VPReg} Z.~Zhou, B.~Zhao, A.~Mang and G.~Liao, VPREG: an optimal control formulation for diffeomorphic image registration based on the variational principle grid generation method, arXiv:2510.13109, 2025.

\end{thebibliography}
\end{document}